\documentclass{article}
\usepackage{amsmath,amsfonts,amsthm,graphicx}

\title{Second Order Diffusion Sampling with Linear Dimension Dependence under Minimal Assumptions}

\usepackage[utf8]{inputenc} 

\pdfoutput=1

\usepackage{algorithm}
\usepackage{algorithmic}
\usepackage{amsmath}
\usepackage{amssymb}
\usepackage{amsthm,amsfonts}
\usepackage{array}
\usepackage{authblk}
\usepackage{babel}
\usepackage{booktabs}
\usepackage{caption}
\usepackage{colortbl}
\usepackage{enumitem}
\usepackage[T1]{fontenc}    
\usepackage{framed}
\usepackage{fullpage}
\usepackage{graphicx}
\usepackage[colorlinks, linkcolor=red, anchorcolor=blue, citecolor=blue]{hyperref}
\usepackage{indentfirst}
\usepackage[utf8]{inputenc}
\usepackage{lipsum}        
\usepackage{makecell}
\usepackage{mathrsfs}
\usepackage{mathtools}
\usepackage{xparse}

\usepackage[framemethod=default]{mdframed}
\usepackage{microtype}     
\usepackage{multicol}
\usepackage{multirow}
\usepackage[numbers]{natbib}
\usepackage{nicefrac}       
\usepackage{tablefootnote}
\usepackage{url}            
\usepackage{wrapfig,lipsum}
\usepackage{xcolor}         
\usepackage{xspace}

\usepackage{doi}
\usepackage{tikz}
\usetikzlibrary{arrows.meta}
\usetikzlibrary{decorations.pathreplacing}
\usepackage{amsmath,amsfonts,bm}

\def\1{\bm{1}}

\DeclareMathAlphabet{\mathsfit}{\encodingdefault}{\sfdefault}{m}{sl}
\SetMathAlphabet{\mathsfit}{bold}{\encodingdefault}{\sfdefault}{bx}{n}

\newcommand{\E}{\mathbb{E}}

\newcommand{\KL}[2]{\mathrm{KL}\left(#1 \big\| #2\right)}

\makeatletter
\def\thickhline{%
  \noalign{\ifnum0=`}\fi\hrule \@height \thickarrayrulewidth \futurelet
   \reserved@a\@xthickhline}
\def\@xthickhline{\ifx\reserved@a\thickhline
               \vskip\doublerulesep
               \vskip-\thickarrayrulewidth
             \fi
      \ifnum0=`{\fi}}
\makeatother

\newlength{\thickarrayrulewidth}
\newtheorem{lemma}{Lemma}[section]
\newtheorem{theorem}[lemma]{Theorem}
\newtheorem{corollary}[lemma]{Corollary}

\newtheorem{assumption}{Assumption}[section]

\newcommand*\samethanks[1][\value{footnote}]{\footnotemark[#1]}

\author{
  Nishant Jain\thanks{Equal contribution, Mail to
    \href{mailto:nj27@illinois.edu}{nj27@illinois.edu},
    \href{mailto:yin25@illinois.edu}{yin25@illinois.edu}.}\quad
  Zeyue Yin\samethanks\ \\
  University of Illinois Urbana-Champaign \\
}

\begin{document}

\date{}

\maketitle

\begin{abstract}
    Recently, there has been an increasing attention towards sophisticated discretization schemes for diffusion models to improve the dependence on target accuracy. One interesting direction that has been adapted by recent works is writing the generation step (SDE) as a composition of deterministic step (ODE) and stochastic (along the noising direction) step and exploit the efficient discretization schemes that exist in the literatue for the ODEs. A recent work used midpoint discretization along with clipping the output (to work just under $L^2$ accurate score assumption on the noising process) to approximate the second order correction for this ODE and ended up improving the dependence on target accuracy $\varepsilon$ to $\frac{1}{\sqrt{\varepsilon}}$, however ended up trading off the linear dimension dependence to $d^{1.25}$. In this work, we propose an alternative discretization scheme for this ODE step which estimates the second order correction for the update and provide an analysis which preserves the linear dimension dependence. For a given interval, it relies on querying the score function on two auxiliary points generated by taking the small step along the noising direction from the current point and using opposite Gaussian noises to control the variation in the correction, inspired from antithetic sampling. It avoids any clipping and results in an iteration complexity of $\tilde O(\frac{d}{\sqrt{\varepsilon}})$ for achieving $\tilde O(\varepsilon^2)$ KL w.r.t. Gaussian-smoothed target under just the $L^2$ accurate score and finite second moment assumption. 
    
\end{abstract}

\section{Introduction}
Diffusion models have achieved strong generative performance across a wide range of applications.
\cite{song2019generative, croitoru2023diffusion, lugmayr2022repaint, song2020denoising, nichol2021glide, song2021maximum, ho2020denoising, epstein2023diffusion, chen2023control, lugmayr2022repaint, li2022diffusion, liu2023audioldm, gruver2023protein, guo2024diffusion}. Their sampling procedures require repeated model evaluations, motivating methods that reduce the number of evaluations needed for accurate generation. These models learn score functions associated with gradually noised data distributions and use the learned scores to approximately reverse the noising process.
This design offers them two alternatives for generation: either simulating the reverse stochastic differential equation (SDE) corresponding to the forward process or utilizing its deterministic counterpart, a \textit{a probability flow ODE}, which shares the same marginals along the exact dynamics \cite{song2020score}. Both of these variants have been investigated theoretically and each seem to have own advantages where the former can work under minimal assumptions (the target distribution has finite second moment and estimated score is $L^2$ accurate) \cite{chen2022sampling, lee2022convergence, benton2023nearly, chen2023improved, li2024provable}, however, the latter can be much faster given efficient numerical approximation schemes but requires more assumptions on the estimated score \cite{li2024sharp, gao2024convergence, huang2025convergence, li2023towards, li2024unified}. This has further led to development of \textit{predictor-corrector} sampling schemes which can have advantages from both of these: the predictor step can be deterministic (simulating the ODE dynamics)
and the corrector step can use stochastic Markov Chain Monte Carlo methods like Langevin dynamics \cite{song2020score, chen2024probability}. 

\noindent
The ODE perspective has also led to progress towards generation in constant steps by development of consistency models \cite{song2023consistency, kim2023consistency} or other empirically effective schemes like flow matching \cite{lipman2022flow}. Furthermore, some works have also adapted the standard Runge-Kutta methods for making ODE generation more efficient \cite{huang2025fast}. However, a direct theoretical analysis require additional assumptions like the Jacobian of the estimated score to be accurate \cite{li2024sharp, li2024unified, deveney2025closing}. This motivates supplementing the ODE approximation with noising steps when seeking distributional guarantees based on \(L^2\) score accuracy.

\noindent
An interesting perspective to keep intact the advantages ODE consideration can offer while avoiding additional assumptions is simulating SDE generation (reverse) step as a larger ODE step followed by a small step in the noising (forward) direction \cite{jain2025multi, jain2025sharp, li2024provable}. This framework permits to have an $L^2$ control for an interval using the ODE and then the noise addition can convert that $L^2$ control to KL (conditioned on the start) which can be aggregated linearly across intervals.  \\

\noindent
The next important aspect after selecting either the ODE or SDE for simulation is the choice of discretization scheme. As discuissed above an ODE can give access to advantages offered by higher order discretization like the mid-point or the Runge Kutta methods. A recent work \cite{li2024provable} analysed this midpoint scheme in this SDE as ODE + noising framework under minimal assumption setup and achieved a complexity of $\tilde O\left(\frac{d^{1.25}}{\sqrt \varepsilon}\right)$ for $\tilde O(\varepsilon^2)$ KL divergence w.r.t. Gaussian-smoothed target. Given the midpoint itself is generated using approximate score, the analysis ends up using clipping scheme since the score accuracy is only guaranteed along the noising process. It also doesn't preserve the linear d dependence which has been achieved for first order samplers \cite{jain2025sharp, benton2023nearly} for diffusion SDE discretization. When considering directly discretizing the SDE, an interesting direction arises from the Langevin dynamics literature. To control the bias resulting from discretization, \textit{randomized midpoint} scheme was proposed for Langevin SDE \cite{shen2019randomized} for Wasserstein  control and extended recently control KL divergence \cite{altschuler2026shifted, altschuler2025shifted}. This randomized midpoint scheme idea has also been transferred to diffusion analysis either in the predictor corrector setup \cite{gupta2024faster} or directly discretizing the diffusion SDE \cite{zhang2025sublinear}, however require smoothness of either both the true and approximate score or the smoothness of the estimated score to work.   \\

\noindent
In this work, we also target this more sophisticated discretization of diffusion models to further enhance the convergence rate of approximation. Upto now, the linear dependence on dimension seems optimal, although the lower bound is still $\Theta(\sqrt d)$ \cite{xun2026query}. However the dependence on the accuracy parameter $\varepsilon$ can be further improved as the above works have tried by switching to clever discretizations. They either miss out on the current optimal dimension dependence or require smoothness assumptions. Since the minimal assumption scenario \cite{jain2025sharp, benton2023nearly, chen2023improved} has seen rapid progress recently, in this work we try to target the following principled question: \\

\noindent
\emph{While operating under the minimal assumption scenario, can we come up with a discretization scheme and an analysis framework which improves the dependence on target accuracy and preserves linear dimension dependence?} \\

\noindent
In this work, we also take this ODE+ noising framework perspective for the diffusion discretization and limit to just the minimal assumption setup. We propose an alternative to midpoint discretization for ODE which doesn't require clipping and gives second order approximation. To estimate this correction, we query an additional antithetic pair of \textit{auxiliary points} along the forward trajectory and propose an alternative scheme provided in Algorithm \ref{alg:1_auxiliary}. Querying along the forward trajectory from the current point can approximate the first order change in score along the ODE trajectory and the antithetic pair helps in controlling the resulting variation (randomness). This query is done along the forward process so that when analysing the error aggregated in any interval conditioned on the starting point, the query points always lie on the true trajectory and the error due to estimated score can be controlled trivially by the assumption.
Going further, we provide a sharp discretization error analysis for this scheme. Given the proposed scheme, we provide a novel decomposition of this discretization error to two components: the bias component (a second moment term) and the variation component (a fourth moment term). The bias component  is analyzed 
keeping the underlying principle developed in \cite{jain2025sharp}. However, since we are doing a second order approximation, the error control ends up becoming significantly different inheriting upto fourth order derivative terms which requires a non trivial extension of the machinery developed in \cite{jain2025sharp}. We further provide a novel analysis to control the variation component.
A comprehensive sketch of this analysis is provided in Section \ref{sec_proof_sketch} and detailed derivations are in appendix. By proposing this discretization and developing the corresponding analytic framework, we are able to achieve KL divergence of $O(\varepsilon^2)$ w.r.t. Gaussian-smoothed target in just ${\tilde O(\frac{d}{\sqrt{\varepsilon }})}$ steps under finite second moment and $L_2$ accurate score assumptions. \\

\noindent
We also note that there have been recent developments in  rejection sampling based scheme under minimal assumption scenario for diffusion models \cite{chen2026high} which has achieved an iteration complexity of $\tilde O(d\log(\frac{1}{\varepsilon}))$. It approximates reverse transitions using rejection-corrected
Gaussian proposals. Our sampler uses an explicit second-order update
with three score evaluations per iteration and requires no clipping or
rejection steps. Another work \cite{gatmiry2026high} achieved similar dependence but applies to Gaussian smoothed compact support data and assume Lipschitz estimated scores together with
subexponential score-error tails.

\subsection{Related Work}
\noindent
Here, we review convergence analysis results for reverse SDE and probability
flow ODE samplers first with standard first order discretization schemes for each and then jointly the more sophisticated discretization schemes proposed for each.

\paragraph{SDE-Based generation.} 
Diffusion probabilistic models use a forward noising process and learn reverse transitions for generation. Building on earlier work, the DDPM \cite{ho2020denoising} formulation uses Gaussian forward transitions and learned Gaussian reverse transitions. Its continous time formulation then led to the framework based on forward reverse SDEs for generation \cite{song2020score}. This catalysed the theoretical analysis for these models under increasingly mild assumptions \cite{chen2022sampling,li2023towards,li2024towards,lee2022convergence,
chen2023improved,benton2023nearly,li2024d}. The first linear dependence on dimension of iteration complexity without smoothness assumption was shown in  \cite{benton2023nearly} achieving $\tilde O(\varepsilon^2)$ KL divergence wtih respect to an early-stopped target in $\tilde O(d/\varepsilon^2)$. This guarantee was further refined to $\tilde O(d/\varepsilon)$ in \cite{jain2025sharp}. 
Another work \cite{li2024d} achieved linear dependence and similar dependence on accuracy $\varepsilon$ but in TV distance.  Further developments \cite{jiao2025optimalddpm} trying to achieve sub-linear dependence on dimension but under smoothness assumptions achieveing iteration complexity $\tilde O(\frac{\min \{L\sqrt d, d\}}{\varepsilon}
)$ and argue that if smoothness scales slowly than $\sqrt d$ then this can be seen as sublinear dependence on the overall dimension. Recently, under minimal assumption setup, it has been shown that rejection sampling \cite{chen2026high} can also achieve the desired KL guarantee in $\tilde O(d\log(\frac{1}{\varepsilon}))$ steps.

\paragraph{ODE based generation.} Based on this conitnous time SDE formulation for the forward noising process \cite{song2020score}, it was also shown that there exists a probability flow ODE for reverse process which shares the same marginals as the reverse SDE. This was also advocated by the development of the deterministic counterpart of DDPM sampler \cite{song2020denoising}. Since the deterministic dynamics can give us better numerical approximations, this has motivated the convergence analysis for these ODE samplers  \cite{li2024sharp,gao2024convergence,huang2025convergence,
li2023towards,li2024unified}. This has also led to development of more sophisticated tools like \textit{consistency models}\cite{song2023consistency} and corresponding analysis \cite{heek2024multistep,jain2025multi} showing faster generation.
However a naive ODE analysis requires both estimated score function and its Jacobian to be accurate \cite{li2024sharp, li2024unified}. To avoid these bottlenecks, several works have combined stochasticity with these ODE approximation in the form of \textit{predictor-corrector} sampling \cite{chen2023probability, song2020score, gupta2024faster} or a more recent perspective to club ODE advantages in numerical approximation with stochasticity advantages in minimizing assumptions is based on simulating SDE as a larger ODE step and then a smaller noising step in the forward direction which has led to sharper convergence results in \cite{jain2025sharp} and also enables second order \cite{li2024provable} discussed in the next paragraph. This work also uses this perspective. Another recent work \cite{gatmiry2026high} use collocation methods to obtain polylogarithmic accuracy dependence for Gaussian-smoothed compactly supported distributions, under Lipschitz assumptions on the score estimates and subexponential score-error tails. Their TV guarantee additionally uses a short underdamped Langevin corrector.

\paragraph{Methods for improving discretization error.} Since discretization error poses a major bottleneck in gradient based sampling schemes, there has been research on controlling this error either by switching to higher order dynamics and/or a more fine grained analysis from a bias variance perspective. In Langevin sampling, improved guarantees have come from both changing the underlying dynamics and refining their numerical discretization. \cite{shen2019randomized} introduced randomized midpoint for underdamped Langevin dynamics \cite{cheng2018underdamped} to reduce discretization bias. Subsequent works \cite{altschuler2026shifted, altschuler2025shifted} developed KL analyses of this randomized-midpoint schemes through the shifted-composition framework. It has also been adapted to the DDPM error analysis \cite{zhang2025sublinear} obtaining sublinear dimension dependence under smoothness assumptions.
This has also been applied in the context of predictor correct sampling for the predictor part \cite{gupta2024faster}. Another error control is poisson midpoint discretization which was again developed for langevin dynamics literature \cite{kandasamy2024poisson} and extended for implementation in  diffusion models. When considering the SDE as ODE + noise which can lead to better $\varepsilon$-dependence, higher order approximation schemes based on Runge-Kutta methods can also be extended to diffusion setup \cite{li2025higherorder, li2024provable}. However, under the minimal asssumption setup the dimension dependence is not linear \cite{li2024provable} scaling as $d^{1.25}$ as against $d$ leading to $\tilde O(\frac{d^{1.25}}{\sqrt \varepsilon})$ for a second order discretization. 
Motivated by these results, we develop an alternative second-order discretization within the ODE-plus-noising framework. Under a finite second-moment assumption and \(L^2\)-accurate scores, our analysis achieves \(\widetilde O(d/\sqrt{\varepsilon})\) iterations for KL error \(O(\varepsilon^2)\), while retaining linear dimension dependence.

\section{Preliminaries and Setup}
\label{setup_main}

\noindent
We now describe the diffusion setup by first describing the forward (noising) and reverse (generation) process, the approximations required for implementation and the assumptions that will be used in analysis. We also give a small notational section which can serve as a roadmap to understand the notations throughout the paper.

\paragraph{SDE considered and its discretization.} The forward process in the diffusion setup can be written as an SDE \cite{song2020score} of the form:
\[
 dx(t)=-\mu(x(t),t)\,dt+g(t)\,dw_t,
\]
where $x(0)=y\sim p_{data}$, $-\mu(\cdot, \cdot)$ and $g(\cdot)$ are the drift and
diffusion coefficients, and $w_t$ is a $d$-dimensional Brownian
motion. We consider the widely used Ornstein--Uhlenbeck (OU) process which uses $\mu(x,t) = x$ and $g(t) = \sqrt{2}$ resulting in (for each fixed $t\geq 0$):
\begin{equation}
 \label{fwd_process}
 x(t){=}e^{-t}y+\sqrt{1-e^{-2t}}\,\epsilon,
 \qquad \epsilon\sim\mathcal N(0,I_d),
\end{equation}
where $p_t$ denotes the law of $x(t)$ and $\epsilon$ is independent of $y$. Furthermore, $p_t$ satisfies the following \textit{Fokker-Planck Equatin} (FPE) ]\cite{song2020score}:
\begin{align}
\label{fpe_true}
    \partial_t p_t(x)=\Delta_x p_t(x)+\nabla_x\cdot(xp_t(x))
\end{align}
where $\Delta_x$ is the Laplacian and $\nabla_x$ is the Jacobian (mathematical representation provided in Section \ref{notations}).
Corresponding to this forward process, the reverse process is also an SDE \cite{chen2022sampling, song2020score} which can be written as:
\begin{align}
 dx(t)&=-x(t)\,dt-2s(t,x(t))\,dt+\sqrt{2}\,d\bar w_t,
 \label{reverse_true_sde}  
\end{align}
where $t$ is decreasing, $s(t,x)=\nabla_x\log p_t(x)$ is referred to as the \textit{score} function and $\bar w_t$ is again the Brownian motion. Furthermore, there also exists a deterministic process for generation which shares the same marginal as this reverse SDE and it is referred to as \textit{Probability Flow} Ordinary Differential Equation (PF ODE) which can be written as:
\begin{align}
     dx(t)&=-x(t)\,dt-s(t,x(t))\,dt.
 \label{eq:fode}
\end{align}
Since this paper majorly concerns with numerically approximating the ODE part and then adding the noise for SDE simulation, we will just stick to this ODE for discuissing discretization analysis. We denote the total time for the forward process as $T$ and the generation process then starts from distribution $p_T$ and running backwards can give us $p_t$ for any $t\leq T$. To implement either the generation ODE or SDE we need to discretize them (numerically approximate them) and for that we first consider a time sequence $t_k$ where $k=0,.....,K+1$ such that $0<\delta=t_0<t_1<\cdots<t_{K+1}=T$, with
$h_k=t_k-t_{k-1}$. Also, we denote $x_k=x(t_k)$ for process at these timestamps. 
For comparison with the algorithm, we define a reference Markov chain initialized with \(x_K\sim p_{t_K}\). Its transition from \(t_k\) to \(t_{k-1}\) follows the exact probability-flow ODE to \(t_{k-2}\), then applies independent OU noising for duration \(h_{k-1}\). We write \(p_{t_1,\ldots,t_K}\) for this reference chain’s joint law and \(p_{t_{k-1}\mid t_k}\) for its transition kernel. Its marginal at each grid time is \(p_{t_k}\).
A naive first order discretization scheme that has been extensively analysed \cite{jain2025sharp, chen2023improved, benton2023nearly} is  the Exponential Integrator (EI) discretization which in the ODE case results in the following approximation on any interval $[t_{k-1},t_k]$:
\[
 dx(t)=-x(t)\,dt-s(t_k,x_k)\,dt
\]


\paragraph{Empirical Counterpart.}
In practice we approximate the true score $s(t,\cdot)$ by
$\hat s(t,\cdot)$ using denoising score matching
\cite{song2020denoising}. Denoting this implemented approximate process as $\hat{x}'(t)$ and at the discretization timestamps as $\hat{x}'_k$, we have the following implemented version of ODE using standard EI discretization:
\begin{equation}
 \label{discretized_em_ode}
 d\hat x'(t)=-\hat x'(t)\,dt-\hat s(t_k,\hat x'_k)\,dt
\end{equation}
The above discretization considered just provides us with first order approximation whereas in this work we consider a discretization scheme which provides us with the second order approximation. Algorithm~\ref{alg:1_auxiliary} provides the implementation of our scheme. We denote the process simulated using it as $\hat{x}(t)$ and at discretization timestamps as $\hat{x}_k$. It starts with
$\hat x_K\sim\mathcal N(0,I_d)$ and takes steps $k=K,\ldots,2$
to return $\hat x_1$.
We write $\hat p_{t_k}$ for the law of $\hat x_k$ and
$\hat p_{t_1,\ldots,t_K}$ for the joint law of the generated points generated when using our scheme. Given input $x$ at $t_k$, we denote
$\hat p_{t_{k-1}\mid t_k}(\cdot\mid x)$ for the law of one
algorithm step. 

\paragraph{Assumptions.}
Following \cite{benton2023nearly,chen2023improved,li2024d,jain2025sharp}, we use
the following assumptions on the score estimate and the data.

\begin{assumption}
 \label{assumption_score_est}
 The score estimates at the grid times satisfy
 \begin{equation}
  \label{eq_score_est}
  \frac1T\sum_{k=1}^{K+1}h_k\,\mathbb E_{x\sim p_{t_k}}
    \|\hat s(t_k,x)-s(t_k,x)\|_2^2
  \leq\varepsilon_{score}^2.
 \end{equation}
 The term at $t_{K+1}=T$ covers the auxiliary query in the step
 from $t_K$.
\end{assumption}

\begin{assumption}
 \label{finite_moment}
 The data distribution has finite second moment
 $\mathbb E_{y\sim p_{data}}\|y\|_2^2=m_2<\infty$.
\end{assumption}

\subsection{Notations}
\label{notations}
\noindent
This section serves as a helper to understand the notations used in the paper. \\

\noindent
Since, we compare error in each interval and then their aggregation, so for an arbitrary interval $[t_{k-1}, t_k]$, we denote starting point (along reverse direction) $x_k =x\sim p_{t_k}$. When analyzing the error for this interval, the expectation is conditioned on this starting point $x_k$.
For each interval, the proposed scheme first takes two steps along the ODE and takes us to $t_{k-2}$ which for the true dynamics is represented $x_{k-0.5}$ and for the discretized process but with actual score (which we have used as an intermediate for error analysis) as $\tilde x_{k-0.5}$ and for the approximate process which uses the estimated score as $\hat x_{k-0.5}$. 
The corresponding outputs after OU
noising are $\tilde x_{k-1}$ and $\hat x_{k-1}$. Note, when analyzing the KL error for each interval, the updates for both of these will also start from $x_k=x$.
\noindent
As discuissed in introduction, our proposed scheme requires two auxiliary queries on the forward process by considering an antithetic sampling perspective as against the naive midpoint calculation for higher order ODE approximations \cite{li2024provable}. So we have these pairs of auxillary points on the forward process which for the considered interval we denote as $\hat x^+_{k-0.25}$ which is generated by moving $h_{k+1}$ step length along the OU process from $\hat x_k$ and its reflection $\hat x^-_{k-0.25} =
 2e^{-h_{k+1}}x-\hat x_{k-0.25}^{+}.
$. \\

\noindent
We now discuiss the notations for operators used. We denote $\partial_t$ as the partial derivative w.r.t. time a $t$ and $\partial_i$ as the partial derivative w.r.t. $i^{th}$ spatial coordinate. Going further, we denote Laplacian as $\Delta$ (for simplicity we denote it as $\Delta$ as against $\Delta_x$) and thus: $\Delta = \sum_{i=1}^d\partial_i^2$. and we denote the Laplacian of the Laplacian as $\Delta^2$ giving $\Delta^2=\Delta\Delta$. We denote the $i^{th}$ component of the score vector as $s_i(t,x)$ and it Jacobian as $\nabla s(t,x)$ (again for simplicity we denote it by $\nabla s(t,x)$ as against $\nabla_x s(t,x))$ giving us the matrix: $\nabla s(t,x) = (\partial_{j}s_i(t,x))^d_{i,j=1}$. Similarly higher spatial derivatives are arrays of partial derivatives so Jacobian of the Jacobian (denoted as $\nabla^2s(t,x)$) has entries $\partial_{j}\partial_{\ell}s_i(t,x)$. The norms $\|\cdot\|_2$ and $\|\cdot\|_F$ are the
Euclidean and Frobenius norms, with the Frobenius norm taken
over all entries of a matrix or tensor. $\langle,\rangle$ denotes the inner product and $I_d$ denotes the $d-$dimensional Identity matrix. $\mathbb E_{p_t}$ denotes expectation under $x(t)\sim p_t$.

\noindent
We write $\operatorname{KL}(P\|Q)$ for the KL divergence from
$P$ to $Q$. For nonnegative $P,Q$, $P\lesssim Q$ means
$P\leq C_1 Q$ for an absolute constant $C_1$. A subscript, as
in $\lesssim_m$, allows the constant to depend on $m$.
We write $P\asymp Q$ when $P\lesssim Q$ and $Q\lesssim P$. Also when doing the error analysis for a given interval $[t_{k-1},t_k]$, the expectation is conditional given the starting point (reverse direction) $x_k$ is fixed.




\section{Main Results}
\label{main_results_auxiliary}
\noindent
We now discuss the proposed inference algorithm (Algorithm \ref{alg:1_auxiliary}) based on a novel discretization scheme. As discuissed in introduction, it ends up simulating the SDE step but by first considering a larger ODE step followed by noise addition for controlling the KL divergence without additional first order assumptions on the estimated score \cite{jain2025multi, jain2025sharp, li2024provable}. To achieve a second order approximation for the ODE step, we use an antithetic pair generated by noising along the forward process. Specifically, for the interval $[t_{k-1},t_k]$ it requires approximating the larger ODE step which runs till $t_{k-2}$ and then the forward noising for $h_{k-1}=t_{k-1}-t_{k-2}$ completes the update. For this larger ODE step (leading to $\hat x_{k-0.5}$), the starting point $\hat x_k$ is used for a frozen score update (which yields a first order approximation like the EI discretization) along with a correction term from two score evaluations at $t_{k+1}$. The auxillary point $\hat x^+_{k-0.25}$ for this correction is generated by adding a freshly sampled noise to $\hat x_k$ along the OU process and $\hat{x}^{-}_{k-0.25}=2e^{-h_{k+1}}\hat{x}_k-\hat{x}^{+}_{k-0.25}$. 
An OU transition of length $h_{k-1}$ then gives $\hat x_{k-1}$
using $\eta_k\sim\mathcal N(0,I_d)$, independent of the auxiliary
points and the past. \\

\noindent
\noindent
\begin{algorithm}[H]
\caption{Inference Algorithm For Diffusion Models}
\label{alg:1_auxiliary}
\begin{algorithmic}[1]
\STATE \textbf{Given:} Discretizing sequence $\{t_0,t_1,\ldots,t_{K+1}\}$, $h_k=t_k-t_{k-1}$, $\hat{p}_{t_K}$ as the Normal distribution $\mathcal{N}(0,I_d)$
\STATE Sample $\hat{x}_K\sim\hat{p}_{t_K}$
\FOR{$k=K,K-1,\ldots,2$}
    \STATE Set $\lambda_k=\frac{e^{h_k+h_{k-1}}-1-(h_k+h_{k-1})}{2h_{k+1}}$
    \STATE Sample $\hat{x}^{+}_{k-0.25}\sim\mathcal{N}\left(e^{-h_{k+1}}\hat{x}_k,(1-e^{-2h_{k+1}})I_d\right)$ using fresh randomness given $\hat{x}'_k$
    \STATE $\hat{x}^{-}_{k-0.25}=2e^{-h_{k+1}}\hat{x}_k-\hat{x}^{+}_{k-0.25}$
    \STATE $\hat{s}^{m}_k=\frac{1}{2}\left(\hat{s}(t_{k+1},\hat{x}^{+}_{k-0.25})+\hat{s}(t_{k+1},\hat{x}^{-}_{k-0.25})\right)$
    \STATE $\hat{x}_{k-0.5}=e^{h_k+h_{k-1}}\hat{x}_k+(e^{h_k+h_{k-1}}-1)\hat{s}(t_k,\hat{x}_k)$
    \STATE $\hat{x}_{k-0.5}=\hat{x}_{k-0.5}-\lambda_k\left(e^{h_{k+1}}\hat{s}^{m}_k-\hat{s}(t_k,\hat{x}_k)\right)$
    \STATE Sample $\eta_k\sim\mathcal{N}(0,I_d)$ independently of the auxiliary points and of the past
    \STATE $\hat{x}_{k-1}=e^{-h_{k-1}}\hat{x}_{k-0.5}+\sqrt{1-e^{-2h_{k-1}}}\,\eta_k$
\ENDFOR
\STATE \textbf{Output} $\hat{x}_1$
\STATE $\hat{p}_{t_1}$ denotes the density of $\hat{x}_1$
\STATE $\hat{p}_{t_1,\ldots,t_K}$ denotes joint density of $(\hat{x}_1,\hat{x}_2,\ldots,\hat{x}_K)$
\end{algorithmic}
\end{algorithm}
\noindent
The two auxillary points use opposite signs of the same Gaussian noise and the approximate scores are averaged. This is done to control the resulting variation. The coefficient $\lambda_k$ is chosen so that the mean of the correction matches the second order term of the backward ODE step. These details are further discussed in Section \ref{sec_proof_sketch}. Each iteration requires three score evaluations: one at $(t_k,\hat{x}_k)$ and two at the auxiliary points at $t_{k+1}$. 
When we consider the error analysis w.r.t. the true reverse process and consider the local error aggregated in the considered interval (thus the starting point is same: $x_k$), we can see that each auxillary point has marginal $p_{t_{k+1}}$ after averaging over $x_k$ and the fresh Gaussian noise. Consequently, the score-estimation errors at the current and auxiliary points are controlled by the assumed \(L^2\) errors under the forward process marginals. \\

\noindent


\begin{theorem}
\label{main_theorem_non_smooth_auxiliary}
    Under assumptions \ref{assumption_score_est} and \ref{finite_moment}, for the generation process provided in Algorithm \ref{alg:1_auxiliary}, given $T\geq1$, $0<\delta<1$ and $K\geq2$, write $L=T+\log(\frac{1}{\delta})$. If $K+1\geq8dL$, there will exist a $c$ such that the discretization sequence $0<\delta=t_0<t_1<\cdots<t_K<t_{K+1}=T$ satisfies $h_k=t_k-t_{k-1}=c\min\{1,t_k\}$ for $1\leq k\leq K+1$, with $dc\leq\frac18$ and $c\leq\frac{L}{K+1}$. Denoting $\hat{p}_{t_k}$ as the marginal at $t_k$ for this algorithm, and $p_t$ as the distribution of the forward process (Eq. \ref{fwd_process}) at time $t$, the output distribution resulting from this process $\hat p_{t_1}$ will satisfy:
    \begin{align}
    \label{main_thm_eq_auxiliary}
        \KL{p_{t_1}}{\hat{p}_{t_1}}
        &\lesssim (d+m_2)e^{-T}+d^4Lc^4+T\varepsilon^2_{score} \\
        &\lesssim (d+m_2)e^{-T}+\frac{d^4\left(T+\log(\frac{1}{\delta})\right)^5}{K^4}+T\varepsilon^2_{score}. \nonumber
    \end{align}
where recall $x\lesssim y$ means there is some absolute constant $C$ such that $x\leq Cy$. The constant is independent of the data distribution, $d$, $T$, $\delta$ and $K$.
\end{theorem}

\noindent
The first term corresponds to the error due to initializing the algorithm from $\mathcal{N}(0,I_d)$, the second term corresponds to the error due to discretization and the third term is due to error in score estimation (Assumption \ref{assumption_score_est}). Before using $dc\leq\frac18$, the discretization contribution is bounded by $L(d^4c^4+d^5c^5+d^7c^7)$; the latter two terms are absorbed into $d^4Lc^4$ under this step size condition. The target is the perturbed data distribution $p_{t_1}$, with $t_1>\delta$. \\

\noindent
Based on this theorem we have the following corollary to understand the iteration complexity.

\begin{corollary}
\label{main_corollary_auxiliary}
    Under assumptions \ref{assumption_score_est} and \ref{finite_moment}, for $0<\varepsilon_{score}\leq1$, running the update scheme in Algorithm \ref{alg:1_auxiliary} for a total time $T=\max\left\{1,\log\left(\frac{d+m_2}{\varepsilon^2_{score}}\right)\right\}$, with the step size sequence $h_k=t_k-t_{k-1}=c\min\{t_k,1\}$ and
    \begin{align*}
        K=\Theta\left(\frac{d\left(T+\log(\frac{1}{\delta})\right)^{5/4}}{\sqrt{\varepsilon_{score}}}\right),
    \end{align*}
    where the constant is chosen sufficiently large to satisfy the step size condition in Theorem \ref{main_theorem_non_smooth_auxiliary}, achieves a $\mathrm{KL}$-divergence error of $O(T\varepsilon^2_{score})=\tilde{O}(\varepsilon^2_{score})$ with $K-1$ iterations and $3(K-1)$ score evaluations. Thus, the iteration complexity is $\tilde{O}\left(\frac{d}{\sqrt{\varepsilon_{score}}}\right)$.
\end{corollary}

\section{Proof sketch}
\label{sec_proof_sketch}
\noindent
Here, we provide a brief overview of the overall proof and references to lemmas controlling various error components. 
We first bound \(\operatorname{KL}(p_{t_1}\|\hat p_{t_1})\) by an initialization error and a sum of local conditional KL errors.
The local errors are decomposed to the error due to discretization and the error due to approximate score \cite{benton2023nearly, jain2025sharp, chen2023improved}. Our choice of discretization induces randomness since it feeds the antithetic pair $\hat x^\pm_{k-0.25}$ to the score and thus the discretization error gets split into bias and variation components (discussed below).
When the local comparison starts from \(x_k\sim p_{t_k}\), each auxiliary point has marginal \(p_{t_{k+1}}\). This allows Assumption \(\ref{assumption_score_est}\) to control the score-estimation errors at both the current and auxiliary query locations. For the variation component of discretization, we exploit change of measure and come up with novel analysis leading to fourth moment of the error term as against second moment (discussed below) and the bias component control is inspired from \cite{jain2025sharp}, extending the analysis for first order ODE discretization  to this second order approximation scheme inheriting upto fourth order spatial derivatives of the true score and controlled by extending the identities and inequalities developed there (discussed below).

\paragraph{Decomposition of error to local components.} Recalling the notations from Section \ref{setup_main} and considering the interval $[t_{k-1},t_k]$, 
\(p_{t_{k-1}\mid t_k}\) denotes the transition obtained by following the exact probability-flow ODE from \(t_k\) to \(t_{k-2}\), then applying forward OU noising for time \(h_{k-1}\). This chain has marginals \(p_{t_k}\), while \(\hat p_{t_{k-1}\mid t_k}\) denotes the algorithmic transition.
The KL chain rule and the data processing inequality can then decompose this error as (Lemma~\ref{lemma_second_KL_data_processing_ineq}):
\begin{align*}
 \KL{p_{t_1}}{\hat p_{t_1}}
 &\leq\KL{p_{t_K}}{\hat p_{t_K}}
 +\sum_{k=2}^K \mathbb E_{p_{t_k}}
   \KL{p_{t_{k-1}\mid t_k}(\cdot\mid x)}
      {\hat p_{t_{k-1}\mid t_k}(\cdot\mid x)}\,
\end{align*}
The algorithm starts with $\hat p_{t_K}$ as $\mathcal{N}(0,I_d)$ and thus the first term in the RHS can be controlled by $(d+m_2)e^{-T}$
(please refer Eq.\eqref{auxiliary_final_initialization_bound} in the appendix) \cite{benton2023nearly, jain2025sharp, chen2023improved}. For a fixed $x_k=x$, denoting $\tilde x_{k-0.5}$ as the update same as our algorithm but  with true
score  and the same auxiliary points $x^\pm_{k-0.25}$, and $x_{k-0.5}$ as the aftermath of the larger ODE step along the true dynamics to $t_{k-2}$, starting from $x_k$, we write:
\begin{align*}
 \hat x_{k-0.5}-x_{k-0.5}
 &=\underbrace{\mathbb E[\tilde x_{k-0.5}]-x_{k-0.5}}
       _{\text{bias component}}
 +\underbrace{\tilde x_{k-0.5}-\mathbb E[\tilde x_{k-0.5}]}
       _{\text{variation component}}+\underbrace{\hat x_{k-0.5}-\tilde x_{k-0.5}}
       _{\text{score estimation}}.
\end{align*}
\noindent
Since the true ODE Eq. \ref{eq:fode} and our proposed approximation scheme for the interval are followed by the same Gaussian noising step, 
their transition laws are $p_{t_{k-1}\mid t_k}(\cdot\mid x)
=\mathcal N\left(
e^{-h_{k-1}}x_{k-0.5},
(1-e^{-2h_{k-1}})I_d\right),$ and $\hat p_{t_{k-1}\mid t_k}(\cdot\mid x)
=\mathbb E\left[
\mathcal N\left(
e^{-h_{k-1}}\hat x_{k-0.5},
(1-e^{-2h_{k-1}})I_d\right)
\right]$ respectively.
For the approximate one, the expectation averages over the auxiliary points $( x^\pm_{k-0.25})$ to compute $\hat x_{k-0.5}$.
Using $e^{2h_{k-1}}-1\asymp h_k$ the conditional KL aggregated in each interval can be written as (Lemma \ref{conditional_KL_agg_lemma}):
\begin{align*}
\KL{p_{t_{k-1}\mid t_k}(\cdot\mid x)}
       {\hat p_{t_{k-1}\mid t_k}(\cdot\mid x)}\lesssim
 \underbrace{\frac{\|\mathbb E[\tilde x_{k-0.5}]
                         -x_{k-0.5}\|_2^2}{h_k}}
       _{\text{bias contribution}}+
 \underbrace{\frac{\mathbb E[
       \|\tilde x_{k-0.5}-\mathbb E[\tilde x_{k-0.5}]\|_2^4
       ]}{h_k^2}}
       _{\text{variation contribution}}
 +\underbrace{\frac{\mathbb E[
       \|\hat x_{k-0.5}-\tilde x_{k-0.5}\|_2^2]}{h_k}}
       _{\text{score estimation}}.
\end{align*}

\noindent
This decomposition arises by first using a sinusoidal normalized weight $\rho
=1+\frac12\sin\left(
\frac{2\langle\epsilon_k,\tilde x_{k-0.5}
-\mathbb E[\tilde x_{k-0.5}]\rangle}
{\sqrt{e^{2h_{k-1}}-1}}\right)
-\frac12\mathbb E\left[
\sin\left(
\frac{2\langle\epsilon_k,\tilde x_{k-0.5}
-\mathbb E[\tilde x_{k-0.5}]\rangle}
{\sqrt{e^{2h_{k-1}}-1}}\right)
\middle|\epsilon_k\right]$ to decompose the KL as follows (Eq. \ref{eq:weighted-jensen} in Appendix):
\begin{align}
&\KL{p_{t_{k-1}\mid t_k}(\cdot\mid x)}
       {\hat p_{t_{k-1}\mid t_k}(\cdot\mid x)} \leq
\mathbb E[\rho\log\rho]
+\frac{\mathbb E\|\hat x_{k-0.5}-x_{k-0.5}\|_2^2}
{2(e^{2h_{k-1}}-1)}
-\frac{\mathbb E\langle
\rho\epsilon_k,\hat x_{k-0.5}-x_{k-0.5}\rangle}
{\sqrt{e^{2h_{k-1}}-1}}
\label{temp_decom}
\end{align}
The main motivation behind this sinusoidal weight is to have a fourth moment term as against a second moment variance error term.
Using $\mathbb E[\rho\mid\epsilon_k]=1$, and the fact that Gaussian noise $\epsilon_k$ is independent of the auxiliary
points and satisfies $\epsilon_k\overset{d}=-\epsilon_k$ which combined with sine term and its conditional mean being odd in
$\epsilon_k$ give $\mathbb E[\rho\mid\tilde x_{k-0.5},\hat x_{k-0.5}]=1,
 \, \mathbb E[(\rho-1)^3]=0.$
Also, $|\sin u|\leq1$ gives $0\leq\rho\leq2$.
Using $|\sin u|\leq|u|$ to bound the second and fourth moments
of $\rho-1$, and expanding $\rho\log\rho$ with the odd moments
equal to zero, gives (Eq. \ref{eq:entropy-cost} in the Appendix, C is absolute constant):
\begin{align}
\mathbb E[\rho\log\rho]
\leq \mathbb E\left[\rho-1 + \frac{(\rho-1)^2}{2} - \frac{(\rho-1)^3}{6} + \frac{(\rho-1)^4}{2}\right] \leq
\frac{\mathbb E\|\tilde x_{k-0.5}
-\mathbb E[\tilde x_{k-0.5}]\|_2^2}
{2(e^{2h_{k-1}}-1)}
+C\frac{\mathbb E\|\tilde x_{k-0.5}
-\mathbb E[\tilde x_{k-0.5}]\|_2^4}
{(e^{2h_{k-1}}-1)^2},
\label{rho_log_rho}
\end{align}

\noindent
The first term in the RHS above ends up being cancelled. For this, let us now consider the correlation term (third term in Eq. \ref{temp_decom}). Gaussian integration by parts $\mathbb E_{\epsilon_k}
[\epsilon_k\sin(2\langle\epsilon_k,v\rangle)]
=2v e^{-2\|v\|^2}$ for $v \in \mathbb R^d$ gives an expression for $\mathbb E[\rho\epsilon_k|\tilde x_{k-0.5},\hat x_{k-0.5}]$ (Eq. \ref{eq:conditional-correlation}, Eq. \ref{eq:expected_diff_mani}) and
$\mathbb E[\tilde x_{k-0.5}
-\mathbb E[\tilde x_{k-0.5}]]=0$, $(1-e^{-2v})<2v$ gives:
\begin{align*}
&\frac{\mathbb E\|\tilde x_{k-0.5}
-\mathbb E[\tilde x_{k-0.5}]\|_2^2}
{e^{2h_{k-1}}-1}
-\frac{\mathbb E\left\langle
\rho\epsilon_k,\tilde x_{k-0.5}
-\mathbb E[\tilde x_{k-0.5}]\right\rangle}
{\sqrt{e^{2h_{k-1}}-1}}\\
&\quad=
\mathbb E\left[
\frac{\|\tilde x_{k-0.5}
-\mathbb E[\tilde x_{k-0.5}]\|_2^2}
{e^{2h_{k-1}}-1}
\left(1-\exp\left(
-\frac{2\|\tilde x_{k-0.5}
-\mathbb E[\tilde x_{k-0.5}]\|_2^2}
{e^{2h_{k-1}}-1}\right)\right)\right]\leq
2\frac{\mathbb E\|\tilde x_{k-0.5}
-\mathbb E[\tilde x_{k-0.5}]\|_2^4}
{(e^{2h_{k-1}}-1)^2}.
\end{align*}
The preceding calculation controls the correlation with
$\tilde x_{k-0.5}-\mathbb E[\tilde x_{k-0.5}]$. Similarly it can be extended to include the expected discretization and score errors, together with
Cauchy--Schwarz and Young's inequality give (Eq. \ref{final_mixed}):
\begin{align*}
\frac{\mathbb E\langle
 \rho\epsilon_k,\hat x_{k-0.5}-x_{k-0.5}\rangle}
 {\sqrt{e^{2h_{k-1}}-1}}&\geq
 \frac{\mathbb E\left\langle
 \overbrace{\tilde x_{k-0.5}-\mathbb E[\tilde x_{k-0.5}]}^U,
 \overbrace{\hat x_{k-0.5}-x_{k-0.5}}^D\right\rangle}
 {e^{2h_{k-1}}-1}
 -\frac{\mathbb E\left\|
 \overbrace{\mathbb E[\tilde x_{k-0.5}]-x_{k-0.5}
 +\hat x_{k-0.5}-\tilde x_{k-0.5}}^{D-U}\right\|_2^2}
 {2(e^{2h_{k-1}}-1)}\\
&\qquad-
 3\frac{\mathbb E\|\tilde x_{k-0.5}
 -\mathbb E[\tilde x_{k-0.5}]\|_2^4}
 {(e^{2h_{k-1}}-1)^2}.
\end{align*}
Now, substituting the bound above and the bound in Eq. \ref{rho_log_rho} in Eq. \ref{temp_decom}  along with using $\frac{1}{2}\mathbb E[\|U\|^2] +\frac{1}{2}\mathbb E[\|D\|^2] - \mathbb E[\langle U,D\rangle] = \frac{1}{2}\mathbb E[\|D-U\|^2]$ absorbs $\mathbb E[\|U\|^2]$ ($\mathbb E[\|U\|^4]$ remains) and rearranging terms in $D-U$ and bounding its second moment by second moment of the re-arranged components finally results RHS of Lemma \ref{conditional_KL_agg_lemma}.

\paragraph{Score estimation.}
When $x\sim p_{t_k}$, each auxiliary point
$\hat x^\pm_{k-0.25}$ has marginal $p_{t_{k+1}}$.
Thus the auxiliary score errors are measured under the same
distributions as in Assumption~\ref{assumption_score_est}.
The coefficients multiplying these errors are bounded by a
constant times $h_k$, so
Eq. \ref{auxiliary_score_error_bound} gives $\sum_{k=2}^K\frac1{h_k}\int_{\mathbb R^d}p_{t_k}(x)
 \mathbb E[\|\hat x_{k-0.5}-\tilde x_{k-0.5}\|_2^2\mid x]\,dx
\lesssim T\varepsilon_{score}^2$
see (Eq. \ref{auxiliary_final_score_error_sum}).
The assumption includes the auxiliary query at $t_{K+1}=T$.

\paragraph{Controlling the bias contribution (Lemma~\ref{lemma_auxiliary_conditional_bias}).}  For a given $x_k$, we first average over the auxiliary points $x^\pm_{k-0.25}$. Since they have the
same law given $x_k$:
\begin{align*}
\mathbb E[\tilde x_{k-0.5}]
&=e^{h_k+h_{k-1}}x_k+(e^{h_k+h_{k-1}}-1)s(t_k,x_k)-
\frac{e^{h_k+h_{k-1}}-1-h_k-h_{k-1}}{2h_{k+1}}
\left[
e^{h_{k+1}}\mathbb E[
s(t_{k+1}, x^+_{k-0.25})]-s(t_k,x_k)
\right].
\end{align*}
The correction is chosen to match the first-order change of the
score along the true update. Specifically, the Fokker Planck Eq. \ref{fpe_true} results in the following evolution PDE for score function (Eq. \ref{eq:bias-score-identity}):
\begin{align}
&\partial_t s(t,x)-x\cdot\nabla s(t,x)
-s(t,x)\cdot\nabla s(t,x)=s(t,x)+\Delta s(t,x)+(\nabla s(t,x))s(t,x).
\label{main_paper_score_pde}
\end{align}
The left hand side is the derivative of the score along the true probability flow ODE (Eq. \ref{eq:fode}): $\frac{d}{dt}s(t,x(t))$. For the forward queries $x_{k-0.25}^{\pm}$, the corresponding OU process (Eq. \ref{fwd_query_ou})
$x(t)^{\pm}$ started at $x_k$ at time $t_k$, It\^o's formula (Eq. \ref{auxiliary_general_multivariate_ito}) on this expectation gives (Eq. \ref{first_deriv_calc}):
\begin{align*}
&\left.\frac{d}{dt}
 \mathbb E[e^{t-t_k}s(t,x(t)^+)]\right|_{t=t_k}=
2s(t_k,x_k)+2\Delta s(t_k,x_k)
+2(\nabla s(t_k,x_k))s(t_k,x_k).
\end{align*}
Since the true PF ODE (Eq. \ref{eq:fode}) satisfies
$dx(t)=-x(t)dt-s(t,x(t))dt$, so exponential
integration gives $x_{k-0.5}
=e^{h_k+h_{k-1}}x
+\int_{t_{k-2}}^{t_k}
 e^{t-t_{k-2}}s(t,x(t))\,dt$.
By Eq. \ref{main_paper_score_pde} above, the linear term in the backward
score expansion is
$(t-t_k)[s(t_k,x)+\Delta s(t_k,x)
+(\nabla s(t_k,x))s(t_k,x)]$.
Its contribution to the integral is therefore:
\begin{align*}
&\int_{t_{k-2}}^{t_k}(t-t_k)e^{t-t_{k-2}}
 \bigl[s(t_k,x)+\Delta s(t_k,x)
       +(\nabla s(t_k,x))s(t_k,x)\bigr]\,dt\\
&\quad=
-\bigl(e^{h_k+h_{k-1}}-1-h_k-h_{k-1}\bigr)
\bigl[s(t_k,x)+\Delta s(t_k,x)
      +(\nabla s(t_k,x))s(t_k,x)\bigr].
\end{align*}
The factor $2$ in the forward-query derivative requires the
denominator to be $2h_{k+1}$. The unmatched terms are therefore the second-derivative Taylor
remainders, which are again expressed in terms of first order time derivative and fourth order spatial derivative based on the above score evolution PDE (Eq. \ref{main_paper_score_pde}) in Eq. \ref{second_deriv_score}, Eq. \ref{second_deriv_calc} respectively. Eq. \ref{taylor_cancellation} shows this cancellation and the residual second order derivative terms. Finally applying Cauchy Scwartz, after this first order cancellation and expressing the second order derivative terms in first order time and upto fourth order spatial derivative, bounds this error $\mathbb E
\left\|\mathbb E[\tilde x_{k-0.5}]-x_{k-0.5}\right\|_2^2$ by $h_k^5$ times the integrals of these terms over $[t_{k-2},t_k]$ and $[t_k,t_{k+1}]$ (RHS of Lemma \ref{lemma_auxiliary_conditional_bias}).
Lemma~\ref{lemma_auxiliary_bias_spatial_bound} then eliminates
the remaining time derivatives using the score PDE
(Eq. \ref{main_paper_score_pde}). The identities in Eq.
\ref{auxiliary_second_flow_spatial} and Eq.
\ref{auxiliary_second_query_spatial} reduce the two
second-derivative terms to the following five spatial
expressions. These involve derivatives of the true score
up to order four, or of the density $p_t$ up to order five.
It therefore suffices to control their expected squared norms:
\begin{gather}
s(t,x),\,
\nabla\left(\frac{\Delta p_t(x)}{p_t(x)}\right)
-(\nabla s(t,x))s(t,x), \, 
(\nabla s(t,x))
 \nabla \left(\frac{\Delta p_t(x)}{p_t(x)}\right)
-(\nabla s(t,x))^2s(t,x),
\nonumber \\
\nabla \|\nabla s(t,x)\|_F^2, \nabla \Delta\left(\frac{\Delta p_t(x)}{p_t(x)}\right)
+\nabla \bigl(s(t,x)^\top(\nabla s(t,x))s(t,x)\bigr)
\label{rep_list}
\end{gather}

\paragraph{$d^4$ control of these spatial derivatives.} A naive calculation using Gaussian moments (Lemma \ref{lemma_auxiliary_higher_spatial_derivatives}) will lead to $d^5$ dependence of the highest order term from the squared norms of the terms above and the final $d^{1.25}$ dependence similar to \cite{li2024provable}. To preserve the linear $d$ dependence, we take inspiration from \cite{jain2025sharp} where the analysis begins with the identity $-\frac{d}{dt}\mathbb E[e^{-2t}\left\|s(t,x_t)\right\|^2] = 2e^{-2t}\mathbb E[\left\|\nabla s(t,x)\right\|_F^2]$ and then further extends this framework to the second order spatial derivative, reducing the dimension dependence from $d^{1.5}$ to $d$ in this ODE + noising setup. 
The key is to control the squared spatial gradients after
integration in time using one gradient order lower terms. We now extend this analysis for our use case containing upto fourth order spatial derivatives in score terms as discussed above. For example, consider the evolution (partial derivative w.r.t time) of term $\left(\frac{\nabla^m p_t(x)}{p_t(x)}\right)$ calculated in Lemma \ref{lemma_auxiliary_density_ratio_evolution}. Combining this with integration by parts leads us to:
\[
-\frac{d}{dt}\left[
e^{-8t}\mathbb E_{x\sim p_t}
 \left|\frac{\Delta_x^2p_t(x)}{p_t(x)}\right|^2
\right]
=
2e^{-8t}\mathbb E_{x\sim p_t}
 \left\|\nabla_x\left(
 \frac{\Delta_x^2p_t(x)}{p_t(x)}\right)\right\|_2^2.
\]
Integrating this identity for the target interval then gives:
\begin{align*}
&\int_{t_{k-2}}^{t_{k+1}}\mathbb E_{x\sim p_t}
 \left\|\nabla_x\left(
 \frac{\Delta_x^2p_t(x)}{p_t(x)}\right)\right\|_2^2\,dt\lesssim
\mathbb E_{x\sim p_{t_{k-2}}}
 \left|\frac{\Delta_x^2p_{t_{k-2}}(x)}
 {p_{t_{k-2}}(x)}\right|^2
\lesssim\frac{d^4}{(1-e^{-2t_{k-2}})^4}.
\end{align*}
The first inequality uses
$t_{k+1}-t_{k-2}\leq3/8$ to remove the exponential weights;
the second uses
Lemma~\ref{lemma_auxiliary_higher_spatial_derivatives}.
Thus, the term containing integral of fifth order spatial gradient of the law $p_t$ is bounded by its fourth order spatial gradient term. 
The remaining expressions contain squared spatial gradients
multiplied by factors involving the score and its Jacobian. For example, 
differentiating $\nabla s(t,x)
=
\frac{\nabla^2p_t(x)}{p_t(x)}
-s(t,x)s(t,x)^\top,$ (Eq. \eqref{auxiliary_score_jacobian_density})
gives (Eq. \eqref{auxiliary_retained_mixed_squares}):
\begin{align*}
\left\|\nabla_x\|\nabla_xs(t,x)\|_F^2\right\|_2^2
&\leq
8\|\nabla_xs(t,x)\|_F^2
 \left\|\nabla_x\left(
 \frac{\nabla_x^2p_t(x)}{p_t(x)}\right)\right\|_F^2
+32\|s(t,x)\|_2^2\|\nabla_xs(t,x)\|_F^4;
\end{align*}
These simplifications are provided in Lemma~\ref{lemma_auxiliary_retained_spatial_gradients}.
Now to control the time integral of such mixed terms, consider a representative product from the
Eq. \eqref{auxiliary_retained_fourth_order_gradient}:
$\|s(t,x)\|_2^2
\|\nabla_x(\nabla_x\Delta_xp_t(x)/p_t(x))\|_F^2$.
Applying the same evolution and integration-by-parts calculation
gives:
\begin{align*}
&-\frac{d}{dt}\mathbb E_{p_t(x)}\Biggl[ \left(
 \frac{e^{-2t}(e^{2t_{k-2}}-1)}d\|s(t,x)\|_2^2+
 \frac{e^{-6t}(e^{2t_{k-2}}-1)^3}{d^3}
 \left\|\frac{\nabla_x\Delta_xp_t(x)}{p_t(x)}\right\|_2^2
 \right)^2\Biggr]\,\\
&\quad\geq
 \frac{4e^{-8t}(e^{2t_{k-2}}-1)^4}{d^4}
 \mathbb E_{x\sim p_t}\left[
 \|s(t,x)\|_2^2
 \left\|\nabla_x\left(
 \frac{\nabla_x\Delta_xp_t(x)}{p_t(x)}\right)\right\|_F^2
 \right]
\end{align*}
At $t=t_{k-2}$, term being differentiated in the LHS is bounded
by the fourth moment of the score and
Lemma~\ref{lemma_auxiliary_higher_spatial_derivatives}. Integrating with respect to time thereby leads to:
\[
\int_{t_{k-2}}^{t_{k+1}}\mathbb E_{x\sim p_t}\left[
 \|s(t,x)\|_2^2
 \left\|\nabla_x\left(
 \frac{\nabla_x\Delta_xp_t(x)}{p_t(x)}\right)\right\|_F^2
 \right]\,dt
\lesssim\frac{d^4}{(1-e^{-2t_{k-2}})^4}.
\]
Lemma~\ref{lemma_auxiliary_weighted_gradient_integral} carries out
this calculation with all the required score and law terms
included in the sum. Specifically, Eq.
\eqref{auxiliary_expanded_weighted_gradient_integral} controls the
remaining products given the reductions in
Lemma~\ref{lemma_auxiliary_retained_spatial_gradients}.
Together with the lower-order bounds
$d/(1-e^{-2t_{k-2}})$ and
$d^2/(1-e^{-2t_{k-2}})^2$ for the first two expressions in the list \ref{rep_list} above,
this gives the integrated $d^4$ bound in
Lemma~\ref{lemma_auxiliary_integrated_second_derivatives}.
Substituting these bounds into RHS of the Lemma \ref{lemma_auxiliary_bias_spatial_bound} (Eq. \ref{auxiliary_bias_spatial_bound}) discussed above 
gives the desired control for $\mathbb E
\left\|\mathbb E[\tilde x_{k-0.5}]-x_{k-0.5}\right\|_2^2
\lesssim \frac{h_k^5d^4}{(1-e^{-2t_{k-2}})^4}$
(the time-integral form is retained when summing the local
errors to obtain the sharper total error bound needed for
the final linear dimension dependence
).

\paragraph{Controlling the variation contribution.} This is contained in Lemma \ref{lemma_auxiliary_centered_conc}. Recall, when analysing the local error for the interval, $x_k$ is fixed so expectations below are conditional on it. Since $\frac{e^{h_k+h_{k-1}}-1-h_k-h_{k-1}}{2h_{k+1}}
\lesssim h_k$, we have
$
\|\tilde x_{k-0.5}-\mathbb E[\tilde x_{k-0.5}]\|_2
\lesssim  \frac{h_k}{2}
\left\|
 s(t_{k+1},x^+_{k-0.25})
+s(t_{k+1},x^-_{k-0.25})
-\mathbb E[
 s(t_{k+1},x^+_{k-0.25})
+s(t_{k+1},x^-_{k-0.25})]
\right\|_2
$
(Eq. \ref{eq:antithetic-centering}). By adding and subtracting $s(t_k,x_k)$, applying Jensen's inequality and the triangle inequality for fourth power gives (Eq. \ref{centering_est}):
\begin{align}
    \label{fourth_moment_bound}
    \mathbb E\left\|\tilde x_{k-0.5}
-\mathbb E[\tilde x_{k-0.5}]\right\|_2^4
\lesssim h_k^4\,
\mathbb E\left\|
\frac{e^{h_{k+1}}}{2}\sum_{\pm}
s(t_{k+1},x^\pm_{k-0.25})-s(t_k,x_k)
\right\|_2^4.
\end{align}
Realize the auxiliary pair $x^\pm_{k-0.25}$ through two forward OU paths (Eq. \ref{fwd_process}) driven
by a common Brownian motion, with opposite signs and increments
after $t_k$ independent of $x_k$: $dx(t)^\pm=-x(t)^\pm\,dt\pm\sqrt2\,dw_t,
x(t_k)^\pm=x_k,
x(t_{k+1})^\pm= x^\pm_{k-0.25}.$ 
Each path has marginal $p_t$. It\^o's formula (Eq. \ref{auxiliary_general_multivariate_ito}) gives:
\begin{align}
d\left[\frac{e^{t-t_k}}2\sum_{\pm}s(t,x(t)^\pm)\right]&=
e^{t-t_k}\sum_{\pm}
\bigl[s(t,x(t)^\pm)+\Delta_xs(t,x(t)^\pm)
+(\nabla_xs(t,x(t)^\pm))s(t,x(t)^\pm)\bigr]\,dt \nonumber\\
&\qquad+
\frac{e^{t-t_k}}{\sqrt2}
\bigl[\nabla_xs(t,x(t)^+)-\nabla_xs(t,x(t)^-)\bigr]\,dw_t.
\label{first_ito_variation}
\end{align}
Thus the opposite noises produce a difference of Jacobians.
This difference is zero at $t=t_k$, since both paths start at $x_k$. To estimate its subsequent change, we need Ito's formulae again: \[
d\bigl[\nabla_xs(t,x(t)^\pm)\bigr]
=
\Bigl[
\partial_t\nabla_xs(t,x)
-x\cdot\nabla_x(\nabla_xs(t,x))
+\Delta_x\nabla_xs(t,x)
\Bigr]_{x=x(t)^\pm}\,dt\pm\sqrt2\sum_{\ell=1}^d
\partial_{x_\ell}\nabla_xs(t,x(t)^\pm)\,dw_{t,\ell}.
\]
For that, we first differentiate the score PDE discussed above (Eq. \ref{main_paper_score_pde}):
\begin{align*}
&\partial_t\nabla_xs(t,x)
-x\cdot\nabla_x(\nabla_xs(t,x))
+\Delta_x\nabla_xs(t,x)=
2\nabla_xs(t,x)+2\nabla_x\Delta_xs(t,x)
+2\nabla_x\bigl((\nabla_xs(t,x))s(t,x)\bigr).
\end{align*}
Now, applying It\^o's formula for $d\left[
\nabla s(t,x(t)^+)-\nabla s(t,x(t)^-)
\right]$ gives
the difference of the terms in RHS above for each as the drift term. The opposite noises make
the Brownian term contain the sum
$\sqrt2[\nabla_x^2s(t,x(t)^+)+\nabla_x^2s(t,x(t)^-)]$. Refer Eq. \ref{ito_jacobian} for the complete expression. 
Since the Jacobian difference starts at zero, H\"older's inequality
for its time integral and
Burkholder--Davis--Gundy
inequality followed by Cauchy--Schwarz (Eq. \ref{auxiliary_martingale_fourth}) for its stochastic integral give (Eq. \ref{auxiliary_jacobian_difference_fourth}):
\begin{align*}
&\mathbb E\|\nabla_xs(t,x(t)^+)-\nabla_xs(t,x(t)^-)\|_F^4\\
&\quad\lesssim
(t-t_k)^3\int_{t_k}^{t}\mathbb E_{x\sim p_u}
\left\|\nabla_xs(u,x)+\nabla_x\Delta_xs(u,x)
+\nabla_x\bigl((\nabla_xs(u,x))s(u,x)\bigr)\right\|_F^4\,du+
(t-t_k)\int_{t_k}^{t}\mathbb E_{x\sim p_u}
\|\nabla_x^2s(u,x)\|_F^4\,du;
\end{align*}
We now integrate Eq. \ref{first_ito_variation} over
$[t_k,t_{k+1}]$ to express the RHS (inside expectation) in Eq. \ref{fourth_moment_bound} as a time integral and a stochastic integral. Again applying H\"older's inequality to the time integral and Burkholder--Davis--Gundy
inequality followed by Cauchy--Schwarz (Eq. \ref{auxiliary_martingale_fourth}) for the stochastic integral and then inserting the preceding Jacobian-difference estimate
gives Eq. \ref{auxiliary_score_average_fourth}. 
After including the factor $h_k^4$ from
Eq. \ref{fourth_moment_bound}, the time integral term in Eq. \ref{first_ito_variation} ends up contributing
a coefficient $h_k^4h_{k+1}^3\lesssim h_k^7$.
For the stochastic integral, the Jacobian-difference bound
gives the two coefficients
$h_k^4h_{k+1}\int_{t_k}^{t_{k+1}}(t-t_k)\,dt
\lesssim h_k^7$
and
$h_k^4h_{k+1}\int_{t_k}^{t_{k+1}}(t-t_k)^3\,dt
\lesssim h_k^9$.
Together, these give the RHS of
Lemma~\ref{lemma_auxiliary_centered_conc}:

\begin{align*}
&h_k^7\int_{t_k}^{t_{k+1}}\mathbb E_{x\sim p_t}
\Bigl[
\|s(t,x)+\Delta_xs(t,x)+(\nabla_xs(t,x))s(t,x)\|_2^4
+\|\nabla_x^2s(t,x)\|_F^4
\Bigr]\,dt\\
&\qquad+
h_k^9\int_{t_k}^{t_{k+1}}\mathbb E_{x\sim p_t}
\left\|\nabla_xs(t,x)+\nabla_x\Delta_xs(t,x)
+\nabla_x\bigl((\nabla_xs(t,x))s(t,x)\bigr)\right\|_F^4\,dt.
\end{align*}
Dividing by $h_k^2$ gives the corresponding bound on the
variation contribution contribution to KL for the considered interval (Eq. \ref{eq:conditional-kl-bound}).
To control fourth moments using estimates for squared spatial
gradients, we write each fourth power as the product of two
squared norms and bound the two factors differently.
Multiplying these bounds pointwise preserves the squared
spatial gradients needed for the integration-by-parts estimate.
For example, 
differentiating the identity $\nabla s(t,x)
=
\frac{\nabla^2p_t(x)}{p_t(x)}
-s(t,x)s(t,x)^\top$ (Eq. \eqref{auxiliary_score_jacobian_density}) and applying the quotient rule give:
\begin{align*}
\|\nabla_x^2s(t,x)\|_F^2
&\lesssim
\frac{\|\nabla_x^3p_t(x)\|_F^2
+\|\nabla_x^2p_t(x)\|_F^2\|s(t,x)\|_2^2}{p_t(x)^2}
+\|s(t,x)\|_2^6,\\
\|\nabla_x^2s(t,x)\|_F^2
&\lesssim
\left\|\nabla_x\left(
\frac{\nabla_x^2p_t(x)}{p_t(x)}\right)\right\|_F^2
+\|s(t,x)\|_2^2\|\nabla_xs(t,x)\|_F^2.
\end{align*}

\noindent
To see how integration by parts controls their product, let
$f(t,x)\geq1$ denote the first bracket in
\eqref{auxiliary_expanded_weighted_gradient_integral}, with
fixed lower time $t_k$. Multiply the first bound above by
$e^{-6t}(e^{2t_k}-1)^3/d^3$ and the second bound by
$e^{-4t}(e^{2t_k}-1)^2/d^2$.
The three terms in the first bound are then bounded by $f(t,x)$,
$f(t,x)^2$, and $f(t,x)^3$, while the two gradient terms in the second bound
have remaining factors 
at most $1$ and $f(t,x)$, after extracting the weights that will be attached to them as shown below.
Their product therefore has factors at most $f(t,x)^3$
and $f(t,x)^4$, both bounded by $f(t,x)^9$ (since $f(t,x)\geq 1$).
The integration-by-parts calculation in
Lemma~\ref{lemma_auxiliary_weighted_gradient_integral} then gives (Eq. \ref{ibp_fourth_moment}):
\begin{align*}
&\frac{e^{-10t}(e^{2t_k}-1)^5}{d^5}
 \mathbb E_{p_t}\|\nabla_x^2s(t,x)\|_F^4\\
&\quad\lesssim
\mathbb E_{p_t}\Biggl[
f(t,x)^9\Biggl(
\frac{e^{-4t}(e^{2t_k}-1)^2}{d^2}
\left\|\nabla_x\left(
\frac{\nabla_x^2p_t(x)}{p_t(x)}\right)\right\|_F^2
+\frac{e^{-2t}(e^{2t_k}-1)}d
\|\nabla_xs(t,x)\|_F^2
\Biggr)\Biggr] \leq
-\frac1{20}\frac{d}{dt}\mathbb E_{p_t}f(t,x)^{10}.
\end{align*}
Thus the squared gradients remaining in our product are
controlled by the decrease of the tenth moment of $f(t,x)$.
Integrating over $[t_k,t_{k+1}]$, dropping the negative contribution of moment at $t_{k+1}$ in the RHS, and using
$\mathbb E_{p_{t_k}}f(t_k,x)^{10}\lesssim1$ bounds the
fourth-moment integral as (using $t-t_k \leq 1/8$):
\[
\int_{t_k}^{t_{k+1}}
\mathbb E_{p_t}\|\nabla_x^2s(t,x)\|_F^4\,dt
\lesssim\frac{d^5}{(1-e^{-2t_k})^5}.
\]
All the other terms are controlled similarly (please refer Lemma \ref{lemma_auxiliary_weighted_gradient_integral}, Eq. \ref{auxiliary_fourth_moment_density_bound}, Eq.  \ref{auxiliary_fourth_moment_retained_bound}) finally leading to: 
\[
\frac{\mathbb E\left\|\tilde x_{k-0.5}
-\mathbb E[\tilde x_{k-0.5}]\right\|_2^4}{h_k^2}
\lesssim
\frac{h_k^5d^5}{(1-e^{-2t_k})^5}
+\frac{h_k^7d^7}{(1-e^{-2t_k})^7}.
\]


\paragraph{Aggregation (\ref{auxiliary_summing_interval_bounds_subsec}).}
Similar to previous works  \cite{jain2025sharp, benton2024nearly, chen2023improved}, the discretization sequence considered in Theorem \ref{main_theorem_non_smooth_auxiliary} satisfies $h_k=c\min\{1,t_k\}$,
$c\leq[T+\log(1/\delta)]/(K+1)$, and $dc\leq1/8$. Group the grid times $t_k$, $2\leq k\leq K$, into
$[2^{-j-1},2^{-j})$ below $1$ and $[1+j,2+j)$ at or
above $1$, for $j\geq0$.
There are $O(T+\log(1/\delta))$ nonempty buckets by
Eq. \ref{auxiliary_analysis_interval_count}.
For each bucket, summing the retained time-integral bounds
as in Eq. \ref{auxiliary_discretization_sum_one_interval}
bounds the total discretization contribution by:
\[
\underbrace{d^4c^4}_{\text{discretization bias}}
+\underbrace{d^5c^5+d^7c^7}_{\text{discretization variance}}
\lesssim d^4c^4,
\]
where the last inequality uses $dc\leq1/8$.
Summing over the buckets, substituting the bound on $c$, and adding
the initialization and score errors from
Eq. \ref{auxiliary_final_initialization_bound} and
Eq. \ref{auxiliary_final_score_error_sum} finally give:
\[
\KL{p_{t_1}}{\hat p_{t_1}}
\lesssim(d+m_2)e^{-T}
+\frac{d^4[T+\log(1/\delta)]^5}{K^4}
+T\varepsilon_{score}^2.
\]

\section{Conclusion}
\noindent
In this work, we develop a second order discretization for
diffusion sampling that achieves
$\widetilde O(d/\sqrt{\varepsilon})$ iteration complexity
for $O(\varepsilon^2)$ KL error relative to the smoothed
target distribution. The guarantee requires only a finite second
moment and $L^2$-accurate score estimates, without additional
smoothness assumptions. Our construction uses antithetic
forward queries to estimate the second order ODE correction
while controlling the resulting bias and variation. These results suggest studying whether similar ideas can
provide convergence guarantees for randomized midpoint
\cite{zhang2025sublinear} and Poisson midpoint
\cite{kandasamy2024poisson} discretizations under the same
minimal assumptions. Another direction is to investigate
whether this antithetic discretization framework can achieve
sublinear dimension dependence with KL guarantees, and what
tradeoffs with target accuracy and score estimation error
this would require. Extending the construction and analysis
to higher order Runge--Kutta methods is another direction
for future work.


{\small
\bibliographystyle{plain}
\bibliography{egbib}
}

\newpage
\tableofcontents
\appendix

\newpage

\section{Proof of Main Theorem}

\subsection{Bounding $\KL{p_{t_1}}{\hat{p}_{t_1}}$ as aggregation of L2 error for each interval}
\label{wass_kl_subsec}

\noindent

\begin{lemma} Consider the update interval $[t_{k-1},t_k]$, starting from $x_k=x$ with $h_{k-1}>0$ and let $x_{k-0.5}$ be generated using the true Probability Flow ODE for step length $h_{k}+h_{k-1}$ starting from $x_k$, and $\tilde x_{k-0.5}$ be
corresponding point generated using our proposed discretization scheme but using true score and the same auxillary points as $\hat x_{k-0.5}$ which is generated by running the proposed discretization scheme with approximated score starting from $x_k=x$ (all expectations below will be conditioned on this $x_k=x$. Conditioning on another variable is additional to this). For an independent noise $\epsilon_k\sim\mathcal N(0,I_d)$, the transitions for the true and implemented processes (denoted as $p_{t_{k-1}|t_{k}}$ and $\hat p_{t_{k-1}|t_{k}}$ respectively) can be written as:
\begin{align*}
p_{t_{k-1}\mid t_k}(\cdot\mid x)
&=\operatorname{Law}\!\left(
e^{-h_{k-1}}x_{k-0.5}
+\sqrt{1-e^{-2h_{k-1}}}\,\epsilon_k\right),\\
\hat p_{t_{k-1}\mid t_k}(\cdot\mid x)
&=\operatorname{Law}\!\left(
e^{-h_{k-1}}\hat x_{k-0.5}
+\sqrt{1-e^{-2h_{k-1}}}\,\epsilon_k\right).
\end{align*}
and the aggregate KL divergence can be bounded as:
\begin{align}
&\operatorname{KL}\!\left(
p_{t_{k-1}\mid t_k}(\cdot\mid x)
\,\middle\|\,
\hat p_{t_{k-1}\mid t_k}(\cdot\mid x)\right)
\le
2\frac{\|\mathbb E\tilde x_{k-0.5}-x_{k-0.5}\|^2}
       {e^{2h_{k-1}}-1}
+27\frac{\mathbb E\|\tilde x_{k-0.5}
                    -\mathbb E\tilde x_{k-0.5}\|^4}
        {(e^{2h_{k-1}}-1)^2}
+
2\frac{\mathbb E\|\hat x_{k-0.5}-\tilde x_{k-0.5}\|^2}
       {e^{2h_{k-1}}-1}.
\label{eq:conditional-kl-bound}
\end{align}
\label{conditional_KL_agg_lemma}
\end{lemma}

\begin{proof} 
We know that $p_{t_{k-1}|t_{k}} (\cdot |x)$ is just a Gaussian with mean $e^{-h_{k-1}}x_{k-0.5}$ and Covariance $((1-e^{-2h_{k-1}})I_d)$ where $I_d$ is the d-dimensional Identity matrix. For $\hat p_{t_{k-1}|t_k} (\cdot | x)$, we can calculate it by averaging over the randomness to generate $\hat x_{k-0.5}$ as follows:
\begin{align*}
    \hat p_{t_{k-1}|t_k} (y | x) =  \frac{\mathbb E\exp \left(-\frac{\|y-e^{-h_{k-1}}\hat x_{k-0.5}\|^2}{2(1-e^{-2h_{k-1}})}\right)}{\left(2\pi(1-e^{-2h_{k-1}})\right)^{d/2}}
\end{align*}
This results in:
\begin{align}
    \operatorname{KL}\!\left(
p_{t_{k-1}\mid t_k}(\cdot\mid x)
\,\middle\|\,
\hat p_{t_{k-1}\mid t_k}(\cdot\mid x)\right) &= \int_{\mathbb R^d} p_{t_{k-1}|t_k}(y|x) \log \left(\frac{p_{t_{k-1}|t_k}(y|x)}{\hat p_{t_{k-1}|t_k}(y|x)}\right)dy \nonumber \\
&= -\int_{\mathbb R^d} p_{t_{k-1}|t_k}(y|x) \log \left(\mathbb E\exp \left(\frac{\|y- e^{-h_{k-1}}x_{k-0.5}\|^2- \|y-e^{-h_{k-1}}\hat x_{k-0.5}\|^2}{2(1-e^{-2h_{k-1}})}\right)\right)dy \nonumber \\
&=-\mathbb E\log\mathbb E\!\left[
\exp\!\left(
\frac{\langle\epsilon_k,\hat x_{k-0.5}-x_{k-0.5}\rangle}
     {\sqrt{e^{2h_{k-1}}-1}}
-\frac{\|\hat x_{k-0.5}-x_{k-0.5}\|^2}
      {2(e^{2h_{k-1}}-1)}
\right)\middle|\epsilon_k\right] \nonumber \\
& \leq \mathbb E[\rho\log\rho]
+\frac{\mathbb E\|\hat x_{k-0.5}-x_{k-0.5}\|^2}
      {2(e^{2h_{k-1}}-1)}
-\frac{\mathbb E\langle\rho\epsilon_k,
                         \hat x_{k-0.5}-x_{k-0.5}\rangle}
      {\sqrt{e^{2h_{k-1}}-1}}
      \label{eq:weighted-jensen}
\end{align}
where in the last step we have used Jensen's inequality in the inner expectation conditioned on $\epsilon_k$ by multiplying and dividing by $\rho \geq 0$ which is a normalized weight such that $\mathbb E[\rho|\epsilon_k]=1$, $\mathbb E[\rho|\tilde x_{k-0.5},\hat{x}_{k-0.5}]=1$. Now, we select $\rho$ as follows:
\begin{align}
\rho
={}&1+\frac12\sin\!\left(
\frac{2\langle\epsilon_k,
       \tilde x_{k-0.5}-\mathbb E\tilde x_{k-0.5}\rangle}
     {\sqrt{e^{2h_{k-1}}-1}}\right)
-\frac12\mathbb E\!\left[
\sin\!\left(
\frac{2\langle\epsilon_k,
       \tilde x_{k-0.5}-\mathbb E\tilde x_{k-0.5}\rangle}
     {\sqrt{e^{2h_{k-1}}-1}}\right)
\middle|\epsilon_k\right].
\label{eq:bounded-density}
\end{align}
It can easily checked that this candidate satisfies all the conditions. Now, for the first term in Eq. \ref{eq:weighted-jensen}, we can bound it using the following simple identity (also, since $\rho-1$ is odd in $\epsilon_k$):
\[
\frac{(1+u)\log(1+u)+(1-u)\log(1-u)}2
\le\frac{u^2+u^4}{2},
\qquad |u|\le1,
\]
The symmetry of the Gaussian distribution will lead to:
\[
\mathbb E[\rho\log\rho]
\le\frac12\mathbb E(\rho-1)^2
   +\frac12\mathbb E(\rho-1)^4.
\]
For the first term, we have:
\[
\begin{aligned}
\mathbb E(\rho-1)^2
&=
\frac14\mathbb E\sin^2\!\left(
\frac{2\langle\epsilon_k,
\tilde x_{k-0.5}-\mathbb E\tilde x_{k-0.5}\rangle}
{\sqrt{e^{2h_{k-1}}-1}}
\right) -
\frac14\mathbb E\left(
\mathbb E\!\left[
\sin\!\left(
\frac{2\langle\epsilon_k,
\tilde x_{k-0.5}-\mathbb E\tilde x_{k-0.5}\rangle}
{\sqrt{e^{2h_{k-1}}-1}}
\right)\middle|\epsilon_k\right]
\right)^2
\\
&\le
\frac14\mathbb E\sin^2\!\left(
\frac{2\langle\epsilon_k,
\tilde x_{k-0.5}-\mathbb E\tilde x_{k-0.5}\rangle}
{\sqrt{e^{2h_{k-1}}-1}}
\right)
\le
\frac{\mathbb E\langle\epsilon_k,
\tilde x_{k-0.5}-\mathbb E\tilde x_{k-0.5}\rangle^2}
{e^{2h_{k-1}}-1}
=
\frac{\mathbb E\|\tilde x_{k-0.5}
-\mathbb E\tilde x_{k-0.5}\|^2}
{e^{2h_{k-1}}-1}.
\end{aligned}
\]
The second inequality uses \(|\sin u|\le |u|\).
For the last equality, conditioned on \(\tilde x_{k-0.5}\), we will have $\mathbb E_{\epsilon_k}\langle\epsilon_k,v\rangle^2=\|v\|^2$
for each fixed vector \(v\). For the second term, using \(|a-b|^4\le8(|a|^4+|b|^4)\), we will have:
\[
\begin{aligned}
\mathbb E(\rho-1)^4
&=
\frac1{16}\mathbb E\left|
\sin\!\left(
\frac{2\langle\epsilon_k,
\tilde x_{k-0.5}-\mathbb E\tilde x_{k-0.5}\rangle}
{\sqrt{e^{2h_{k-1}}-1}}
\right)
-\mathbb E\!\left[
\sin\!\left(
\frac{2\langle\epsilon_k,
\tilde x_{k-0.5}-\mathbb E\tilde x_{k-0.5}\rangle}
{\sqrt{e^{2h_{k-1}}-1}}
\right)\middle|\epsilon_k\right]
\right|^4
\\
&\le
\frac12\mathbb E\left|
\sin\!\left(
\frac{2\langle\epsilon_k,
\tilde x_{k-0.5}-\mathbb E\tilde x_{k-0.5}\rangle}
{\sqrt{e^{2h_{k-1}}-1}}
\right)\right|^4
+
\frac12\mathbb E\left|
\mathbb E\!\left[
\sin\!\left(
\frac{2\langle\epsilon_k,
\tilde x_{k-0.5}-\mathbb E\tilde x_{k-0.5}\rangle}
{\sqrt{e^{2h_{k-1}}-1}}
\right)\middle|\epsilon_k\right]
\right|^4
\\
&\le
\mathbb E\left|
\sin\!\left(
\frac{2\langle\epsilon_k,
\tilde x_{k-0.5}-\mathbb E\tilde x_{k-0.5}\rangle}
{\sqrt{e^{2h_{k-1}}-1}}
\right)\right|^4
\le
16\frac{\mathbb E\langle\epsilon_k,
\tilde x_{k-0.5}-\mathbb E\tilde x_{k-0.5}\rangle^4}
{(e^{2h_{k-1}}-1)^2} =
48\frac{\mathbb E\|\tilde x_{k-0.5}
-\mathbb E\tilde x_{k-0.5}\|^4}
{(e^{2h_{k-1}}-1)^2}.
\end{aligned}
\]
where the second inequality uses the application of Jensen's inequality for the second term and thee last equality uses $\mathbb E_{\epsilon_k}[\langle \epsilon_k,v \rangle^4] =3\|v\|^4 $ for $v\in \mathbb R^d$.
Consequently,
\begin{align}
\mathbb E[\rho\log\rho]
\le{}&
\frac{\mathbb E\|\tilde x_{k-0.5}
                 -\mathbb E\tilde x_{k-0.5}\|^2}
     {2(e^{2h_{k-1}}-1)}
+24\frac{\mathbb E\|\tilde x_{k-0.5}
                   -\mathbb E\tilde x_{k-0.5}\|^4}
         {(e^{2h_{k-1}}-1)^2}.
\label{eq:entropy-cost}
\end{align}
To bound the last term in Eq. \ref{eq:weighted-jensen}, we will use Gaussian integration by parts which gives us the following equality for a fixed $v\in \mathbb R^d$:
\[
\mathbb E_{\epsilon_k}
[\epsilon_k\sin(2\langle\epsilon_k,v\rangle)]
=2v e^{-2\|v\|^2}.
\]
Substituiting the values in the above formulae will give us:
\begin{align}
&\mathbb E[\rho\epsilon_k
   \mid\tilde x_{k-0.5},\hat x_{k-0.5}]
\nonumber\\
&\quad=
\frac{\tilde x_{k-0.5}-\mathbb E\tilde x_{k-0.5}}
     {\sqrt{e^{2h_{k-1}}-1}}
\exp\!\left(
-\frac{2\|\tilde x_{k-0.5}
          -\mathbb E\tilde x_{k-0.5}\|^2}
       {e^{2h_{k-1}}-1}\right)
-
\mathbb E\!\left[
\frac{\tilde x_{k-0.5}-\mathbb E\tilde x_{k-0.5}}
     {\sqrt{e^{2h_{k-1}}-1}}
\exp\!\left(
-\frac{2\|\tilde x_{k-0.5}
          -\mathbb E\tilde x_{k-0.5}\|^2}
       {e^{2h_{k-1}}-1}\right)\right].
\label{eq:conditional-correlation}
\end{align}
This gives us:
\begin{align}
&\frac{\tilde x_{k-0.5}-\mathbb E\tilde x_{k-0.5}}
     {\sqrt{e^{2h_{k-1}}-1}} - \mathbb E[\rho\epsilon_k
   \mid\tilde x_{k-0.5},\hat x_{k-0.5}]
\nonumber\\
&\quad=
\frac{\tilde x_{k-0.5}-\mathbb E\tilde x_{k-0.5}}
     {\sqrt{e^{2h_{k-1}}-1}}
\left[1- \exp\!\left(-\frac{2\|\tilde x_{k-0.5}
          -\mathbb E\tilde x_{k-0.5}\|^2}
       {e^{2h_{k-1}}-1}\right) \right]
-
\mathbb E\!\left[
\frac{\tilde x_{k-0.5}-\mathbb E\tilde x_{k-0.5}}
     {\sqrt{e^{2h_{k-1}}-1}}
\left[1-\exp\!\left(-\frac{2\|\tilde x_{k-0.5}
          -\mathbb E\tilde x_{k-0.5}\|^2}
       {e^{2h_{k-1}}-1}\right)\right]\right].
\label{eq:expected_diff_mani}
\end{align}
Now we consider the decomposition
\begin{align}
\hat x_{k-0.5}-x_{k-0.5}
={}&(\tilde x_{k-0.5}-\mathbb E\tilde x_{k-0.5})
+(\mathbb E\tilde x_{k-0.5}-x_{k-0.5}
   +\hat x_{k-0.5}-\tilde x_{k-0.5}).
\label{eq:endpoint-decomposition}
\end{align}
Rewriting the last term in Eq. \ref{eq:weighted-jensen} into two components and then using this decomposititon for second component gives:
\begin{align}
    &\frac{\mathbb E\langle\rho\epsilon_k,
                         \hat x_{k-0.5}-x_{k-0.5}\rangle}
      {\sqrt{e^{2h_{k-1}}-1}} \nonumber \\
      &= \frac{\mathbb E\langle\tilde x_{k-0.5} - \mathbb E[\tilde x_{k-0.5}],
                         \hat x_{k-0.5}-x_{k-0.5}\rangle}
      {{e^{2h_{k-1}}-1}} -  \mathbb E \left\langle \frac{\tilde x_{k-0.5}-\mathbb E[\tilde x_{k-0.5}]}{\sqrt{e^{2h_{k-1}}-1}} - \mathbb E[\rho \epsilon_k|\tilde x_{k-0.5}, \hat x_{k-0.5}] , \frac{
                         \hat x_{k-0.5}-x_{k-0.5}}
      {\sqrt{e^{2h_{k-1}}-1}}\right\rangle \nonumber \\
      &= \frac{\mathbb E\langle\tilde x_{k-0.5} - \mathbb E[\tilde x_{k-0.5}],
                         \hat x_{k-0.5}-x_{k-0.5}\rangle}
      {{e^{2h_{k-1}}-1}} -  \mathbb E \left\langle \frac{\tilde x_{k-0.5}-\mathbb E[\tilde x_{k-0.5}]}{\sqrt{e^{2h_{k-1}}-1}} - \mathbb E[\rho \epsilon_k|\tilde x_{k-0.5}, \hat x_{k-0.5}] , \frac{
                         \tilde x_{k-0.5}-\mathbb E\tilde x_{k-0.5}}
      {\sqrt{e^{2h_{k-1}}-1}}\right\rangle \nonumber \\
      & \qquad  -  \mathbb E \left\langle \frac{\tilde x_{k-0.5}-\mathbb E[\tilde x_{k-0.5}]}{\sqrt{e^{2h_{k-1}}-1}} - \mathbb E[\rho \epsilon_k|\tilde x_{k-0.5}, \hat x_{k-0.5}] , \frac{
                         (\mathbb E\tilde x_{k-0.5}-x_{k-0.5}
   +\hat x_{k-0.5}-\tilde x_{k-0.5})}
      {\sqrt{e^{2h_{k-1}}-1}}\right\rangle \nonumber
\end{align}
Now substituting the value from Eq. \ref{eq:expected_diff_mani} in the first part of the inner product into the second term and applying the Cauchy Scwartz and Young's inequality on the last term gives:
\begin{align}
     &\geq \frac{\mathbb E\langle\tilde x_{k-0.5} - \mathbb E[\tilde x_{k-0.5}],
                         \hat x_{k-0.5}-x_{k-0.5}\rangle}
      {{e^{2h_{k-1}}-1}} -  \mathbb E\!\left[
\frac{\|\tilde x_{k-0.5}-\mathbb E\tilde x_{k-0.5}\|^2}
     {{e^{2h_{k-1}}-1}}
\left[1-\exp\!\left(-\frac{2\|\tilde x_{k-0.5}
          -\mathbb E\tilde x_{k-0.5}\|^2}
       {e^{2h_{k-1}}-1}\right)\right]\right] \nonumber \\
      & \qquad -\frac{1}{2}\mathbb E \left[ \left\| \frac{\tilde x_{k-0.5}-\mathbb E[\tilde x_{k-0.5}]}{\sqrt{e^{2h_{k-1}}-1}} - \mathbb E[\rho \epsilon_k|\tilde x_{k-0.5}, \hat x_{k-0.5}] \right\|^2\right] -    \frac{ \mathbb E
                         \|\mathbb E\tilde x_{k-0.5}-x_{k-0.5}
   +\hat x_{k-0.5}-\tilde x_{k-0.5}\|^2}
      {2({e^{2h_{k-1}}-1})} \nonumber
\end{align}
Again substituting the value from Eq. \ref{eq:expected_diff_mani} for the third term gives:
\begin{align}
     &\geq \frac{\mathbb E\langle\tilde x_{k-0.5} - \mathbb E[\tilde x_{k-0.5}],
                         \hat x_{k-0.5}-x_{k-0.5}\rangle}
      {{e^{2h_{k-1}}-1}} -  \mathbb E\!\left[
\frac{\|\tilde x_{k-0.5}-\mathbb E\tilde x_{k-0.5}\|^2}
     {{e^{2h_{k-1}}-1}}
\left[1-\exp\!\left(-\frac{2\|\tilde x_{k-0.5}
          -\mathbb E\tilde x_{k-0.5}\|^2}
       {e^{2h_{k-1}}-1}\right)\right]\right] \nonumber \\
      & \qquad -\frac{1}{2}\mathbb E\!\left[
\frac{\|\tilde x_{k-0.5}-\mathbb E\tilde x_{k-0.5}\|^2}
     {{e^{2h_{k-1}}-1}}
\left[1-\exp\!\left(-\frac{2\|\tilde x_{k-0.5}
          -\mathbb E\tilde x_{k-0.5}\|^2}
       {e^{2h_{k-1}}-1}\right)\right]^2\right]-    \frac{ \mathbb E
                         \|\mathbb E\tilde x_{k-0.5}-x_{k-0.5}
   +\hat x_{k-0.5}-\tilde x_{k-0.5}\|^2}
      {2({e^{2h_{k-1}}-1})} \nonumber
\end{align}
Now applying $0 \leq (1-e^{-2v})^2 \leq (1-e^{-2v}) \leq 2v $ for $v\geq 0$ for the second and third terms give:
\begin{align}
     & \geq  \frac{\mathbb E\langle\tilde x_{k-0.5} - \mathbb E[\tilde x_{k-0.5}],
                         \hat x_{k-0.5}-x_{k-0.5}\rangle}
      {{e^{2h_{k-1}}-1}} -  2\mathbb E\!\left[
\frac{\|\tilde x_{k-0.5}-\mathbb E\tilde x_{k-0.5}\|^4}
     {{(e^{2h_{k-1}}-1)^2}}
\right] \nonumber \\
      & \qquad -\mathbb E\!\left[
\frac{\|\tilde x_{k-0.5}-\mathbb E\tilde x_{k-0.5}\|^4}
     {{(e^{2h_{k-1}}-1)^2}}
\right]-    \frac{ \mathbb E
                         \|\mathbb E\tilde x_{k-0.5}-x_{k-0.5}
   +\hat x_{k-0.5}-\tilde x_{k-0.5}\|^2}
      {2({e^{2h_{k-1}}-1})} \label{final_mixed}
\end{align}
Now substituting this above Eq. \ref{final_mixed} and Eq. \ref{eq:entropy-cost} into Eq. \ref{eq:weighted-jensen} gives:
\begin{align*}
    &\operatorname{KL}\!\left(
p_{t_{k-1}\mid t_k}(\cdot\mid x)
\,\middle\|\,
\hat p_{t_{k-1}\mid t_k}(\cdot\mid x)\right) \\
&\leq \frac{\mathbb E\|\tilde x_{k-0.5}
                 -\mathbb E\tilde x_{k-0.5}\|^2}
     {2(e^{2h_{k-1}}-1)}
+27\frac{\mathbb E\|\tilde x_{k-0.5}
                   -\mathbb E\tilde x_{k-0.5}\|^4}  
         {(e^{2h_{k-1}}-1)^2} +  \frac{ \mathbb E
                         \|\mathbb E\tilde x_{k-0.5}-x_{k-0.5}
   +\hat x_{k-0.5}-\tilde x_{k-0.5}\|^2}
      {2({e^{2h_{k-1}}-1})} \\
      & \qquad - \frac{\mathbb E\langle\tilde x_{k-0.5} - \mathbb E[\tilde x_{k-0.5}],
                         \hat x_{k-0.5}-x_{k-0.5}\rangle}
      {{e^{2h_{k-1}}-1}} + \frac{\mathbb E\|\hat x_{k-0.5}-x_{k-0.5}\|^2}
      {2(e^{2h_{k-1}}-1)} \\
      &= 27\frac{\mathbb E\|\tilde x_{k-0.5}
                   -\mathbb E\tilde x_{k-0.5}\|^4}  
         {(e^{2h_{k-1}}-1)^2} +  \frac{ \mathbb E
                         \|\mathbb E\tilde x_{k-0.5}-x_{k-0.5}
   +\hat x_{k-0.5}-\tilde x_{k-0.5}\|^2}
      {({e^{2h_{k-1}}-1})} \\
 &\leq 27\frac{\mathbb E\|\tilde x_{k-0.5}
                   -\mathbb E\tilde x_{k-0.5}\|^4}  
         {(e^{2h_{k-1}}-1)^2} +  2\frac{ \mathbb E
                         \|\mathbb E\tilde x_{k-0.5}-x_{k-0.5}
   \|^2} 
      {({e^{2h_{k-1}}-1})} +  2\frac{ \mathbb E
                         \|
   \hat x_{k-0.5}-\tilde x_{k-0.5}\|^2} 
      {({e^{2h_{k-1}}-1})} 
\end{align*}
where in the second step with equality sign, we have just clubbed first, fourth and fifth terms in the first step and applied the identity $\|a\|^2 + \|b\|^2 - 2\langle a,b \rangle = \|a-b\|^2$ which results in the same term as third term in the first step.

\end{proof}

\noindent
For KL-aggregation, we have the following lemma:
\begin{lemma}
\label{lemma_second_KL_data_processing_ineq}
 \cite{jain2025multi, jain2025sharp} For the discretization sequence $t_1,...,t_{K+1}$ and the law corresponding to the generation process in Algorithm \ref{alg:1_auxiliary}, we will have (where ${p}_{t_k}$ denotes the law of true process at time $t_k$):
  \begin{align*}
    \KL{{p}_{t_1}}{\hat{p}_{t_1}}
    \leq & \KL{{p}_{t_1, t_2, ..., t_{K}}}{\hat{p}_{t_1, t_2, ..., t_{K}}}\\
    =& \KL{{p}_{t_{K}}}{\hat{p}_{t_{K}}} + 
   \E_{{p}_{t_1,..,t_{K}, t_{K+1}}} \left[ \sum_{k=2}^{K}
       \KL{{p}_{t_{k-1}|t_k}(\cdot|{x}_{k})}{\hat{p}_{t_{k-1}|t_k}(\cdot|{x}_k)}\right]
  \end{align*}
\end{lemma}

\noindent
We will now discuss the control of the error due to score estimation for the proposed scheme.

\subsubsection{Score error control}

\noindent
Following the Algorithm \ref{alg:1_auxiliary} and for convenience of notation, we will denote:
\begin{align*}
    \lambda_k = \frac{e^{h_k+h_{k-1}}-1-h_k-h_{k-1}}{2h_{k+1}},\qquad 2\leq k\leq K
\end{align*}

\noindent
The implemented and the corresponding true discretized difference can be written as:
\begin{align}
    \hat{x}_{k-0.5}-\tilde{x}_{k-0.5}=&(e^{h_k+h_{k-1}}-1+\lambda_k)
    \left(\hat{s}(t_k,x)-s(t_k,x)\right)-\frac{\lambda_ke^{h_{k+1}}}2
    \left(\hat{s}(t_{k+1},x^+_{k-0.25})-s(t_{k+1},x^+_{k-0.25})\right)\nonumber\\
    &\qquad-\frac{\lambda_ke^{h_{k+1}}}2
    \left(\hat{s}(t_{k+1},x^-_{k-0.25})-s(t_{k+1},x^-_{k-0.25})\right).
    \label{auxiliary_score_error_identity}
\end{align}
where $0\leq e^{h_k+h_{k-1}}-1+\lambda_k\lesssim h_k, 0\leq\frac{\lambda_ke^{h_{k+1}}}2\lesssim h_k,$
Then
\begin{align*}
    \mathbb{E}[\|\hat{x}_{k-0.5}-\tilde{x}_{k-0.5}\|_2^2\mid x]
    &\quad\leq3(e^{h_k+h_{k-1}}-1+\lambda_k)^2
    \|\hat{s}(t_k,x)-s(t_k,x)\|_2^2\\
    &\qquad+\frac{3\lambda_k^2e^{2h_{k+1}}}4
    \mathbb{E}\left[\|\hat{s}(t_{k+1},x^+_{k-0.25})
    -s(t_{k+1},x^+_{k-0.25})\|_2^2\middle|x\right]\\
    &\qquad+\frac{3\lambda_k^2e^{2h_{k+1}}}4
    \mathbb{E}\left[\|\hat{s}(t_{k+1},x^-_{k-0.25})
    -s(t_{k+1},x^-_{k-0.25})\|_2^2\middle|x\right].
\end{align*}
For either sign, the exact forward OU transition imply
\begin{align*}
    x^{\pm}_{k-0.25}\mid x
    &\sim\mathcal{N}\left(e^{-h_{k+1}}x,(1-e^{-2h_{k+1}})I_d\right); \quad \int_{\mathbb{R}^d}p_{t_k}(x), 
    \frac{\exp\left(-\dfrac{\|y-e^{-h_{k+1}}x\|_2^2}{2(1-e^{-2h_{k+1}})}\right)}
    {\left(2\pi(1-e^{-2h_{k+1}})\right)^{d/2}}\,dx
    =p_{t_{k+1}}(y).
\end{align*}
Consequently, for each sign separately,
\begin{align*}
    &\int_{\mathbb{R}^d}p_{t_k}(x)
    \mathbb{E}\left[\|\hat{s}(t_{k+1},x^{\pm}_{k-0.25})
    -s(t_{k+1},x^{\pm}_{k-0.25})\|_2^2\middle|x\right]dx\\
    &\quad=\int_{\mathbb{R}^d}\int_{\mathbb{R}^d}p_{t_k}(x)
    \|\hat{s}(t_{k+1},y)-s(t_{k+1},y)\|_2^2
    \frac{\exp\left(-\dfrac{\|y-e^{-h_{k+1}}x\|_2^2}{2(1-e^{-2h_{k+1}})}\right)}
    {\left(2\pi(1-e^{-2h_{k+1}})\right)^{d/2}}\,dy\,dx=\int_{\mathbb{R}^d}p_{t_{k+1}}(y)
    \|\hat{s}(t_{k+1},y)-s(t_{k+1},y)\|_2^2\,dy.
\end{align*}
This leads to
\begin{align}
    \mathbb{E}\|\hat{x}_{k-0.5}-\tilde{x}_{k-0.5}\|_2^2&=\int_{\mathbb{R}^d}p_{t_k}(x)
    \mathbb{E}[\|\hat{x}_{k-0.5}-\tilde{x}_{k-0.5}\|_2^2\mid x],dx\nonumber\\
    &\quad\lesssim h_k^2\int_{\mathbb{R}^d}p_{t_k}(x)
    \|\hat{s}(t_k,x)-s(t_k,x)\|_2^2\,dx+h_k^2\int_{\mathbb{R}^d}p_{t_{k+1}}(y)
    \|\hat{s}(t_{k+1},y)-s(t_{k+1},y)\|_2^2\,dy.
    \label{auxiliary_score_error_bound}
\end{align}
Since $h_k\leq h_{k+1}$, the sum of these bounds satisfies
\begin{align*}
    &\sum_{k=2}^{K}\frac{\mathbb{E}\|\hat{x}_{k-0.5}-\tilde{x}_{k-0.5}\|_2^2}{h_k}\\
    &\quad\lesssim\sum_{k=2}^{K}h_k\int_{\mathbb{R}^d}p_{t_k}(x)
    \|\hat{s}(t_k,x)-s(t_k,x)\|_2^2\,dx +\sum_{k=2}^{K}h_k\int_{\mathbb{R}^d}p_{t_{k+1}}(y)
    \|\hat{s}(t_{k+1},y)-s(t_{k+1},y)\|_2^2\,dy\\
    &\quad\leq\sum_{k=2}^{K}h_k\int_{\mathbb{R}^d}p_{t_k}(x)
    \|\hat{s}(t_k,x)-s(t_k,x)\|_2^2\,dx +\sum_{k=2}^{K}h_{k+1}\int_{\mathbb{R}^d}p_{t_{k+1}}(y)
    \|\hat{s}(t_{k+1},y)-s(t_{k+1},y)\|_2^2\,dy\\
    &\quad=\sum_{j=2}^{K}h_j\int_{\mathbb{R}^d}p_{t_j}(x)
    \|\hat{s}(t_j,x)-s(t_j,x)\|_2^2\,dx +\sum_{j=3}^{K+1}h_j\int_{\mathbb{R}^d}p_{t_j}(x)
    \|\hat{s}(t_j,x)-s(t_j,x)\|_2^2\,dx\\
    &\quad\leq2\sum_{j=1}^{K+1}h_j\int_{\mathbb{R}^d}p_{t_j}(x)
    \|\hat{s}(t_j,x)-s(t_j,x)\|_2^2\,dx\\
    &\quad\leq2T\varepsilon_{score}^2.
\end{align*}
The last inequality is Assumption \ref{assumption_score_est}. The score error at the reserved top query $t_{K+1}=T$ is included in this sum. We now discuss the control of the second term in Eq. \ref{eq:conditional-kl-bound} which corresponds to fourth moment of the deviation of ODE update from its mean when using our scheme but with true score.
\par

\subsection{Controlling the deviation from expected mean error}
\label{auxiliary_concentration_subsec}
\noindent
Here we will discuiss the control of the second term in the KL error aggregated for interval $[t_{k-1},t_k]$ in Eq. \ref{eq:conditional-kl-bound}. Before we begin the Lemma and the proof, we first discuiss two ineqaulities for stochastic integrals that will be used in the proof. For this let us consider a stochastic process of the form: $dz(t) = b(t)dt + A(t)dw_t$, with $z(t) \in \mathbb R^d, b(t)\in \mathbb R^d, A(t) \in \mathbb R^{d\times d}$ and $w_t$ is the Brownian motion. An application of  Burkholder--Davis--Gundy
inequality followed by Cauchy--Schwarz gives:

\begin{equation}
 \mathbb E\left\|\int_0^u A(t)\,dw_t\right\|_2^4
 \lesssim \mathbb E\left[\left(\int_0^u\|A(t)\|_F^2\,dt\right)^2\right]
 \leq u\int_0^u\mathbb E\|A(t)\|_F^4\,dt.
 \label{auxiliary_martingale_fourth}
\end{equation}
Also, for a function $f:[0,u] \times \mathbb R^d \to \mathbb R$ which is once differentiable in time and twice in spatial variable $z(t)$, It\^o's
formula gives:
\begin{equation}
 df(t,z(t))=
 \left[\partial_t f(t,z(t))+b(t)^\top\nabla f(t,z(t))
       +\tfrac12\operatorname{tr}(A(t)A(t)^\top\nabla^2 f(t,z(t))\right]dt
       +(\nabla f(t,z(t)))^\top A(t)\,dw_t,
\label{auxiliary_general_multivariate_ito}
\end{equation}

\begin{lemma}
\label{lemma_auxiliary_centered_conc}
For the considered timestamps $t_k$ in Theorem ~\ref{main_theorem_non_smooth_auxiliary} with $2\leq k \leq K$, the second term in the upper bound on the aggregated error in interval $[t_{k-1},t_k]$ for a given $x_k\sim p_{t_k}$ in Lemma \ref{conditional_KL_agg_lemma} can be controlled as:
\begin{align}
 &\mathbb E\|\tilde x_{k-0.5}
              -\mathbb E[\tilde x_{k-0.5}]\|_2^4
 \nonumber\\
 &\quad\lesssim h_k^7\int_{t_k}^{t_{k+1}}\mathbb E_{p_t}
 \Bigl[\|s(t,x(t))+\Delta s(t,x(t))+(\nabla s(t,x(t)))s(t,x(t))\|_2^4
       +\|\nabla^2s(t,x(t))\|_F^4\Bigr]\,dt
 \nonumber\\
 &\qquad+h_k^9\int_{t_k}^{t_{k+1}}\mathbb E_{p_t}
 \left\|\nabla s(t,x(t))+\nabla\Delta s(t,x(t))
       +\nabla\bigl((\nabla s(t,x(t)))s(t,x(t))\bigr)\right\|_F^4\,dt.
 \label{auxiliary_centered_conc_bound}
\end{align}
\end{lemma}
\begin{proof}
We first start by using the formulae for the proposed update but with true score for $\tilde x_{k-0.5}$ and write the term inside the expectation as:
\begin{align}
&\tilde x_{k-0.5}-\mathbb E[\tilde x_{k-0.5}]
=-\frac{e^{h_{k+1}}
 \bigl(e^{h_k+h_{k-1}}-1-h_k-h_{k-1}\bigr)}
 {4h_{k+1}}
\Bigl(
 s(t_{k+1},x^+_{k-0.25})
+s(t_{k+1},x^-_{k-0.25})
\nonumber\\
&\hspace{80mm}
-\mathbb E[
 s(t_{k+1},x^+_{k-0.25})
+s(t_{k+1},x^-_{k-0.25})]
\Bigr)
\label{eq:antithetic-centering}
\end{align}
The choice of time sequence results in $h_{k-1}\leq h_k\leq h_{k+1}\leq\tfrac87h_k$
and $h_{k+1}\leq\tfrac18$. Now using triangle inequality, Jensen's inequality and again triangle inequality in $L^4$, we will have (denoting $\sum_{\pm}s(t_{k+1},x^\pm_{k-0.25})=s(t_{k+1},x^+_{k-0.25}) 
+s(t_{k+1},x^-_{k-0.25})$ ):
\begin{align}
&\left(
\frac{e^{h_k+h_{k-1}}-1-h_k-h_{k-1}}{2h_{k+1}}
\right)^{-1}
\left(\mathbb E\|\tilde x_{k-0.5}-\mathbb E\tilde x_{k-0.5}\|_2^4\right)^{1/4}
\nonumber\\
&\quad=
\frac{e^{h_{k+1}}}{2}
\left(\mathbb E\left\|
\sum_{\pm}s(t_{k+1},x^\pm_{k-0.25})
-\mathbb E\!\left[\sum_{\pm}s(t_{k+1},x^\pm_{k-0.25})\right]
\right\|_2^4\right)^{1/4}
\nonumber\\
&\quad=
\left(\mathbb E\left\|
\frac{e^{h_{k+1}}}{2}\sum_{\pm}s(t_{k+1},x^\pm_{k-0.25})-s(t_k,x_k)
-\mathbb E\!\left[
\frac{e^{h_{k+1}}}{2}\sum_{\pm}s(t_{k+1},x^\pm_{k-0.25})-s(t_k,x_k)
\right]\right\|_2^4\right)^{1/4}
\nonumber\\
&\quad\overset{\text{triangle}}{\le}
\left(\mathbb E\left[\left(
\left\|\frac{e^{h_{k+1}}}{2}\sum_{\pm}s(t_{k+1},x^\pm_{k-0.25})-s(t_k,x_k)\right\|_2
+\left\|\mathbb E\!\left[
\frac{e^{h_{k+1}}}{2}\sum_{\pm}s(t_{k+1},x^\pm_{k-0.25})-s(t_k,x_k)
\right]\right\|_2
\right)^4\right]\right)^{1/4}
\nonumber\\
&\quad\overset{\text{Jensen}}{\le}
\left(\mathbb E\left[\left(
\left\|\frac{e^{h_{k+1}}}{2}\sum_{\pm}s(t_{k+1},x^\pm_{k-0.25})-s(t_k,x_k)\right\|_2
+\left(\mathbb E\left\|
\frac{e^{h_{k+1}}}{2}\sum_{\pm}s(t_{k+1},x^\pm_{k-0.25})-s(t_k,x_k)
\right\|_2^4\right)^{1/4}
\right)^4\right]\right)^{1/4}
\nonumber\\
&\quad\overset{L^4\text{ triangle}}{\le}
2\left(\mathbb E\left\|
\frac{e^{h_{k+1}}}{2}\sum_{\pm}s(t_{k+1},x^\pm_{k-0.25})-s(t_k,x_k)
\right\|_2^4\right)^{1/4}.
\end{align}
finally leading to:
\begin{align}
 &\mathbb E\|\tilde x_{k-0.5}
              -\mathbb E[\tilde x_{k-0.5}]\|_2^4 \leq16
 \left(\frac{e^{h_k+h_{k-1}}-1-h_k-h_{k-1}}{2h_{k+1}}\right)^4
 \mathbb E\left\|\frac{e^{h_{k+1}}}{2}
       \sum_{\pm} s(t_{k+1},x^\pm_{k-0.25})-s(t_k,x_k)\right\|_2^4.
       \label{centering_est}
\end{align}
Since $x^\pm_{k-0.25}$ are generated using forward noising with OU process starting from $x_k$ for time $h_{k+1}=t_{k+1}-t_k$, they will lie on:
\begin{align}
 dx(t)^\pm=-x(t)^\pm\,dt\pm\sqrt2\,dw_t,\qquad
 x(t_k)^\pm=x_k,\qquad t_k\leq t\leq t_{k+1}  
 \label{fwd_query_ou}
\end{align}
with $x^-(t) = 2e^{-(t-t_k)}x_k-x^+(t)$. Also for the OU process in Eq. \ref{fwd_process} differentiating the Fokker Planck Equation \ref{fpe_true} and dividing it by $p_t$ gives us the following differential equation for the score function $s(t,x(t))$:
\begin{align}
 &s(t,x(t))+\partial_t s(t,x(t))-x(t)\cdot\nabla s(t,x(t))+\Delta s(t,x(t))=2s(t,x(t))+2\Delta s(t,x(t))+2(\nabla s(t,x(t)))s(t,x(t)).
 \label{score_pde}
\end{align}
Using this identity in \eqref{auxiliary_general_multivariate_ito} gives
\begin{align}
 d\left[\frac{e^{t-t_k}}{2}\sum_{\pm} s(t,x(t)^\pm)\right]
 &\quad=e^{t-t_k}\sum_{\pm}\bigl[s(t,x(t)^\pm)+\Delta_x s(t,x(t)^\pm)
       +(\nabla_x s(t,x(t)^\pm))s(t,x(t)^\pm)\bigr]\,dt
 \nonumber\\
 &\qquad+\frac{e^{t-t_k}}{\sqrt2}
       \bigl(\nabla_x s(t,x(t)^+)-\nabla_x s(t,x(t)^-)\bigr)\,dw_t.
 \label{auxiliary_opposite_noise_equations}
\end{align}

\noindent
The stochastic integral in \eqref{auxiliary_opposite_noise_equations}
satisfies, by \eqref{auxiliary_martingale_fourth} and
\(e^{(t-t_{k})}\le e^{1/8}\),
\begin{align*}
&\mathbb E\left\|
\int_{t_{k}}^{t_{k+1}}\frac{e^{t-t_k}}{\sqrt2}
\left[
\nabla s(t,x(t)^+)-\nabla s(t,x(t)^-)
\right]\,dw_t
\right\|_2^4\lesssim
h_{k+1}\int_{t_{k}}^{t_{k+1}}
\mathbb E\left\|
\nabla s(t,x(t)^+)-\nabla s(t,x(t)^-)
\right\|_F^4\,dt.
\end{align*}
We therefore need a fourth-moment estimate for the Jacobian difference.
We obtain it by applying It\^o's formula to the score Jacobian along
each OU path and subtracting, but first, to calculate the drift in this second application, we need to differentiate the score identity in Eq. \ref{score_pde} w.r.t. spatial variable. A simplie calculation for \(1\le i,j\le d\) gives:
\[
\partial_{j}\left(
\sum_{\ell=1}^d x(t)_\ell\partial_\ell s_i(t,x(t))
\right)
=
\partial_{j}s_i(t,x(t))
+\sum_{\ell=1}^d x(t)_\ell
\partial_{\ell}\partial_{j}s_i(t,x(t))
\]
resulting in the first term cancelling the derivative of $s(t,x(t))$ on the left
of the score identity in Eq. \ref{score_pde}, leading to:
\begin{align}
&\partial_t\nabla s(t,x(t))
-x(t)\cdot\nabla\bigl(\nabla s(t,x(t))\bigr)
+\Delta\nabla s(t,x(t))
\nonumber\\
&\quad=
2\nabla s(t,x(t))+2\nabla\Delta s(t,x(t))
+2\nabla\bigl((\nabla s(t,x(t)))s(t,x(t))\bigr).
\label{auxiliary_jacobian_drift}
\end{align}

\noindent
Apply \eqref{auxiliary_general_multivariate_ito} componentwise to
\(\partial_{j}s_i(t,x(t))\) along \(x(t)^\pm\), using
\eqref{auxiliary_jacobian_drift}, and subtraction yields:
\begin{align}
d\left[
\nabla s(t,x(t)^+)-\nabla s(t,x(t)^-)
\right]&=
2\left[
\nabla s(t,x(t)^+)-\nabla s(t,x(t)^-)
\right]\,dt +
2\left[
\nabla \Delta s(t,x(t)^+)
-\nabla \Delta s(t,x(t)^-)
\right]\,dt \nonumber \\
&\qquad+
2\left[
\left.
\nabla\bigl((\nabla s(t,z))s(t,z)\bigr)
\right|_{z=x(t)^+}
-
\left.
\nabla\bigl((\nabla s(t,z))s(t,z)\bigr)
\right|_{z=x(t)^-}
\right]\,dt \nonumber \\
&\qquad+
\sqrt2\left[
\nabla^2s(t,x(t)^+)
+\nabla^2s(t,x(t)^-)
\right]\,dw_t. 
\label{ito_jacobian}
\end{align}
Since $x(t_k)^+ = x(t_k)^-$, the above term will start from 0. Now to apply the Eq. \ref{auxiliary_martingale_fourth} for the stochastic term above, 
for each \(1\le i,j\le d\), the stochastic part of its
\((i,j)\)-th entry is
\[
\sqrt2\sum_{\ell=1}^d
\left[
\partial_{\ell}\partial_{j}s_i(t,x(t)^+)
+\partial_{\ell}\partial_{j}s_i(t,x(t)^-)
\right]\,dw_{t,\ell}.
\]
we can write the \(d^2\) Jacobian entries as a vector, with \((i,j)\)
indexing its coordinates and \(\ell\) indexing the Brownian motion coordinates.
The stochastic integrand is then a \(d^2\times d\) matrix, whose
squared Frobenius norm is
\begin{align*}
&2\sum_{i,j,\ell=1}^d
\left|
\partial_{\ell}\partial_{j}s_i(t,x(t)^+)
+\partial_{\ell}\partial_{j}s_i(t,x(t)^-)
\right|^2=
2\left\|
\nabla_x^2s(t,x(t)^+)
+\nabla_x^2s(t,x(t)^-)
\right\|_F^2.
\end{align*}
Since the Euclidean norm of the vector of Jacobian entries equals the
Jacobian's Frobenius norm, 
\eqref{auxiliary_martingale_fourth} applies to this matrix-valued
stochastic integral with the Frobenius norm. \\


\noindent
The score moment bounds and
Lemma~\ref{lemma_auxiliary_higher_spatial_derivatives} control the
fourth and eighth moments of $s(t,x(t))$, $\nabla s(t,x(t))$,
$\nabla^2s(t,x(t))$, and $\nabla\Delta s(t,x(t))$ under $x(t)\sim p_t$,
uniformly for $t_k\leq t\leq t_{k+1}$. The product rule and Cauchy Schwartz will give
\[
 \left\|\nabla\bigl((\nabla s(t,x(t)))s(t,x(t))\bigr)\right\|_F
 \leq\|\nabla^2s(t,x(t))\|_F\|s(t,x(t))\|_2
       +\|\nabla s(t,x(t))\|_F^2.
\]
and therefore the finite fourth moments of the products in the drift.

\noindent
Now applying H\"older's inequality with exponents $4$ and $4/3$ for fourth moment of the drift integral (giving $(t-t_k)^3$ factor), Eq.~\eqref{auxiliary_martingale_fourth} for the stochastic integral, the fourth-power triangle inequality and given the common marginal $x(t)^\pm\sim p_t$ results in:

\begin{align}
 &\mathbb E\|\nabla_x s(t,x(t)^+)-\nabla_x s(t,x(t)^-)\|_F^4
 \nonumber\\
 &\quad\lesssim (t-t_k)^3\int_{t_k}^{t}\mathbb E_{p_u}
 \left\|\nabla s(u,x(u))+\nabla\Delta s(u,x(u))
       +\nabla\bigl((\nabla s(u,x(u)))s(u,x(u))\bigr)\right\|_F^4\,du
 \nonumber\\
 &\qquad+(t-t_k)\int_{t_k}^{t}\mathbb E_{p_u}
                    \|\nabla^2s(u,x(u))\|_F^4\,du.
 \label{auxiliary_jacobian_difference_fourth}
\end{align}

\noindent
Now going back to \eqref{auxiliary_opposite_noise_equations} and integrating it for $[t_k,t_{k+1}]$, starting from initial score $s(t_k,x)$, again applying H\"older and
\eqref{auxiliary_martingale_fourth}, using $e^{t-t_k}\leq e^{1/8}$, using \eqref{auxiliary_jacobian_difference_fourth} for the stochastic term and 
 $
h_{k+1}\int_{t_k}^{t_{k+1}}(t-t_k)\,dt
=\frac{h_{k+1}^3}{2},
h_{k+1}\int_{t_k}^{t_{k+1}}(t-t_k)^3\,dt
=\frac{h_{k+1}^5}{4}
$, we will have:
\begin{align}
 &\mathbb E\left\|\frac{e^{h_{k+1}}}{2}
       \sum_{\pm} s(t_{k+1}, x^\pm_{k-0.25})-s(t_k,x_k)\right\|_2^4
 \nonumber\\
 &\quad\lesssim h_{k+1}^3\int_{t_k}^{t_{k+1}}\mathbb E_{p_t}
       \|s(t,x(t))+\Delta s(t,x(t))+(\nabla s(t,x(t)))s(t,x(t))\|_2^4\,dt
 \nonumber\\
 &\qquad+h_{k+1}\int_{t_k}^{t_{k+1}}
       \mathbb E\|\nabla s(t,x(t)^+)-\nabla s(t,x(t)^-)\|_F^4\,dt
 \nonumber\\
 &\quad\lesssim h_{k+1}^3\int_{t_k}^{t_{k+1}}\mathbb E_{p_t}
       \Bigl[\|s(t,x(t))+\Delta s(t,x(t))+(\nabla s(t,x(t)))s(t,x(t))\|_2^4
             +\|\nabla^2s(t,x(t))\|_F^4\Bigr]\,dt
 \nonumber\\
 &\qquad+h_{k+1}^5\int_{t_k}^{t_{k+1}}\mathbb E_{p_t}
       \left\|\nabla s(t,x(t))+\nabla\Delta s(t,x(t))
             +\nabla\bigl((\nabla s(t,x(t)))s(t,x(t))\bigr)\right\|_F^4\,dt.
 \label{auxiliary_score_average_fourth}
\end{align}
The fourth power of the correction coefficient is $O(h_k^4)$, since
$e^{h_k+h_{k-1}}-1-h_k-h_{k-1}\lesssim h_k^2$ and $h_{k+1}\geq h_k$.
Finally Eq. \ref{centering_est} and $h_{k+1}\lesssim h_k$ will lead to
Eq. \ref{auxiliary_centered_conc_bound}.
\end{proof}

\paragraph{Revisiting aggregated error in each interval.} Averaging \eqref{eq:conditional-kl-bound} over $x\sim p_{t_k}$ and
using $e^{2h_{k-1}}-1\asymp h_k$,
\eqref{auxiliary_centered_conc_bound}, and
\eqref{auxiliary_score_error_bound} gives
\begin{align}
 &\mathbb E_{p_{t_k}}
 \KL{p_{t_{k-1}\mid t_k}(\cdot\mid x)}
     {\hat p_{t_{k-1}\mid t_k}(\cdot\mid x)}\,
 \nonumber\\
 &\quad\lesssim\frac{1}{h_k}\mathbb E_{x\sim p_{t_k}}
       \|\mathbb E[\tilde x_{k-0.5}]-x_{k-0.5}\|_2^2
 \nonumber\\
 &\qquad+h_k^5\int_{t_k}^{t_{k+1}}\mathbb E_{p_t}
       \Bigl[\|s(t,x(t))+\Delta_x s(t,x(t))+(\nabla s(t,x(t)))s(t,x(t))\|_2^4
             +\|\nabla^2s(t,x(t))\|_F^4\Bigr]\,dt
 \nonumber\\
 &\qquad+h_k^7\int_{t_k}^{t_{k+1}}\mathbb E_{p_t}
       \left\|\nabla s(t,x(t))+\nabla\Delta s(t,x(t))
             +\nabla\bigl((\nabla s(t,x(t)))s(t,x(t))\bigr)\right\|_F^4\,dt
 \nonumber\\
 &\qquad+h_k\mathbb E_{p_{t_k}}
       \|\hat s(t_k,x_k)-s(t_k,x_k)\|_2^2\, +h_k\mathbb E_{p_{t_{k+1}}}
       \|\hat s(t_{k+1},x_{k+1})-s(t_{k+1},x_{k+1})\|_2^2\,.
 \label{auxiliary_local_KL_after_conc}
\end{align}

\subsection{Midpoint discretization for the ODE}
\label{rescaling_and_discretizaton_error_analysis}
\noindent

\begin{lemma}
\label{lemma_auxiliary_conditional_bias}
Given $x_k\sim p_{t_k}$ for the interval $[t_{k-1},t_k]$, the first term in Lemma \ref{conditional_KL_agg_lemma}  corresponding to the error due to discretization under the choice of step sizes in Theorem \ref{main_theorem_non_smooth_auxiliary}, can be controlled as: 
\begin{align}
&\mathbb E
\left\|\mathbb E[\tilde x_{k-0.5}]-x_{k-0.5}\right\|_2^2
\nonumber\\
&\quad\lesssim h_k^5\int_{t_{k-2}}^{t_k}
\mathbb E_{p_t}
\left\|
\begin{aligned}
&\partial_t s(t,x(t))+\Delta\partial_t s(t,x(t))\\
&+(\nabla\partial_t s(t,x(t)))s(t,x(t))
 +(\nabla s(t,x(t)))\partial_t s(t,x(t))\\
&-x(t)\cdot\nabla s(t,x(t))
 -s(t,x(t))\cdot\nabla s(t,x(t))\\
&-x(t)\cdot\nabla\Delta s(t,x(t))
 -s(t,x(t))\cdot\nabla\Delta s(t,x(t))\\
&-x(t)\cdot\nabla\bigl((\nabla s(t,x(t)))s(t,x(t))\bigr)\\
&-s(t,x(t))\cdot\nabla\bigl((\nabla s(t,x(t)))s(t,x(t))\bigr)
\end{aligned}
\right\|_2^2\,dt
\nonumber\\
&\qquad+h_k^5\int_{t_k}^{t_{k+1}}
\mathbb E_{p_t}
\left\|
\begin{aligned}
&s(t,x(t))+2\Delta s(t,x(t))
 +(\nabla s(t,x(t)))s(t,x(t))\\
&+\partial_t s(t,x(t))+\Delta\partial_t s(t,x(t))\\
&+(\nabla\partial_t s(t,x(t)))s(t,x(t))
 +(\nabla s(t,x(t)))\partial_t s(t,x(t))\\
&-x(t)\cdot\nabla s(t,x(t))
 -x(t)\cdot\nabla\Delta s(t,x(t))\\
&-x(t)\cdot\nabla\bigl((\nabla s(t,x(t)))s(t,x(t))\bigr)\\
&+\Delta\Delta s(t,x(t))
 +\Delta\bigl((\nabla s(t,x(t)))s(t,x(t))\bigr)
\end{aligned}
\right\|_2^2\,dt.
\label{auxiliary_conditional_bias_bound}
\end{align}
\end{lemma}

\begin{proof}


Since the auxiliary points have the same law given $x_k$, we have:
\begin{align}
&\mathbb E[\tilde x_{k-0.5}]-x_{k-0.5} \nonumber\\
&=
e^{h_k+h_{k-1}}x_k
+(e^{h_k+h_{k-1}}-1)s(t_k,x_k)-x_{k-0.5}-
\frac{e^{h_k+h_{k-1}}-1-h_k-h_{k-1}}{2h_{k+1}}
\left(
\mathbb E[e^{h_{k+1}}s(t_{k+1},x^+_{k-0.25})]
-s(t_k,x_k)
\right)
\label{first_eq}
\end{align}

\noindent
Doing the exponential integration of the true Probability Flow ODE and applying Taylor's integral remainder formulae at $t_k$ gives:
\begin{align}
x_{k-0.5}
&=e^{h_k+h_{k-1}}x_k
+\int_{t_{k-2}}^{t_k}e^{t-t_{k-2}}s(t,x(t))\,dt\nonumber\\
&=e^{h_k+h_{k-1}}x_k
+\left(\int_{t_{k-2}}^{t_k}e^{t-t_{k-2}}\,dt\right)s(t_k,x_k)-
\left(\int_{t_{k-2}}^{t_k}(t_k-t)e^{t-t_{k-2}}\,dt\right)
\left.\frac{d}{dt}s(t,x(t))\right|_{t=t_k} \nonumber \\
& \qquad \qquad \qquad +
\int_{t_{k-2}}^{t_k}e^{t-t_{k-2}}
\int_t^{t_k}(r-t)\frac{d^2}{dr^2}s(r,x(r))\,dr\,dt.
\label{taylor_exp_x}
\end{align}
As discussed in prior lemma proofs that taking Logarithm and differentiating the Fokker Planck Equation \ref{fpe_true} gives:
\begin{align}
&\partial_t s(t,x(t))-x(t)\cdot\nabla s(t,x(t))
-s(t,x(t))\cdot\nabla s(t,x(t))
\nonumber\\
&\qquad=s(t,x(t))+\Delta s(t,x(t))+(\nabla s(t,x(t)))s(t,x(t)).
\label{eq:bias-score-identity}
\end{align}
 Since  $\frac{d}{dt}x(t)=-x(t)-s(t,x(t))$, the chain rule results in
\begin{align}
\frac{d}{dt}s(t,x(t))
&=\partial_t s(t,x(t))
-x(t)\cdot\nabla s(t,x(t))
-s(t,x(t))\cdot\nabla s(t,x(t))\nonumber\\
&=s(t,x(t))+\Delta s(t,x(t))
+(\nabla s(t,x(t)))s(t,x(t)).
\label{first_deriv_score}
\end{align}
Differentiating once more results in:
\begin{align}
\frac{d^2}{dt^2}s(t,x(t)) &=
\Bigl[
\partial_t s(t,z)+\Delta\partial_t s(t,z)
+(\nabla\partial_t s(t,z))s(t,z)
+(\nabla s(t,z))\partial_t s(t,z)\nonumber\\
&\qquad
-z\cdot\nabla s(t,z)-s(t,z)\cdot\nabla s(t,z)
-z\cdot\nabla\Delta s(t,z)-s(t,z)\cdot\nabla\Delta s(t,z)\nonumber\\
&\qquad
-z\cdot\nabla\bigl((\nabla s(t,z))s(t,z)\bigr)
-s(t,z)\cdot\nabla\bigl((\nabla s(t,z))s(t,z)\bigr)
\Bigr]_{z=x(t)}.
\label{second_deriv_score}
\end{align}

\noindent
Now for the calculation of $\mathbb E[e^{h_{k+1}}s(t_{k+1},x^+_{k-0.25})]$, It\^o's formula (Eq. \ref{auxiliary_general_multivariate_ito}) and
\eqref{eq:bias-score-identity} give (the stochastic integral vanishing due to expectation):
\begin{align}
\frac{d}{dt}
\mathbb E[e^{t-t_k}s(t,x(t)^+)] &=
e^{t-t_k}\mathbb E\Bigl[
\bigl[
s(t,z)+\partial_t s(t,z)-z\cdot\nabla s(t,z)+\Delta s(t,z)
\bigr]_{z=x(t)^+}
\Bigr] \nonumber\\
&=
2e^{t-t_k}\mathbb E\Bigl[
\bigl[s(t,z)+\Delta s(t,z)+(\nabla s(t,z))s(t,z)\bigr]_{z=x(t)^+}
\Bigr].
\label{first_deriv_calc}
\end{align}

\noindent
Again applying It\^o's formula to each of the components of the last RHS term gives:
\begin{align*}
&\frac{d}{dt}\mathbb E\Bigl[
\bigl[s(t,z)+\Delta s(t,z)+(\nabla s(t,z))s(t,z)\bigr]_{z=x(t)^+}
\Bigr]\\
&\quad=
\mathbb E\Bigl[
\Bigl[
\partial_t s(t,z)+\Delta\partial_t s(t,z)
+(\nabla\partial_t s(t,z))s(t,z)
+(\nabla s(t,z))\partial_t s(t,z)\\
&\qquad
-z\cdot\nabla s(t,z)-z\cdot\nabla\Delta s(t,z)
-z\cdot\nabla\bigl((\nabla s(t,z))s(t,z)\bigr)
+\Delta s(t,z)+\Delta\Delta s(t,z)
+\Delta\bigl((\nabla s(t,z))s(t,z)\bigr)
\Bigr]_{z=x(t)^+}
\Bigr].
\end{align*}
Therefore, differentiating Eq. \ref{first_deriv_calc} again results in (where we have shifted $2e^{t-t_k}$ from RHS to LHS):
\begin{align}
&\frac{e^{t_k-t}}{2}\frac{d^2}{dt^2}
\mathbb E[e^{t-t_k}s(t,x(t)^+)] \nonumber \\
&\quad=
\mathbb E\Bigl[
\bigl[s(t,z)+\Delta s(t,z)+(\nabla s(t,z))s(t,z)\bigr]_{z=x(t)^+}
\Bigm|x_k\Bigr]+
\frac{d}{dt}\mathbb E\Bigl[
\bigl[s(t,z)+\Delta s(t,z)+(\nabla s(t,z))s(t,z)\bigr]_{z=x(t)^+}
\Bigr] \nonumber \\
&\quad=
\mathbb E\Bigl[
\Bigl[
s(t,z)+2\Delta s(t,z)+(\nabla s(t,z))s(t,z)
+\partial_t s(t,z)+\Delta\partial_t s(t,z)
+(\nabla\partial_t s(t,z))s(t,z)
+(\nabla s(t,z))\partial_t s(t,z)\nonumber \\
&\qquad \qquad
-z\cdot\nabla s(t,z)-z\cdot\nabla\Delta s(t,z)
-z\cdot\nabla\bigl((\nabla s(t,z))s(t,z)\bigr)
+\Delta\Delta s(t,z)
+\Delta\bigl((\nabla s(t,z))s(t,z)\bigr)
\Bigr]_{z=x(t)^+}
\Bigr].
\label{second_deriv_calc}
\end{align}
Now applying the Taylor Integral Remainder theorem to $\mathbb E[e^{h_{k+1}}s(t_{k+1},x^+_{k-0.25})]$ gives:
\begin{align}
&\mathbb E[e^{h_{k+1}}s(t_{k+1},x^+_{k-0.25})]
-s(t_k,x_k) \nonumber \\
&\quad=
2h_{k+1}\bigl[s(t_k,x_k)+\Delta s(t_k,x_k)
+(\nabla s(t_k,x_k))s(t_k,x_k)\bigr] +
\int_{t_k}^{t_{k+1}}(t_{k+1}-t)
\frac{d^2}{dt^2}
\mathbb E[e^{t-t_k}s(t,x(t)^+)]\,dt.
\label{taylor_exp_fwd}
\end{align}

Now susbtituting the Taylor expansions in Eq. \ref{taylor_exp_x}, Eq. \ref{taylor_exp_fwd} and also the value of the corresponding first from Eq. \ref{first_deriv_score}, Eq. \ref{first_deriv_calc},  into the initial Eq. \ref{first_eq} results in: 
\begin{align}
&\mathbb E[\tilde x_{k-0.5}]-x_{k-0.5} \nonumber\\
&=
\underbrace{\left[
e^{h_k+h_{k-1}}-1
-\int_{t_{k-2}}^{t_k}e^{t-t_{k-2}}\,dt
\right]}_{=\,0}s(t_k,x_k)\nonumber\\
&\quad+
\underbrace{\left[
\int_{t_{k-2}}^{t_k}(t_k-t)e^{t-t_{k-2}}\,dt
-\bigl(e^{h_k+h_{k-1}}-1-h_k-h_{k-1}\bigr)
\right]}_{=\,0}\times
\bigl[s(t_k,x_k)+\Delta s(t_k,x_k)
+(\nabla s(t_k,x_k))s(t_k,x_k)\bigr]\nonumber\\
&\quad-
\int_{t_{k-2}}^{t_k}
\underbrace{\left[
\int_{t_{k-2}}^r e^{t-t_{k-2}}(r-t)\,dt
\right]}_{=\,e^{r-t_{k-2}}-1-r+t_{k-2}}
\frac{d^2}{dr^2}s(r,x(r))\,dr -
\frac{e^{h_k+h_{k-1}}-1-h_k-h_{k-1}}{2h_{k+1}}
\int_{t_k}^{t_{k+1}}(t_{k+1}-t)
\frac{d^2}{dt^2}
\mathbb E[e^{t-t_k}s(t,x(t)^+)]\,dt.
\label{taylor_cancellation}
\end{align}
cancelling both the constant and linear Taylor terms. The squared triangle inequality and Cauchy--Schwarz then leads us to:
\begin{align*}
\mathbb E\|\mathbb E[\tilde x_{k-0.5}]-x_{k-0.5}\|_2^2 &\leq
2\left[
\int_{t_{k-2}}^{t_k}
\bigl(e^{t-t_{k-2}}-1-t+t_{k-2}\bigr)^2\,dt
\right]
\int_{t_{k-2}}^{t_k}
\mathbb E\left\|\frac{d^2}{dt^2}s(t,x(t))\right\|_2^2\,dt\\
&\qquad+
\frac{h_{k+1}
\bigl(e^{h_k+h_{k-1}}-1-h_k-h_{k-1}\bigr)^2}{6}
\int_{t_k}^{t_{k+1}}
\mathbb E\left\|
\frac{d^2}{dt^2}
\mathbb E[e^{t-t_k}s(t,x(t)^+)\mid x_k]
\right\|_2^2\,dt,
\end{align*}
where we have used $\int_{t_k}^{t_{k+1}}(t_{k+1}-t)^2\,dt
=\frac{h_{k+1}^3}{3}$ and 
\begin{align*}
\int_{t_{k-2}}^{t_k}
\bigl(e^{t-t_{k-2}}-1-t+t_{k-2}\bigr)^2\,dt\leq
\frac{e^{2(h_k+h_{k-1})}}4
\int_{t_{k-2}}^{t_k}(t-t_{k-2})^4\,dt=
\frac{e^{2(h_k+h_{k-1})}(h_k+h_{k-1})^5}{20}
\lesssim h_k^5.
\end{align*}
Furthermore, for the choice of step sizes in the lemma, we will also have:
\[
h_{k+1}\bigl(e^{h_k+h_{k-1}}-1-h_k-h_{k-1}\bigr)^2
\lesssim h_k^5,
\qquad e^{2(t-t_k)}\lesssim1
\quad(t_k\leq t\leq t_{k+1}).
\]
Finally, substituting the values of second derivatives from Eq. \ref{second_deriv_score} and Eq. \ref{second_deriv_calc} into the last  inequality along with Jensen's inequality for the second substitution  and $4e^{2(t-t_k)}\lesssim1$ gives Eq. \ref{auxiliary_conditional_bias_bound}.
\end{proof}

\begin{lemma}
\label{lemma_auxiliary_bias_spatial_bound}
Using the relation between spatial and time derivatives established by Fokker Planck Equation, the RHS of the previous Lemma \ref{lemma_auxiliary_conditional_bias} can be written just in terms of the spatial derivatives and thereby the LHS can be bounded as follows:
\begin{align}
&\mathbb E
\left\|\mathbb E[\tilde x_{k-0.5}]-x_{k-0.5}\right\|_2^2
\nonumber\\
&\quad\lesssim h_k^5
\int_{t_{k-2}}^{t_{k+1}}\mathbb E_{p_t}
\left[
\begin{aligned}
&\|s(t,x(t))\|_2^2\\
&+\left\|
\nabla\left(\frac{\Delta p_t(x(t))}{p_t(x(t))}\right)
-\frac12\nabla\|s(t,x(t))\|_2^2
\right\|_2^2\\
&+\left\|
\begin{aligned}
&(\nabla s(t,x(t)))
 \nabla\left(\frac{\Delta p_t(x(t))}{p_t(x(t))}\right)\\
&-\frac12(\nabla s(t,x(t)))\nabla\|s(t,x(t))\|_2^2
\end{aligned}
\right\|_2^2
+\left\|\nabla\|\nabla s(t,x(t))\|_F^2\right\|_2^2\\
&+\left\|
\begin{aligned}
&\nabla\left(\frac{\Delta^2p_t(x(t))}{p_t(x(t))}\right)
-\nabla\left[\left(\frac{\Delta p_t(x(t))}{p_t(x(t))}\right)^2\right]\\
&-2\nabla\left\langle s(t,x(t)),
\frac{\nabla\Delta p_t(x(t))}{p_t(x(t))}\right\rangle
+2\nabla\left(
\frac{\Delta p_t(x(t))}{p_t(x(t))}\|s(t,x(t))\|_2^2
\right)\\
&+\nabla\left(
s(t,x(t))^\top\frac{\nabla^2p_t(x(t))}{p_t(x(t))}s(t,x(t))
\right)
-\nabla\|s(t,x(t))\|_2^4
\end{aligned}
\right\|_2^2
\end{aligned}
\right]\,dt.
\label{auxiliary_bias_spatial_bound}
\end{align}
Note, for notational consistency we have maintained $x(t)$ and all partial derivatives are taken before evaluation at $x(t)$.
\end{lemma}

\begin{proof}
We start with the Fokker Planck Equation \ref{fpe_true} and since $s(t,x(t))=\nabla\log p_t(x(t))$, we will have the following identities:
\begin{align}
\partial_t p_t(x(t))
&=\Delta p_t(x(t))+x(t)\cdot\nabla p_t(x(t))+d\,p_t(x(t)),
\nonumber\\
\partial_t\Delta p_t(x(t))
&=\Delta^2p_t(x(t))+x(t)\cdot\nabla\Delta p_t(x(t))
 +(d+2)\Delta p_t(x(t)),
\nonumber\\
\nabla s(t,x(t))
&=\frac{\nabla^2p_t(x(t))}{p_t(x(t))}
-s(t,x(t))s(t,x(t))^\top,
\nonumber\\
\nabla\left(\frac{\Delta p_t(x(t))}{p_t(x(t))}\right)
-\frac12\nabla\|s(t,x(t))\|_2^2
&=\Delta s(t,x(t))+(\nabla s(t,x(t)))s(t,x(t)).
\label{eq:spatial-density-identities}
\end{align}
Now, a direct application of quotient and product rules will give us:
\begin{align}
&\partial_t\left(\frac{\Delta p_t(x(t))}{p_t(x(t))}\right)
-\frac12\partial_t\|s(t,x(t))\|_2^2
\nonumber -x(t)\cdot\nabla\left(\frac{\Delta p_t(x(t))}{p_t(x(t))}\right)
-s(t,x(t))\cdot\nabla\left(\frac{\Delta p_t(x(t))}{p_t(x(t))}\right)
\nonumber\\
&\quad+\frac12x(t)\cdot\nabla\|s(t,x(t))\|_2^2
+\frac12s(t,x(t))\cdot\nabla\|s(t,x(t))\|_2^2
\nonumber\\
&=2\frac{\Delta p_t(x(t))}{p_t(x(t))}-\|s(t,x(t))\|_2^2
+\Delta\left(\frac{\Delta p_t(x(t))}{p_t(x(t))}\right)
+s(t,x(t))^\top(\nabla s(t,x(t)))s(t,x(t)),
\label{eq:spatial-scalar-flow}
\end{align}
which in turn will then give:
\begin{align}
   \partial_t\left(\frac{\Delta p_t(x(t))}{p_t(x(t))}\right)
 &-\frac12\partial_t\|s(t,x(t))\|_2^2
-x(t)\cdot\nabla\left(\frac{\Delta p_t(x(t))}{p_t(x(t))}\right)
+\frac12x(t)\cdot\nabla\|s(t,x(t))\|_2^2
+\Delta\left(\frac{\Delta p_t(x(t))}{p_t(x(t))}\right)
-\frac12\Delta\|s(t,x(t))\|_2^2
\nonumber\\
&=2\frac{\Delta p_t(x(t))}{p_t(x(t))}-\|s(t,x(t))\|_2^2
+2\Delta\left(\frac{\Delta p_t(x(t))}{p_t(x(t))}\right)
+2s(t,x(t))^\top(\nabla s(t,x(t)))s(t,x(t))
-\|\nabla s(t,x(t))\|_F^2
\label{eq:spatial-scalar-query}
\end{align}

\noindent
Noe using the fact that the time derivative and the Laplacian operator ($\Delta$) commute with the gradient operator ($\nabla$), the product rule and \eqref{eq:spatial-density-identities} for the spatial derivative terms will  give:
\begin{align*}
\nabla\left[x(t)\cdot\nabla
\left(\frac{\Delta p_t(x(t))}{p_t(x(t))}\right)\right]
&-\frac12\nabla\left[x(t)\cdot\nabla\|s(t,x(t))\|_2^2\right]-x(t)\cdot\nabla\Delta s(t,x(t))
-x(t)\cdot\nabla\bigl((\nabla s(t,x(t)))s(t,x(t))\bigr)\\
&\quad=\Delta s(t,x(t))+(\nabla s(t,x(t)))s(t,x(t)),\\[2pt]
\nabla\left[s(t,x(t))\cdot\nabla
\left(\frac{\Delta p_t(x(t))}{p_t(x(t))}\right)\right]
-&\frac12\nabla\left[s(t,x(t))\cdot\nabla\|s(t,x(t))\|_2^2\right]\\
\quad-s(t,x(t))\cdot\nabla\Delta s(t,x(t))
-&s(t,x(t))\cdot\nabla\bigl((\nabla s(t,x(t)))s(t,x(t))\bigr)=(\nabla s(t,x(t)))\Delta s(t,x(t))
+(\nabla s(t,x(t)))^2s(t,x(t)).
\end{align*}
where in the second equation, we have used the symmetry of the Jacobian $\nabla s(t,x(t))$: $\nabla s(t,x(t)) = \nabla s(t,x(t))^\top$.
Differentiating \eqref{eq:spatial-scalar-flow} and
\eqref{eq:spatial-scalar-query}, using above equations and PDE for the score function \ref{eq:bias-score-identity} results in (\textit{note for the remainder of the proof we have used $x$ in place of $x(t)$ for compactness}): 
\begin{align}
&\begin{aligned}
&\partial_t s(t,x)+\Delta\partial_t s(t,x)+(\nabla\partial_t s(t,x))s(t,x)
 +(\nabla s(t,x))\partial_t s(t,x)\\
&-x\cdot\nabla s(t,x)-s(t,x)\cdot\nabla s(t,x)-x\cdot\nabla\Delta s(t,x)-s(t,x)\cdot\nabla\Delta s(t,x)\\
&-x\cdot\nabla\bigl((\nabla s(t,x))s(t,x)\bigr) -s(t,x)\cdot\nabla\bigl((\nabla s(t,x))s(t,x)\bigr) \\
&= s(t,x)+4\nabla\left(\frac{\Delta p_t(x)}{p_t(x)}\right)
-2\nabla\|s(t,x)\|_2^2 +(\nabla s(t,x))
 \nabla\left(\frac{\Delta p_t(x)}{p_t(x)}\right)
-\frac12(\nabla s(t,x))\nabla\|s(t,x)\|_2^2\\
&\qquad +\nabla\Delta\left(\frac{\Delta p_t(x)}{p_t(x)}\right)
+\nabla\bigl(s(t,x)^\top(\nabla s(t,x))s(t,x)\bigr)
\end{aligned}
\label{auxiliary_second_flow_spatial}\\
&\begin{aligned}
&s(t,x)+2\Delta s(t,x)+(\nabla s(t,x))s(t,x) +\partial_t s(t,x)+\Delta\partial_t s(t,x) +(\nabla\partial_t s(t,x))s(t,x)
 +(\nabla s(t,x))\partial_t s(t,x)\\
&-x\cdot\nabla s(t,x)-x\cdot\nabla\Delta s(t,x) -x\cdot\nabla\bigl((\nabla s(t,x))s(t,x)\bigr)
+\Delta\Delta s(t,x) +\Delta\bigl((\nabla s(t,x))s(t,x)\bigr) \\
& = 2s(t,x)+6\nabla\left(\frac{\Delta p_t(x)}{p_t(x)}\right)
-3\nabla\|s(t,x)\|_2^2 +2\nabla\Delta\left(\frac{\Delta p_t(x)}{p_t(x)}\right)
+2\nabla\bigl(s(t,x)^\top(\nabla s(t,x))s(t,x)\bigr) -\nabla\|\nabla s(t,x)\|_F^2
\end{aligned}
\label{auxiliary_second_query_spatial}
\end{align}
Now squaring and adding the RHS of the above equations along with applying Cauchy--Schwarz to the pairwise multiplication terms using the coefficent-square sums $19$ and $45$ results in:
\begin{align}
&\left\|
\begin{aligned}
&s(t,x)+4\nabla\left(\frac{\Delta p_t(x)}{p_t(x)}\right)
-2\nabla\|s(t,x)\|_2^2\\
&+(\nabla s(t,x))
 \nabla\left(\frac{\Delta p_t(x)}{p_t(x)}\right)
-\frac12(\nabla s(t,x))\nabla\|s(t,x)\|_2^2\\
&+\nabla\Delta\left(\frac{\Delta p_t(x)}{p_t(x)}\right)
+\nabla\bigl(s(t,x)^\top(\nabla s(t,x))s(t,x)\bigr)
\end{aligned}
\right\|_2^2
+
\left\|
\begin{aligned}
&2s(t,x)+6\nabla\left(\frac{\Delta p_t(x)}{p_t(x)}\right)
-3\nabla\|s(t,x)\|_2^2\\
&+2\nabla\Delta\left(\frac{\Delta p_t(x)}{p_t(x)}\right)
+2\nabla\bigl(s(t,x)^\top(\nabla s(t,x))s(t,x)\bigr)\\
&-\nabla\|\nabla s(t,x)\|_F^2
\end{aligned}
\right\|_2^2
\nonumber\\
&\qquad\leq64
\left[
\begin{aligned}
&\|s(t,x)\|_2^2
+\left\|
\nabla\left(\frac{\Delta p_t(x)}{p_t(x)}\right)
-\frac12\nabla\|s(t,x)\|_2^2
\right\|_2^2\\
&+\left\|
(\nabla s(t,x))\nabla\left(\frac{\Delta p_t(x)}{p_t(x)}\right)
-\frac12(\nabla s(t,x))\nabla\|s(t,x)\|_2^2
\right\|_2^2\\
&+\left\|\nabla\|\nabla s(t,x)\|_F^2\right\|_2^2\\
&+\left\|
\nabla\Delta\left(\frac{\Delta p_t(x)}{p_t(x)}\right)
+\nabla\bigl(s(t,x)^\top(\nabla s(t,x))s(t,x)\bigr)
\right\|_2^2
\end{aligned}
\right].
\label{eq:spatial-pointwise-bound}
\end{align}
The final term in the RHS of the above equation can be further written as:
\begin{align}
&\nabla\Delta\left(\frac{\Delta p_t(x)}{p_t(x)}\right)
+\nabla\bigl(s(t,x)^\top(\nabla s(t,x))s(t,x)\bigr)
\nonumber\\
&\qquad= \nabla\left(\frac{\Delta^2p_t(x)}{p_t(x)}\right)
-\nabla\left[\left(\frac{\Delta p_t(x)}{p_t(x)}\right)^2\right]\ -2\nabla\left\langle s(t,x),
\frac{\nabla\Delta p_t(x)}{p_t(x)}\right\rangle
+2\nabla\left(
\frac{\Delta p_t(x)}{p_t(x)}\|s(t,x)\|_2^2
\right) 
\nonumber\\
&\qquad \qquad +\nabla\left(
s(t,x)^\top\frac{\nabla^2p_t(x)}{p_t(x)}s(t,x)
\right)
-\nabla\|s(t,x)\|_2^4
\label{eq:spatial-density-expansion}
\end{align}
Now, the quotient rule leads us to:
\begin{align*}
\Delta\left(\frac{\Delta p_t(x)}{p_t(x)}\right)
&=\frac{\Delta^2p_t(x)}{p_t(x)}
-\left(\frac{\Delta p_t(x)}{p_t(x)}\right)^2-2\left\langle s(t,x),
\frac{\nabla\Delta p_t(x)}{p_t(x)}\right\rangle
+2\frac{\Delta p_t(x)}{p_t(x)}\|s(t,x)\|_2^2,
\end{align*}
while \eqref{eq:spatial-density-identities} implies
\[
s(t,x)^\top(\nabla s(t,x))s(t,x)
=s(t,x)^\top\frac{\nabla^2p_t(x)}{p_t(x)}s(t,x)
-\|s(t,x)\|_2^4.
\]
Differentiating these identities proves
\eqref{eq:spatial-density-expansion}. Substitute \eqref{eq:spatial-density-expansion} into
\eqref{eq:spatial-pointwise-bound}, use
\eqref{auxiliary_second_flow_spatial} and
\eqref{auxiliary_second_query_spatial}, and apply
Lemma~\ref{lemma_auxiliary_conditional_bias}.
Both integration intervals lie in $[t_{k-2},t_{k+1}]$;
enlarging them and taking expectations under $x(t)\sim p_t$
proves \eqref{auxiliary_bias_spatial_bound}.
\end{proof}

\paragraph{Spatial derivative estimates.}
Following previous works \cite{jain2025sharp, benton2023nearly, chen2023improved}, we now discuss bounding the moments of the spatial derivatives using the fact that we are essentially perturbing the initial distribution with Gaussian noise. For the considered OU process (Eq. \ref{fwd_process}):
\[
x(t)=e^{-t}y+\sqrt{1-e^{-2t}}\,\eta,
\qquad
y\sim p_{\mathrm{data}},\quad
\eta\sim\mathcal N(0,I_d),
\]
where $y$ and $\eta$ are independent, we will have for any $x\in\mathbb R^d$,
\begin{equation}
p_t(x)
=
\frac{1}{(2\pi(1-e^{-2t}))^{d/2}}
\int_{\mathbb R^d}
\exp\left(-\frac{\|x-e^{-t}y\|_2^2}{2(1-e^{-2t})}\right)
p_{\mathrm{data}}(dy).
\label{auxiliary_ou_convolution}
\end{equation}
The following two lemmas now discuss the calculation of score function and its Jacobian (similar to \cite{jain2025sharp}).
\begin{lemma}
\label{lemma_auxiliary_score_conditioning}
For $t>0$ and $x\in\mathbb R^d$,
\[
s(t,x)
=
\mathbb E\left[
\frac{e^{-t}y-x}{1-e^{-2t}}
\middle|x(t)=x\right]
=
-\frac{\mathbb E[\eta\mid x(t)=x]}{\sqrt{1-e^{-2t}}}.
\]
\end{lemma}

\begin{proof}
Differentiating \eqref{auxiliary_ou_convolution} directly gives us the desired result as follows:
\begin{align*}
s(t,x)
&=\frac{\nabla p_t(x)}{p_t(x)}=
\frac{
\displaystyle\int_{\mathbb R^d}
\frac{e^{-t}y-x}{1-e^{-2t}}
\exp\left(-\frac{\|x-e^{-t}y\|_2^2}{2(1-e^{-2t})}\right)
p_{\mathrm{data}}(dy)
}{
\displaystyle\int_{\mathbb R^d}
\exp\left(-\frac{\|x-e^{-t}y\|_2^2}{2(1-e^{-2t})}\right)
p_{\mathrm{data}}(dy)
}\\
&=
\mathbb E\left[
\frac{e^{-t}y-x}{1-e^{-2t}}
\middle|x(t)=x\right].
\end{align*}
Under this conditioning,
$e^{-t}y-x=-\sqrt{1-e^{-2t}}\,\eta$,
which gives the second representation.
\end{proof}

\begin{lemma}
\label{lemma_auxiliary_score_jacobian}
For $t>0$ and $x\in\mathbb R^d$,
\begin{align*}
\nabla s(t,x)
&=
\operatorname{Var}\left[
\frac{e^{-t}y-x}{1-e^{-2t}}
\middle|x(t)=x\right]
-\frac{I_d}{1-e^{-2t}}\\
&=\frac{\operatorname{Var}[\eta\mid x(t)=x]-I_d}{1-e^{-2t}}.
\end{align*}
\end{lemma}

\begin{proof}
Differentiating \eqref{auxiliary_ou_convolution} twice gives
\begin{align*}
\frac{\nabla^2p_t(x)}{p_t(x)}
&=
\mathbb E\left[
\frac{(e^{-t}y-x)(e^{-t}y-x)^\top}{(1-e^{-2t})^2}
\middle|x(t)=x\right]
-\frac{I_d}{1-e^{-2t}}\\
&=\frac{\mathbb E[\eta\eta^\top\mid x(t)=x]-I_d}{1-e^{-2t}}.
\end{align*}
Since
\begin{equation}
\nabla s(t,x)
=
\frac{\nabla^2p_t(x)}{p_t(x)}
-s(t,x)s(t,x)^\top,
\label{auxiliary_score_jacobian_density}
\end{equation}
subtracting the outer product of the conditional mean in
Lemma~\ref{lemma_auxiliary_score_conditioning}
gives the stated conditional covariance.
\end{proof}

\begin{lemma}
\label{lemma_auxiliary_gaussian_moments}
For $\eta\sim\mathcal N(0,I_d)$ and every integer $m\geq1$,
\begin{equation}
\mathbb E\|\eta\eta^\top\|_F^m
=
\mathbb E\|\eta\|_2^{2m}
=
\prod_{\ell=0}^{m-1}(d+2\ell)
\leq(d+2m)^m.
\label{auxiliary_gaussian_moments}
\end{equation}
\end{lemma}

\begin{proof}
The first equality follows from
\[
\|\eta\eta^\top\|_F^2
=\operatorname{tr}(\eta\eta^\top\eta\eta^\top)
=(\eta^\top\eta)^2
=\|\eta\|_2^4.
\]
Since $\|\eta\|_2^2\sim\chi_d^2$, its $m$th moment is
$\prod_{\ell=0}^{m-1}(d+2\ell)$, which is at most $(d+2m)^m$.
\end{proof}

\noindent
Now, applying conditional Jensen's inequality will then give us:
\begin{align}
\mathbb E_{x\sim p_t}\|s(t,x)\|_2^{2m}
\leq
\frac{
\mathbb E_{x\sim p_t}
\mathbb E[\|\eta\|_2^{2m}\mid x(t)=x]
}{(1-e^{-2t})^m}
 =
\frac{\mathbb E\|\eta\|_2^{2m}}{(1-e^{-2t})^m}
\leq
\frac{(d+2m)^m}{(1-e^{-2t})^m}
\label{auxiliary_score_moments} 
\end{align}
For the Jacobian, using the fact that the conditional covariance is positive
semidefinite, we can bound:
\begin{align*}
\|\operatorname{Var}[\eta\mid x(t)=x]\|_F
&\leq\operatorname{tr}\operatorname{Var}[\eta\mid x(t)=x]=\mathbb E[\|\eta\|_2^2\mid x(t)=x]
-\|\mathbb E[\eta\mid x(t)=x]\|_2^2\leq\mathbb E[\|\eta\|_2^2\mid x(t)=x].
\end{align*}
Lemma~\ref{lemma_auxiliary_score_jacobian} and again using conditional Jensen's inequality then gives us:
\begin{align}
\mathbb E_{x\sim p_t}\|\nabla s(t,x)\|_F^2
&\leq
\frac{
2\mathbb E_{x\sim p_t}
\left(\mathbb E[\|\eta\|_2^2\mid x(t)=x]\right)^2+2d
}{(1-e^{-2t})^2}
\leq
\frac{2\mathbb E\|\eta\|_2^4+2d}{(1-e^{-2t})^2}
=
\frac{2d^2+6d}{(1-e^{-2t})^2}.
\label{auxiliary_score_jacobian_moments}
\end{align}
Now, we extend such bounds to further higher order terms in the and to have an underlying equation to differentiate  repeatedly, we consider the following common representation for the Gaussian convolution for $u\in \mathbb R^d$:
\begin{align}
\frac{p_t(x+u)}{p_t(x)}
&=
\mathbb E\left[
\exp\left(
-\frac{\|x+u-e^{-t}y\|_2^2-\|x-e^{-t}y\|_2^2}
       {2(1-e^{-2t})}
\right)
\middle|x(t)=x\right]
\nonumber\\
&=
e^{-\|u\|_2^2/[2(1-e^{-2t})]}
\mathbb E\left[
e^{-\langle u,\eta\rangle/\sqrt{1-e^{-2t}}}
\middle|x(t)=x\right].
\label{auxiliary_gaussian_translation}
\end{align}
Consequently, for every integer $m\geq1$,
\[
\frac{\nabla^m p_t(x)}{p_t(x)}
=
\left.
\nabla_u^m\left(
e^{-\|u\|_2^2/[2(1-e^{-2t})]}
\mathbb E\left[
e^{-\langle u,\eta\rangle/\sqrt{1-e^{-2t}}}
\middle|x(t)=x\right]
\right)\right|_{u=0}.
\]
This identity produces the conditional Gaussian representations
used below for higher spatial derivatives.

\begin{lemma}
\label{lemma_auxiliary_higher_spatial_derivatives}
For $t>0$, (recall $p_t$ is the law of Eq. \ref{fwd_process} at time t) and every integer $m\geq1$,
\begin{align}
&\mathbb E_{x\sim p_t}
\left[
\left\|\frac{\nabla^2p_t(x)}{p_t(x)}\right\|_F^{2m}
+\left|\frac{\Delta p_t(x)}{p_t(x)}\right|^{2m}
\right]
\lesssim_m\frac{d^{2m}}{(1-e^{-2t})^{2m}},
\nonumber\\
&\mathbb E_{x\sim p_t}
\left[
\left\|\frac{\nabla^3p_t(x)}{p_t(x)}\right\|_F^{2m}
+\left\|\frac{\nabla\Delta p_t(x)}{p_t(x)}\right\|_2^{2m}
\right]
\lesssim_m\frac{d^{3m}}{(1-e^{-2t})^{3m}},
\nonumber\\
&\mathbb E_{x\sim p_t}
\left[
\left\|\frac{\nabla^2\Delta p_t(x)}{p_t(x)}\right\|_F^{2m}
+\left|\frac{\Delta^2p_t(x)}{p_t(x)}\right|^{2m}
\right]
\lesssim_m\frac{d^{4m}}{(1-e^{-2t})^{4m}},
\label{auxiliary_higher_density_moments}\\
&\mathbb E_{x\sim p_t}\|\nabla s(t,x)\|_F^{2m}
\lesssim_m\frac{d^{2m}}{(1-e^{-2t})^{2m}},
\nonumber\\
&\mathbb E_{x\sim p_t}\|\nabla^2s(t,x)\|_F^{2m}
\lesssim_m\frac{d^{3m}}{(1-e^{-2t})^{3m}}, \quad 
\mathbb E_{x\sim p_t}\|\nabla\Delta s(t,x)\|_F^{2m}
\lesssim_m\frac{d^{4m}}{(1-e^{-2t})^{4m}}.
\label{auxiliary_higher_score_moments}
\end{align}
\end{lemma}

\begin{proof}
Differentiating \eqref{auxiliary_gaussian_translation} at $u=0$
gives, for $1\leq i,j,\ell\leq d$ (recall from Section \ref{notations} that $\partial_i$ corresponds to spatial derivative w.r.t. $i^{th}$ component for a d-dimensional vector and $\eta_i$ corresponds to $i^{th}$ component of the noise):
\begin{align}
\frac{\nabla^2p_t(x)}{p_t(x)}
&=
\frac{\mathbb E[\eta\eta^\top-I_d\mid x(t)=x]}
     {1-e^{-2t}}, \qquad 
\frac{\Delta p_t(x)}{p_t(x)}
=
\frac{\mathbb E[\|\eta\|_2^2-d\mid x(t)=x]}
     {1-e^{-2t}},
\nonumber\\
\frac{\partial_i\partial_j\partial_{\ell}p_t(x)}
     {p_t(x)}
&=
-\frac{
\mathbb E[
\eta_i\eta_j\eta_\ell-\eta_i(I_d)_{j\ell}
-\eta_j(I_d)_{i\ell}-\eta_\ell(I_d)_{ij}
\mid x(t)=x]
}{(1-e^{-2t})^{3/2}},
\nonumber\\
\frac{\nabla\Delta p_t(x)}{p_t(x)}
&=
-\frac{
\mathbb E[(\|\eta\|_2^2-d-2)\eta\mid x(t)=x]
}{(1-e^{-2t})^{3/2}},
\nonumber\\
\frac{\nabla^2\Delta p_t(x)}{p_t(x)}
&=
\frac{
\mathbb E[
(\|\eta\|_2^2-d-4)\eta\eta^\top
-(\|\eta\|_2^2-d-2)I_d
\mid x(t)=x]
}{(1-e^{-2t})^2},
\nonumber\\
\frac{\Delta^2p_t(x)}{p_t(x)}
&=
\frac{
\mathbb E[
\|\eta\|_2^4-2(d+2)\|\eta\|_2^2+d(d+2)
\mid x(t)=x]
}{(1-e^{-2t})^2}.
\label{auxiliary_explicit_gaussian_density_derivatives}
\end{align}
Applying the triangle inequality now gives:
\begin{align*}
\left\|\frac{\nabla^2p_t(x)}{p_t(x)}\right\|_F
+\left|\frac{\Delta p_t(x)}{p_t(x)}\right|
&\lesssim
\frac{\mathbb E[(\|\eta\|_2+\sqrt d)^2\mid x(t)=x]}
     {1-e^{-2t}},\\
\left\|\frac{\nabla^3p_t(x)}{p_t(x)}\right\|_F
+\left\|\frac{\nabla\Delta p_t(x)}{p_t(x)}\right\|_2
&\lesssim
\frac{\mathbb E[(\|\eta\|_2+\sqrt d)^3\mid x(t)=x]}
     {(1-e^{-2t})^{3/2}},\\
\left\|\frac{\nabla^2\Delta p_t(x)}{p_t(x)}\right\|_F
+\left|\frac{\Delta^2p_t(x)}{p_t(x)}\right|
&\lesssim
\frac{\mathbb E[(\|\eta\|_2+\sqrt d)^4\mid x(t)=x]}
     {(1-e^{-2t})^2}.
\end{align*}

\noindent
Differentiating the logarithm of
\eqref{auxiliary_gaussian_translation} gives
\begin{align}
&\partial_{\ell}\partial_js_i(t,x)
=
-\frac{
\mathbb E\!\left[
(\eta_i-\mathbb E[\eta_i\mid x(t)=x])
(\eta_j-\mathbb E[\eta_j\mid x(t)=x])
(\eta_\ell-\mathbb E[\eta_\ell\mid x(t)=x])
\middle|x(t)=x\right]
}{(1-e^{-2t})^{3/2}},
\label{auxiliary_score_hessian_density}\\
\nabla\Delta s(t,x)
&=
\frac{
\mathbb E\!\left[
(\eta-\mathbb E[\eta\mid x(t)=x])
(\eta-\mathbb E[\eta\mid x(t)=x])^\top
\|\eta-\mathbb E[\eta\mid x(t)=x]\|_2^2
\middle|x(t)=x\right]
}{(1-e^{-2t})^2}
\nonumber\\
&\qquad-
\frac{
\operatorname{Var}[\eta\mid x(t)=x]\,
\operatorname{tr}\operatorname{Var}[\eta\mid x(t)=x]
}{(1-e^{-2t})^2}
-\frac{2\operatorname{Var}[\eta\mid x(t)=x]^2}
       {(1-e^{-2t})^2}.
\label{auxiliary_score_laplacian_gradient_density}
\end{align}
Applying the triangle inequality and conditional Jensen's inequality for $j=3,4$, then gives:
\[
\mathbb E\!\left[
\|\eta-\mathbb E[\eta\mid x(t)=x]\|_2^j
\middle|x(t)=x\right]
\leq
2^j\mathbb E[\|\eta\|_2^j\mid x(t)=x].
\]
Again using the fact that the conditional covariance is positive semidefinite gives:
\begin{align*}
\|\operatorname{Var}[\eta\mid x(t)=x]^2\|_F
&\leq
\bigl(\operatorname{tr}\operatorname{Var}[\eta\mid x(t)=x]\bigr)^2\\
&\leq
\mathbb E\!\left[
\|\eta-\mathbb E[\eta\mid x(t)=x]\|_2^4
\middle|x(t)=x\right],
\end{align*}
and the same bound holds for
$\|\operatorname{Var}[\eta\mid x(t)=x]\|_F
 \operatorname{tr}\operatorname{Var}[\eta\mid x(t)=x]$.
Consequently,
\begin{align*}
\|\nabla s(t,x)\|_F
&\leq
\frac{\mathbb E[\|\eta\|_2^2\mid x(t)=x]+\sqrt d}
     {1-e^{-2t}},\\
\|\nabla^2s(t,x)\|_F
&\leq
\frac{
\mathbb E[
\|\eta-\mathbb E[\eta\mid x(t)=x]\|_2^3
\mid x(t)=x]
}{(1-e^{-2t})^{3/2}} \leq
\frac{8\mathbb E[\|\eta\|_2^3\mid x(t)=x]}
     {(1-e^{-2t})^{3/2}},\\
\|\nabla\Delta s(t,x)\|_F
&\leq
\frac{
4\mathbb E[
\|\eta-\mathbb E[\eta\mid x(t)=x]\|_2^4
\mid x(t)=x]
}{(1-e^{-2t})^2} \leq
\frac{64\mathbb E[\|\eta\|_2^4\mid x(t)=x]}
     {(1-e^{-2t})^2}.
\end{align*}

\noindent
Finally, for $j=2,3,4$, conditional Jensen, the tower property,
and \eqref{auxiliary_gaussian_moments} give
\begin{align*}
&\mathbb E_{x\sim p_t}
\left(
\mathbb E[(\|\eta\|_2+\sqrt d)^j\mid x(t)=x]
\right)^{2m}\\
&\quad\leq
\mathbb E(\|\eta\|_2+\sqrt d)^{2jm}\\
&\quad\leq
2^{2jm-1}\bigl(\mathbb E\|\eta\|_2^{2jm}+d^{jm}\bigr)
\lesssim_m d^{jm}.
\end{align*}
Applying this inequality to the preceding density and score bounds
proves \eqref{auxiliary_higher_density_moments} and
\eqref{auxiliary_higher_score_moments}.
\end{proof}

\subsubsection{Evolution of density ratios and spatial gradient bounds}
\noindent
In this subsection, we will further exploit the Fokker Planck Equation to convert the remaining terms which have some combination of partial derivative w.r.t. time and repeated derivatives w.r.t. space. For this, we first recall the Fokker Planck Equation of the considered process from Section 2 Eq. \ref{fpe_true}:

\begin{equation}
\partial_t p_t(x)
=\Delta p_t(x)+\nabla\cdot(xp_t(x))
=\Delta p_t(x)+x\cdot\nabla p_t(x)+d\,p_t(x).
\label{auxiliary_fpe_density}
\end{equation}

\begin{lemma}
\label{lemma_auxiliary_density_ratio_evolution}
For $t>0$, $x\sim p_t$ and $m=1,2,3,4$,
\begin{align}
\partial_t\left(\frac{\nabla^m p_t(x)}{p_t(x)}\right)
&=\Delta\left(\frac{\nabla^m p_t(x)}{p_t(x)}\right)
+x\cdot\nabla\left(\frac{\nabla^m p_t(x)}{p_t(x)}\right)
+2s(t,x)\cdot\nabla\left(\frac{\nabla^m p_t(x)}{p_t(x)}\right)
+m\frac{\nabla^m p_t(x)}{p_t(x)}.
\label{auxiliary_density_ratio_evolution}
\end{align}
The identity holds componentwise and applies to the contractions
\[
\frac{\Delta p_t(x)}{p_t(x)}
\quad(m=2),\qquad
\frac{\nabla\Delta p_t(x)}{p_t(x)}
\quad(m=3),\qquad
\frac{\nabla^2\Delta p_t(x)}{p_t(x)},\
\frac{\Delta^2p_t(x)}{p_t(x)}
\quad(m=4).
\]
\end{lemma}

\begin{proof}
The product rule gives:
\begin{align*}
\partial_{i}\bigl(x\cdot\nabla p_t(x)\bigr)
&=x\cdot\nabla\partial_{x_i}p_t(x)+\partial_{i}p_t(x),\\
\partial_t\nabla^m p_t(x)
&=\Delta\nabla^m p_t(x)+x\cdot\nabla\nabla^m p_t(x)
+(d+m)\nabla^m p_t(x),
\end{align*}
where the second identity follows by iterating the first in
\eqref{auxiliary_fpe_density}. The quotient and product rules give:
\begin{align*}
\partial_t\left(\frac{\nabla^m p_t(x)}{p_t(x)}\right)
-m\frac{\nabla^m p_t(x)}{p_t(x)}&=
\frac{\Delta\nabla^m p_t(x)}{p_t(x)}
-\frac{\nabla^m p_t(x)}{p_t(x)^2}\Delta p_t(x)
+x\cdot\nabla\left(\frac{\nabla^m p_t(x)}{p_t(x)}\right)\\
&=
\Delta\left(\frac{\nabla^m p_t(x)}{p_t(x)}\right)
+2s(t,x)\cdot\nabla\left(\frac{\nabla^m p_t(x)}{p_t(x)}\right)
+x\cdot\nabla\left(\frac{\nabla^m p_t(x)}{p_t(x)}\right).
\end{align*}
\end{proof}

\noindent
Since $s(t,x)=\nabla p_t(x)/p_t(x)$, the case $m=1$ recovers:   
\begin{equation}
\partial_t s(t,x)
=\Delta s(t,x)+x\cdot\nabla s(t,x)
+2(\nabla s(t,x))s(t,x)+s(t,x).
\label{auxiliary_fpe_score}
\end{equation}

\begin{lemma}
\label{lemma_auxiliary_retained_spatial_gradients}
For $t>0$ and $x \sim p_t$ we have the following bounds for spatial gradient terms that arise in the error analysis:
\begin{align}
&\left\|
\nabla\left(\frac{\Delta p_t(x)}{p_t(x)}\right)
-(\nabla s(t,x))s(t,x)
\right\|_2
 \leq
\left\|\nabla\left(\frac{\Delta p_t(x)}{p_t(x)}\right)\right\|_2
+\|s(t,x)\|_2\|\nabla s(t,x)\|_F,
\label{auxiliary_retained_second_order_gradient}\\
&\left\|\nabla\|\nabla s(t,x)\|_F^2\right\|_2
\leq
2\|\nabla s(t,x)\|_F
\left\|\nabla\left(\frac{\nabla^2p_t(x)}{p_t(x)}\right)\right\|_F
+4\|s(t,x)\|_2\|\nabla s(t,x)\|_F^2.
\label{auxiliary_retained_jacobian_square_gradient}
\end{align}
Furthermore, the fourth-order term satisfies:
\begin{align}
&\left\|
\nabla\Delta\left(\frac{\Delta p_t(x)}{p_t(x)}\right)
+\nabla\bigl(s(t,x)^\top(\nabla s(t,x))s(t,x)\bigr)
\right\|_2
\nonumber\\
&\quad\leq
\left\|\nabla\left(\frac{\Delta^2p_t(x)}{p_t(x)}\right)\right\|_2
+2\|s(t,x)\|_2
\left\|\nabla\left(\frac{\nabla\Delta p_t(x)}{p_t(x)}\right)\right\|_F
+
\|s(t,x)\|_2^2
\left\|\nabla\left(\frac{\nabla^2p_t(x)}{p_t(x)}\right)\right\|_F
\nonumber\\
&\qquad+
2\left|\frac{\Delta p_t(x)}{p_t(x)}-\|s(t,x)\|_2^2\right|
\left\|
\nabla\left(\frac{\Delta p_t(x)}{p_t(x)}\right)
-(\nabla s(t,x))s(t,x)
\right\|_2 +
2\left\|
(\nabla s(t,x))\nabla\left(\frac{\Delta p_t(x)}{p_t(x)}\right)
-(\nabla s(t,x))^2s(t,x)
\right\|_2.
\label{auxiliary_retained_fourth_order_gradient}
\end{align}
\end{lemma}

\begin{proof}
The second-order bound follows from:
\[
\frac12\nabla\|s(t,x)\|_2^2=(\nabla s(t,x))s(t,x),
\qquad
\|(\nabla s(t,x))s(t,x)\|_2
\leq\|\nabla s(t,x)\|_F\|s(t,x)\|_2.
\]
Differentiating
$\nabla s(t,x)=\nabla^2p_t(x)/p_t(x)-s(t,x)s(t,x)^\top$
gives:
\begin{align*}
\nabla\|\nabla s(t,x)\|_F^2
&=
2\left(
\sum_{i,j=1}^d
\partial_{x_j}s_i(t,x)\,
\partial_{x_\ell}\left(
\frac{\partial_{x_i}\partial_{x_j}p_t(x)}{p_t(x)}
\right)
\right)_{\ell=1}^d-4(\nabla s(t,x))^2s(t,x).
\end{align*}
\noindent
Applying Cauchy--Schwarz to the sums over $i,j$ and to the
matrix--vector products involving $\nabla s(t,x)$ gives
\eqref{auxiliary_retained_jacobian_square_gradient}. The quotient rule and \eqref{auxiliary_score_jacobian_density} result in:
\begin{align*}
\nabla\left(\frac{\Delta p_t(x)}{p_t(x)}\right)
&=\frac{\nabla\Delta p_t(x)}{p_t(x)}
-\frac{\Delta p_t(x)}{p_t(x)}s(t,x),\\
\Delta\left(\frac{\Delta p_t(x)}{p_t(x)}\right)
+s(t,x)^\top(\nabla s(t,x))s(t,x) &=
\frac{\Delta^2p_t(x)}{p_t(x)}
-\left(\frac{\Delta p_t(x)}{p_t(x)}-\|s(t,x)\|_2^2\right)^2 -2\left\langle s(t,x),\frac{\nabla\Delta p_t(x)}{p_t(x)}\right\rangle\\
& \qquad \qquad
+s(t,x)^\top\frac{\nabla^2p_t(x)}{p_t(x)}s(t,x).
\end{align*}
Differentiating the scalar identity and substituting the quotient
and score Jacobian identities then lead to:
\begin{align*}
&\nabla\Delta\left(\frac{\Delta p_t(x)}{p_t(x)}\right)
+\nabla\bigl(s(t,x)^\top(\nabla s(t,x))s(t,x)\bigr)\\
&\quad=
\nabla\left(\frac{\Delta^2p_t(x)}{p_t(x)}\right)
-2\left(
\nabla\left(\frac{\nabla\Delta p_t(x)}{p_t(x)}\right)
\right)^\top s(t,x) +
\left(
s(t,x)^\top\partial_{x_\ell}
\left(\frac{\nabla^2p_t(x)}{p_t(x)}\right)s(t,x)
\right)_{\ell=1}^d\\
&\qquad-
2\left(\frac{\Delta p_t(x)}{p_t(x)}-\|s(t,x)\|_2^2\right)
\left(
\nabla\left(\frac{\Delta p_t(x)}{p_t(x)}\right)
-(\nabla s(t,x))s(t,x)
\right)-
2(\nabla s(t,x))
\nabla\left(\frac{\Delta p_t(x)}{p_t(x)}\right)
+2(\nabla s(t,x))^2s(t,x).
\end{align*}
The triangle inequality and
\[
\sum_{\ell=1}^d
\left|
s(t,x)^\top\partial_{\ell}
\left(\frac{\nabla^2p_t(x)}{p_t(x)}\right)s(t,x)
\right|^2
\leq
\|s(t,x)\|_2^4
\left\|\nabla\left(\frac{\nabla^2p_t(x)}{p_t(x)}\right)\right\|_F^2
\]
give \eqref{auxiliary_retained_fourth_order_gradient}.
\end{proof}

\noindent
Applying Cauchy--Schwarz to the matrix--vector products involving
$\nabla s(t,x)$ and using $(a+b)^2\leq2a^2+2b^2$ in
\eqref{auxiliary_retained_second_order_gradient} and
\eqref{auxiliary_retained_jacobian_square_gradient} gives:
\begin{align}
\left\|
(\nabla s(t,x))\nabla\left(\frac{\Delta p_t(x)}{p_t(x)}\right)
-(\nabla s(t,x))^2s(t,x)
\right\|_2^2
 &\leq
2\|\nabla s(t,x)\|_F^2
\left\|\nabla\left(\frac{\Delta p_t(x)}{p_t(x)}\right)\right\|_2^2
+2\|s(t,x)\|_2^2\|\nabla s(t,x)\|_F^4,
\nonumber\\
\left\|\nabla\|\nabla s(t,x)\|_F^2\right\|_2^2
 &\leq
8\|\nabla s(t,x)\|_F^2
\left\|\nabla\left(\frac{\nabla^2p_t(x)}{p_t(x)}\right)\right\|_F^2
+32\|s(t,x)\|_2^2\|\nabla s(t,x)\|_F^4.
\label{auxiliary_retained_mixed_squares}
\end{align}
The remaining weights satisfy:
\begin{align*}
\left|\frac{\Delta p_t(x)}{p_t(x)}-\|s(t,x)\|_2^2\right|
&\leq
\left|\frac{\Delta p_t(x)}{p_t(x)}\right|+\|s(t,x)\|_2^2, \qquad 
\|\nabla s(t,x)\|_F
\leq
\left\|\frac{\nabla^2p_t(x)}{p_t(x)}\right\|_F+\|s(t,x)\|_2^2,\\
\|s(t,x)\|_2^2\|\nabla s(t,x)\|_F^4
&\leq
\|s(t,x)\|_2^2
\left(
\left\|\frac{\nabla^2p_t(x)}{p_t(x)}\right\|_F+\|s(t,x)\|_2^2
\right)^2
\|\nabla s(t,x)\|_F^2.
\end{align*}

\subsection{Optimizing the d-dependence for the higher order spatial derivative terms}

\subsubsection{An estimate for spatial gradients}
\label{auxiliary_integrated_gradients_subsec}

\begin{lemma}
\label{lemma_auxiliary_weighted_gradient_integral}
For $2\leq k\leq K$, and $x\sim p_t$ where $p_t$ corresponds to the law of the considered forward process in Eq. \ref{fwd_process}, we will have:
\begin{align}
&\int_{t_{k-2}}^{t_k} \mathbb E_{x\sim p_t}\Biggl[
1+\frac{e^{-2t}(e^{2t_{k-2}}-1)}d\|s(t,x)\|_2^2
+\frac{e^{-4t}(e^{2t_{k-2}}-1)^2}{d^2p_t(x)^2}
\left(\|\nabla_x^2p_t(x)\|_F^2+|\Delta_xp_t(x)|^2\right)
\nonumber\\
&\quad+\frac{e^{-6t}(e^{2t_{k-2}}-1)^3}{d^3p_t(x)^2}
 \left(\|\nabla_x^3p_t(x)\|_F^2
       +\|\nabla_x\Delta_xp_t(x)\|_2^2\right)
+\frac{e^{-8t}(e^{2t_{k-2}}-1)^4}{d^4p_t(x)^2}
 \left(\|\nabla_x^2\Delta_xp_t(x)\|_F^2
       +|\Delta_x^2p_t(x)|^2\right)
\Biggr]^9
\nonumber\\
&\qquad\times\Biggl[
 \frac{e^{-2t}(e^{2t_{k-2}}-1)}d\|\nabla_xs(t,x)\|_F^2
 +\frac{e^{-4t}(e^{2t_{k-2}}-1)^2}{d^2}
 \left(
 \left\|\nabla_x\left(\frac{\nabla_x^2p_t(x)}{p_t(x)}\right)\right\|_F^2
 +\left\|\nabla_x\left(\frac{\Delta_xp_t(x)}{p_t(x)}\right)\right\|_2^2
 \right)
\nonumber\\
&\quad+\frac{e^{-6t}(e^{2t_{k-2}}-1)^3}{d^3}
 \left(
 \left\|\nabla_x\left(\frac{\nabla_x^3p_t(x)}{p_t(x)}\right)\right\|_F^2
 +\left\|\nabla_x\left(\frac{\nabla_x\Delta_xp_t(x)}{p_t(x)}\right)\right\|_F^2
 \right)
\nonumber\\
&\quad+\frac{e^{-8t}(e^{2t_{k-2}}-1)^4}{d^4}
 \left(
 \left\|\nabla_x\left(\frac{\nabla_x^2\Delta_xp_t(x)}{p_t(x)}\right)\right\|_F^2
 +\left\|\nabla_x\left(\frac{\Delta_x^2p_t(x)}{p_t(x)}\right)\right\|_2^2
 \right)
\Biggr]\,dt
\lesssim1.
\label{auxiliary_expanded_weighted_gradient_integral}
\end{align}
The same estimate holds over $[t_k,t_{k+1}]$.
\end{lemma}

\begin{proof}
Let $f(t,x)$ denote the first square bracket in
\eqref{auxiliary_expanded_weighted_gradient_integral}; thus $f(t,x)\geq1$.
We control the weighted spatial-gradient integral through the decrease
of the tenth moment of $f(t,x)$.

\noindent
For every $t\in[t_{k-2},t_{k+1}]$,
$\frac{e^{-2t}(e^{2t_{k-2}}-1)}{1-e^{-2t}}
=\frac{e^{2t_{k-2}}-1}{e^{2t}-1}\leq1$.
The score moment bound and
Lemma~\ref{lemma_auxiliary_higher_spatial_derivatives},
applied with $m=10$ and $m=20$, therefore give
\begin{align}
&\mathbb E_{x\sim p_t}\Biggl\{\Biggl[
1+\frac{e^{-2t}(e^{2t_{k-2}}-1)}d\|s(t,x)\|_2^2
+\frac{e^{-4t}(e^{2t_{k-2}}-1)^2}{d^2p_t(x)^2}
 \left(\|\nabla_x^2p_t(x)\|_F^2+|\Delta_xp_t(x)|^2\right)
\nonumber\\
&\quad+\frac{e^{-6t}(e^{2t_{k-2}}-1)^3}{d^3p_t(x)^2}
 \left(\|\nabla_x^3p_t(x)\|_F^2
       +\|\nabla_x\Delta_xp_t(x)\|_2^2\right)
+\frac{e^{-8t}(e^{2t_{k-2}}-1)^4}{d^4p_t(x)^2}
 \left(\|\nabla_x^2\Delta_xp_t(x)\|_F^2
       +|\Delta_x^2p_t(x)|^2\right)
\Biggr]^{20}\Biggr\}
\lesssim1,
\label{auxiliary_expanded_weight_moment}
\end{align}
and an analogous bound holds with exponent $10$. To compute $\partial_tf(t,x)$, we differentiate its individual
components. For the terms containing
$s(t,x)=\nabla_xp_t(x)/p_t(x)$,
$\nabla_x^2p_t(x)/p_t(x)$, and
$\nabla_x^3p_t(x)/p_t(x)$,
Lemma~\ref{lemma_auxiliary_density_ratio_evolution}
and the product rule give, respectively, for $m=1,2,3$,
\begin{align*}
\partial_t\left[
 e^{-2mt}\left\|\frac{\nabla_x^mp_t(x)}{p_t(x)}\right\|_F^2
 \right]
&=
 e^{-2mt}\Delta_x
 \left\|\frac{\nabla_x^mp_t(x)}{p_t(x)}\right\|_F^2
 +e^{-2mt}x\cdot\nabla_x
 \left\|\frac{\nabla_x^mp_t(x)}{p_t(x)}\right\|_F^2\\
&\quad+
 2e^{-2mt}s(t,x)\cdot\nabla_x
 \left\|\frac{\nabla_x^mp_t(x)}{p_t(x)}\right\|_F^2
 -2e^{-2mt}
 \left\|\nabla_x\left(\frac{\nabla_x^mp_t(x)}{p_t(x)}\right)\right\|_F^2.
\end{align*}
The remaining four terms contain:
\[
\frac{\Delta_xp_t(x)}{p_t(x)}
\quad(m=2),\qquad
\frac{\nabla_x\Delta_xp_t(x)}{p_t(x)}
\quad(m=3),\qquad
\frac{\nabla_x^2\Delta_xp_t(x)}{p_t(x)},\
\frac{\Delta_x^2p_t(x)}{p_t(x)}
\quad(m=4).
\]
These ratios satisfy the same evolution equation with the indicated
differential orders, so the same squared-norm calculation applies.
Multiplying each order-$m$ identity by
$(e^{2t_{k-2}}-1)^m/d^m$ and adding all seven contributions gives:
\begin{align}
&\frac12\Bigl[
 \Delta_xf(t,x)+x\cdot\nabla_xf(t,x)
 +2s(t,x)\cdot\nabla_xf(t,x)-\partial_tf(t,x)
 \Bigr]
\nonumber\\
&\quad=
 \frac{e^{-2t}(e^{2t_{k-2}}-1)}d\|\nabla_xs(t,x)\|_F^2
+\frac{e^{-4t}(e^{2t_{k-2}}-1)^2}{d^2}
 \left(
 \left\|\nabla_x\left(\frac{\nabla_x^2p_t(x)}{p_t(x)}\right)\right\|_F^2
 +\left\|\nabla_x\left(\frac{\Delta_xp_t(x)}{p_t(x)}\right)\right\|_2^2
 \right)
\nonumber\\
&\qquad+\frac{e^{-6t}(e^{2t_{k-2}}-1)^3}{d^3}
 \left(
 \left\|\nabla_x\left(\frac{\nabla_x^3p_t(x)}{p_t(x)}\right)\right\|_F^2
 +\left\|\nabla_x\left(\frac{\nabla_x\Delta_xp_t(x)}{p_t(x)}\right)\right\|_F^2
 \right)
\nonumber\\
&\qquad+\frac{e^{-8t}(e^{2t_{k-2}}-1)^4}{d^4}
 \left(
 \left\|\nabla_x\left(\frac{\nabla_x^2\Delta_xp_t(x)}{p_t(x)}\right)\right\|_F^2
 +\left\|\nabla_x\left(\frac{\Delta_x^2p_t(x)}{p_t(x)}\right)\right\|_2^2
 \right).
\label{auxiliary_weight_evolution}
\end{align}
The right-hand side is precisely the second bracket in
\eqref{auxiliary_expanded_weighted_gradient_integral}. The spatial integrations by parts, discuissed below, use
$\nabla_xp_t(x)=p_t(x)s(t,x)$ and results:
\begin{align*}
\int_{\mathbb R^d}p_t(x)f(t,x)^9\Delta_xf(t,x)\,dx &=
-\int_{\mathbb R^d}
 \nabla_x\bigl(p_t(x)f(t,x)^9\bigr)\cdot\nabla_xf(t,x)\,dx\\
&=
-\int_{\mathbb R^d}p_t(x)f(t,x)^9
 s(t,x)\cdot\nabla_xf(t,x)\,dx
-9\int_{\mathbb R^d}p_t(x)f(t,x)^8
 \|\nabla_xf(t,x)\|_2^2\,dx.
\end{align*}
Moreover, integrating by parts in the density equation
\eqref{auxiliary_fpe_density} yields
\begin{align}
&10\int_{\mathbb R^d}p_t(x)f(t,x)^9
 \bigl[x\cdot\nabla_xf(t,x)+s(t,x)\cdot\nabla_xf(t,x)\bigr]\,dx \nonumber \\
&\quad=
\int_{\mathbb R^d}xp_t(x)\cdot\nabla_x\bigl(f(t,x)^{10}\bigr)\,dx
+\int_{\mathbb R^d}\nabla_xp_t(x)\cdot
 \nabla_x\bigl(f(t,x)^{10}\bigr)\,dx \nonumber \\
&\quad=
-\int_{\mathbb R^d}f(t,x)^{10}
 \bigl[\nabla_x\cdot(xp_t(x))+\Delta_xp_t(x)\bigr]\,dx
=-\int_{\mathbb R^d}f(t,x)^{10}\partial_tp_t(x)\,dx.
\label{ibp_fourth_moment}
\end{align}
Thus the first integration by parts cancels one of the two
score-gradient contributions in
\eqref{auxiliary_weight_evolution}, while the second combines the
remaining contribution with the time derivative of the density.
Using
$10f(t,x)^9\partial_tf(t,x)=\partial_t(f(t,x)^{10})$
and integrating in time gives:
\begin{align}
&10\int_{t_{k-2}}^{t_{k+1}}
\mathbb E_{x\sim p_t}\Bigl[
f(t,x)^9\bigl(
\Delta_xf(t,x)+x\cdot\nabla_xf(t,x)
+2s(t,x)\cdot\nabla_xf(t,x)-\partial_tf(t,x)
\bigr)\Bigr]\,dt
\nonumber\\
&\quad=
-\left[
\mathbb E_{x\sim p_t}\bigl[f(t,x)^{10}\bigr]
\right]_{t=t_{k-2}}^{t=t_{k+1}}
-90\int_{t_{k-2}}^{t_{k+1}}
 \mathbb E_{x\sim p_t}\bigl[
 f(t,x)^8\|\nabla_xf(t,x)\|_2^2
 \bigr]\,dt
\nonumber\\
&\quad\leq
\mathbb E_{x\sim p_{t_{k-2}}}
 \bigl[f(t_{k-2},x)^{10}\bigr]
\lesssim1.
\label{auxiliary_expanded_density_inequality}
\end{align}
The inequality discards the nonnegative terminal moment and the
nonnegative integral multiplied by $-90$; the last bound is the
tenth-moment estimate.

\noindent
For completeness, perform these calculations first with the
compactly supported $C^2$ multiplier
$\max\{1-\|x\|_2^2/R^2,0\}^3$.
After combining the integrations by parts, the additional contribution
is the space-time integral of $p_t(x)f(t,x)^{10}$ multiplied by the following term:
\[
\Delta_x\max\left\{1-\frac{\|x\|_2^2}{R^2},0\right\}^3
-x\cdot\nabla_x\max\left\{1-\frac{\|x\|_2^2}{R^2},0\right\}^3.
\]
Its absolute value is bounded by
\[
\frac{6(d+1)}{R^2}
+6\min\left\{\frac{\|x\|_2^2}{R^2},1\right\}.
\]
The contribution containing $R^{-2}$ vanishes by the tenth-moment
bound. For the remaining contribution, Cauchy--Schwarz gives
\begin{align*}
&\int_{t_{k-2}}^{t_{k+1}}
\mathbb E_{x\sim p_t}\left[
f(t,x)^{10}\min\left\{\frac{\|x\|_2^2}{R^2},1\right\}
\right]\,dt\\
&\quad\leq
\left(\int_{t_{k-2}}^{t_{k+1}}
\mathbb E_{x\sim p_t}\bigl[f(t,x)^{20}\bigr]\,dt\right)^{1/2}
\left(\int_{t_{k-2}}^{t_{k+1}}
\mathbb E_{x\sim p_t}\left[
\min\left\{\frac{\|x\|_2^2}{R^2},1\right\}^{2}
\right]\,dt\right)^{1/2}
\longrightarrow0,
\end{align*}
by \eqref{auxiliary_expanded_weight_moment} and dominated convergence.
Monotone convergence then removes the multiplier from the
nonnegative integrals, justifying
\eqref{auxiliary_expanded_density_inequality}. By \eqref{auxiliary_weight_evolution}, the left-hand side of
\eqref{auxiliary_expanded_density_inequality} is twenty times the
asserted weighted-gradient integral over $[t_{k-2},t_{k+1}]$.
Restricting this nonnegative time integral to either
$[t_{k-2},t_k]$ or $[t_k,t_{k+1}]$ proves the lemma.
\end{proof}

\subsubsection{Integrated bounds for the two second derivatives}
\label{auxiliary_integrated_second_derivatives_subsec}


\noindent
We now bound the time integrals of the spatial terms on the
right-hand side of \eqref{auxiliary_bias_spatial_bound} (Lemma \ref{lemma_auxiliary_bias_spatial_bound}).

\begin{lemma}
\label{lemma_auxiliary_integrated_second_derivatives}
For the discretization and step sizes in Theorem \ref{main_theorem_non_smooth_auxiliary}, the spatial
terms on the right-hand side of
\eqref{auxiliary_bias_spatial_bound} satisfy:
\begin{align}
&\int_{t_{k-2}}^{t_{k+1}}
\mathbb E_{x\sim p_t}\Biggl[
 \|s(t,x)\|_2^2
 +\left\|\nabla_x\left(\frac{\Delta_xp_t(x)}{p_t(x)}\right)
       -(\nabla_xs(t,x))s(t,x)\right\|_2^2
\nonumber\\
&\quad+
 \left\|(\nabla_xs(t,x))
       \nabla_x\left(\frac{\Delta_xp_t(x)}{p_t(x)}\right)
       -(\nabla_xs(t,x))^2s(t,x)\right\|_2^2
 +\left\|\nabla_x\|\nabla_xs(t,x)\|_F^2\right\|_2^2
\nonumber\\
&\quad+
 \left\|\nabla_x\Delta_x
       \left(\frac{\Delta_xp_t(x)}{p_t(x)}\right)
       +\nabla_x\bigl(s(t,x)^\top(\nabla_xs(t,x))s(t,x)\bigr)
 \right\|_2^2
\Biggr]\,dt
\lesssim
\frac{d^4}{(1-e^{-2t_{k-2}})^4}.
\label{auxiliary_integrated_second_derivatives}
\end{align}
Consequently, \eqref{auxiliary_bias_spatial_bound} gives
\[
\mathbb E_{x\sim p_{t_k}}
\left\|
\mathbb E[\tilde x_{k-0.5}\mid x]-x_{k-0.5}
\right\|_2^2
\lesssim
\frac{h_k^5d^4}{(1-e^{-2t_{k-2}})^4}.
\]
\end{lemma}


\begin{proof}
By \eqref{eq:spatial-pointwise-bound}, it suffices to control the
score moment and the four spatial terms below.
Let $f(t,x)$ denote the first bracket in
\eqref{auxiliary_expanded_weighted_gradient_integral}, as in the
preceding proof. For $t\in[t_{k-2},t_{k+1}]$, we establish:
\begin{align}
&\frac{e^{-4t}(e^{2t_{k-2}}-1)^2}{d^2}
 \left\|\nabla_x\left(\frac{\Delta_xp_t(x)}{p_t(x)}\right)
       -(\nabla_xs(t,x))s(t,x)\right\|_2^2
\nonumber\\
&\quad+\frac{e^{-8t}(e^{2t_{k-2}}-1)^4}{d^4}\Biggl[
 \left\|(\nabla_xs(t,x))
       \nabla_x\left(\frac{\Delta_xp_t(x)}{p_t(x)}\right)
       -(\nabla_xs(t,x))^2s(t,x)\right\|_2^2
 +\left\|\nabla_x\|\nabla_xs(t,x)\|_F^2\right\|_2^2
\nonumber\\
&\qquad+
 \left\|\nabla_x\Delta_x\left(\frac{\Delta_xp_t(x)}{p_t(x)}\right)
       +\nabla_x\bigl(s(t,x)^\top(\nabla_xs(t,x))s(t,x)\bigr)
 \right\|_2^2
\Biggr]
\nonumber\\
&\quad\lesssim f(t,x)^3\Biggl[
 \frac{e^{-2t}(e^{2t_{k-2}}-1)}d\|\nabla_xs(t,x)\|_F^2
 +\frac{e^{-4t}(e^{2t_{k-2}}-1)^2}{d^2}
 \left(
 \left\|\nabla_x\left(\frac{\Delta_xp_t(x)}{p_t(x)}\right)\right\|_2^2
 +\left\|\nabla_x\left(\frac{\nabla_x^2p_t(x)}{p_t(x)}\right)\right\|_F^2
 \right)
\nonumber\\
&\qquad+
 \frac{e^{-6t}(e^{2t_{k-2}}-1)^3}{d^3}
 \left\|\nabla_x\left(\frac{\nabla_x\Delta_xp_t(x)}{p_t(x)}\right)\right\|_F^2
 +\frac{e^{-8t}(e^{2t_{k-2}}-1)^4}{d^4}
 \left\|\nabla_x\left(\frac{\Delta_x^2p_t(x)}{p_t(x)}\right)\right\|_2^2
\Biggr].
\label{auxiliary_normalized_second_derivatives}
\end{align}

\noindent
To verify this estimate, the  Eq. \eqref{auxiliary_score_jacobian_density} gives:
\begin{align*}
&\frac{e^{-4t}(e^{2t_{k-2}}-1)^2}{d^2}
 \left[
 \|\nabla_xs(t,x)\|_F^2
 +\left|\frac{\Delta_xp_t(x)}{p_t(x)}-\|s(t,x)\|_2^2\right|^2
 \right]\\
&\quad\leq
 \frac{2e^{-4t}(e^{2t_{k-2}}-1)^2}{d^2p_t(x)^2}
 \left(\|\nabla_x^2p_t(x)\|_F^2+|\Delta_xp_t(x)|^2\right)
 +4\left(
 \frac{e^{-2t}(e^{2t_{k-2}}-1)}d\|s(t,x)\|_2^2
 \right)^2
 \lesssim f(t,x)^2.
\end{align*}
Furthermore the term $ \|s(t,x)\|_2^2\|\nabla_xs(t,x)\|_F^4$ satisfies:
\begin{align}
&\frac{e^{-8t}(e^{2t_{k-2}}-1)^4}{d^4}
 \|s(t,x)\|_2^2\|\nabla_xs(t,x)\|_F^4 \nonumber \\
&\quad=
 \left(\frac{e^{-2t}(e^{2t_{k-2}}-1)}d\|s(t,x)\|_2^2\right)
 \left(\frac{e^{-4t}(e^{2t_{k-2}}-1)^2}{d^2}
       \|\nabla_xs(t,x)\|_F^2\right)
 \left(\frac{e^{-2t}(e^{2t_{k-2}}-1)}d
       \|\nabla_xs(t,x)\|_F^2\right) \nonumber \\
&\quad\lesssim
 f(t,x)^3
 \frac{e^{-2t}(e^{2t_{k-2}}-1)}d
 \|\nabla_xs(t,x)\|_F^2.
 \label{highest_score_jac_bound}
\end{align}

\noindent
Since
$\frac{e^{-2t}(e^{2t_{k-2}}-1)}d\|s(t,x)\|_2^2\leq f(t,x)$,
Cauchy--Schwarz gives
\begin{align}
&\frac{e^{-4t}(e^{2t_{k-2}}-1)^2}{d^2}
 \left\|\nabla_x\left(\frac{\Delta_xp_t(x)}{p_t(x)}\right)
       -(\nabla_xs(t,x))s(t,x)\right\|_2^2 \nonumber\\
&\quad\leq
 \frac{2e^{-4t}(e^{2t_{k-2}}-1)^2}{d^2}
 \left\|\nabla_x\left(\frac{\Delta_xp_t(x)}{p_t(x)}\right)\right\|_2^2
 +2f(t,x)\frac{e^{-2t}(e^{2t_{k-2}}-1)}d
 \|\nabla_xs(t,x)\|_F^2.
 \label{cz_bound}
\end{align}
Also, we will have the following bound:
\begin{equation}
\frac{e^{-4t}(e^{2t_{k-2}}-1)^2}{d^2}
\|\nabla_xs(t,x)\|_F^2
\lesssim f(t,x)^2.
\label{auxiliary_normalized_jacobian_coefficient}
\end{equation}
For the second term in Eq. \ref{auxiliary_normalized_second_derivatives}, Cauchy--Schwarz gives
\begin{align}
&\frac{e^{-8t}(e^{2t_{k-2}}-1)^4}{d^4}
 \left\|(\nabla_xs(t,x))
       \nabla_x\left(\frac{\Delta_xp_t(x)}{p_t(x)}\right)
       -(\nabla_xs(t,x))^2s(t,x)\right\|_2^2
\nonumber\\
&\quad\leq
 \left[
 \frac{e^{-4t}(e^{2t_{k-2}}-1)^2}{d^2}
 \|\nabla_xs(t,x)\|_F^2
 \right]
 \left[
 \frac{e^{-4t}(e^{2t_{k-2}}-1)^2}{d^2}
 \left\|\nabla_x\left(\frac{\Delta_xp_t(x)}{p_t(x)}\right)
       -(\nabla_xs(t,x))s(t,x)\right\|_2^2
 \right]
\nonumber\\
&\quad\stackrel{\eqref{cz_bound}}{\leq}
 2\left[
 \frac{e^{-4t}(e^{2t_{k-2}}-1)^2}{d^2}
 \|\nabla_xs(t,x)\|_F^2
 \right]
 \Biggl[
 \frac{e^{-4t}(e^{2t_{k-2}}-1)^2}{d^2}
 \left\|\nabla_x\left(\frac{\Delta_xp_t(x)}{p_t(x)}\right)\right\|_2^2
 +f(t,x)\frac{e^{-2t}(e^{2t_{k-2}}-1)}d
 \|\nabla_xs(t,x)\|_F^2
 \Biggr]
\nonumber\\
&\quad\stackrel{\eqref{auxiliary_normalized_jacobian_coefficient}}{\lesssim}
 f(t,x)^2\frac{e^{-4t}(e^{2t_{k-2}}-1)^2}{d^2}
 \left\|\nabla_x\left(\frac{\Delta_xp_t(x)}{p_t(x)}\right)\right\|_2^2
 +f(t,x)^3\frac{e^{-2t}(e^{2t_{k-2}}-1)}d
 \|\nabla_xs(t,x)\|_F^2.
\label{auxiliary_normalized_matrix_term}
\end{align}

\noindent
For the third term in Eq. \ref{auxiliary_normalized_second_derivatives},
\eqref{auxiliary_retained_mixed_squares} yields
\begin{align}
&\frac{e^{-8t}(e^{2t_{k-2}}-1)^4}{d^4}
 \left\|\nabla_x\|\nabla_xs(t,x)\|_F^2\right\|_2^2
\nonumber\\
&\quad\stackrel{\eqref{auxiliary_retained_mixed_squares}}{\leq}
 8\left[
 \frac{e^{-4t}(e^{2t_{k-2}}-1)^2}{d^2}
 \|\nabla_xs(t,x)\|_F^2
 \right]
 \left[
 \frac{e^{-4t}(e^{2t_{k-2}}-1)^2}{d^2}
 \left\|\nabla_x\left(\frac{\nabla_x^2p_t(x)}{p_t(x)}\right)\right\|_F^2
 \right]
 +\frac{32e^{-8t}(e^{2t_{k-2}}-1)^4}{d^4}
 \|s(t,x)\|_2^2\|\nabla_xs(t,x)\|_F^4
\nonumber\\
&\quad\stackrel{\eqref{auxiliary_normalized_jacobian_coefficient}}{\lesssim}
 f(t,x)^2\frac{e^{-4t}(e^{2t_{k-2}}-1)^2}{d^2}
 \left\|\nabla_x\left(\frac{\nabla_x^2p_t(x)}{p_t(x)}\right)\right\|_F^2
 +\frac{e^{-8t}(e^{2t_{k-2}}-1)^4}{d^4}
 \|s(t,x)\|_2^2\|\nabla_xs(t,x)\|_F^4
\nonumber\\
&\quad\stackrel{\eqref{highest_score_jac_bound}}{\lesssim}
 f(t,x)^2\frac{e^{-4t}(e^{2t_{k-2}}-1)^2}{d^2}
 \left\|\nabla_x\left(\frac{\nabla_x^2p_t(x)}{p_t(x)}\right)\right\|_F^2
 +f(t,x)^3\frac{e^{-2t}(e^{2t_{k-2}}-1)}d
 \|\nabla_xs(t,x)\|_F^2.
\label{auxiliary_normalized_jacobian_square_term}
\end{align}



\noindent
Finally, we control the remaining spatial term using
\eqref{auxiliary_retained_fourth_order_gradient}.
The definition of $f(t,x)$ and $f(t,x)\geq1$ give
\[
\frac{e^{-2t}(e^{2t_{k-2}}-1)}d\|s(t,x)\|_2^2\leq f(t,x),
\qquad
\frac{e^{-4t}(e^{2t_{k-2}}-1)^2}{d^2}
\left|\frac{\Delta_xp_t(x)}{p_t(x)}-\|s(t,x)\|_2^2\right|^2
\lesssim f(t,x)^2.
\]
Squaring \eqref{auxiliary_retained_fourth_order_gradient} by
Cauchy--Schwarz and applying these bounds yields
\begin{align}
&\frac{e^{-8t}(e^{2t_{k-2}}-1)^4}{d^4}
 \left\|\nabla_x\Delta_x
       \left(\frac{\Delta_xp_t(x)}{p_t(x)}\right)
       +\nabla_x\bigl(s(t,x)^\top(\nabla_xs(t,x))s(t,x)\bigr)
 \right\|_2^2
\nonumber\\
&\quad\lesssim
 \frac{e^{-8t}(e^{2t_{k-2}}-1)^4}{d^4}
 \left\|\nabla_x\left(\frac{\Delta_x^2p_t(x)}{p_t(x)}\right)\right\|_2^2
 +f(t,x)\frac{e^{-6t}(e^{2t_{k-2}}-1)^3}{d^3}
 \left\|\nabla_x\left(\frac{\nabla_x\Delta_xp_t(x)}{p_t(x)}\right)\right\|_F^2
\nonumber\\
&\qquad+
 f(t,x)^2\frac{e^{-4t}(e^{2t_{k-2}}-1)^2}{d^2}
 \left\|\nabla_x\left(\frac{\nabla_x^2p_t(x)}{p_t(x)}\right)\right\|_F^2
 +f(t,x)^2\frac{e^{-4t}(e^{2t_{k-2}}-1)^2}{d^2}
 \left\|\nabla_x\left(\frac{\Delta_xp_t(x)}{p_t(x)}\right)
       -(\nabla_xs(t,x))s(t,x)\right\|_2^2
\nonumber\\
&\qquad+
 \frac{e^{-8t}(e^{2t_{k-2}}-1)^4}{d^4}
 \left\|(\nabla_xs(t,x))
       \nabla_x\left(\frac{\Delta_xp_t(x)}{p_t(x)}\right)
       -(\nabla_xs(t,x))^2s(t,x)\right\|_2^2.
\label{auxiliary_normalized_fourth_order_term}
\end{align}
For the penultimate term, \eqref{cz_bound} gives
\begin{align*}
&f(t,x)^2\frac{e^{-4t}(e^{2t_{k-2}}-1)^2}{d^2}
 \left\|\nabla_x\left(\frac{\Delta_xp_t(x)}{p_t(x)}\right)
       -(\nabla_xs(t,x))s(t,x)\right\|_2^2\\
&\quad\leq
 2f(t,x)^2\frac{e^{-4t}(e^{2t_{k-2}}-1)^2}{d^2}
 \left\|\nabla_x\left(\frac{\Delta_xp_t(x)}{p_t(x)}\right)\right\|_2^2
 +2f(t,x)^3\frac{e^{-2t}(e^{2t_{k-2}}-1)}d
 \|\nabla_xs(t,x)\|_F^2.
\end{align*}
The final term in
\eqref{auxiliary_normalized_fourth_order_term}
is controlled directly by
\eqref{auxiliary_normalized_matrix_term}.
Substituting these two bounds and using $f(t,x)\geq1$ therefore
bounds its right-hand side by $f(t,x)^3$ times the second bracket in
\eqref{auxiliary_expanded_weighted_gradient_integral}.

\noindent
Together with \eqref{cz_bound},
\eqref{auxiliary_normalized_matrix_term}, and
\eqref{auxiliary_normalized_jacobian_square_term}, this controls
all four spatial-gradient terms with their displayed weights.
Since $f(t,x)^3\leq f(t,x)^9$,
Lemma~\ref{lemma_auxiliary_weighted_gradient_integral}
bounds their time integrals by an absolute constant.

\noindent
To remove the normalization, for $m=2,4$ and
$t\in[t_{k-2},t_{k+1}]$,
\[
\frac{e^{-2mt}(e^{2t_{k-2}}-1)^m}{d^m}
\geq
\frac{e^{-2m(h_{k-1}+h_k+h_{k+1})}
      (1-e^{-2t_{k-2}})^m}{d^m}
\gtrsim
\frac{(1-e^{-2t_{k-2}})^m}{d^m},
\]
where the last inequality uses
$h_{k-1}+h_k+h_{k+1}\leq3/8$.
The score moment bound also gives
\[
\int_{t_{k-2}}^{t_{k+1}}
\mathbb E_{x\sim p_t}\|s(t,x)\|_2^2\,dt
\leq
\frac{(h_{k-1}+h_k+h_{k+1})d}{1-e^{-2t_{k-2}}}
\lesssim\frac{d}{1-e^{-2t_{k-2}}}.
\]
Combining these estimates bounds the time integral of the five
spatial terms in the statement over $[t_{k-2},t_{k+1}]$ by
\[
\frac{d}{1-e^{-2t_{k-2}}}
+\frac{d^2}{(1-e^{-2t_{k-2}})^2}
+\frac{d^4}{(1-e^{-2t_{k-2}})^4}
\lesssim
\frac{d^4}{(1-e^{-2t_{k-2}})^4},
\]
since $d/(1-e^{-2t_{k-2}})\geq1$.
The final estimate then follows from
\eqref{auxiliary_bias_spatial_bound}. This proves \eqref{auxiliary_integrated_second_derivatives}.
\end{proof}

\subsubsection{Integrated fourth-moment bounds}
\label{auxiliary_integrated_fourth_moments_subsec}


\noindent
The preceding lemma controls the expected discretization error.
We now control the difference of the true-score update from its
expected value. Equations~\eqref{auxiliary_score_average_fourth}
and \eqref{auxiliary_centered_conc_bound} reduce its fourth moment
to two time integrals over $[t_k,t_{k+1}]$.
The following lemma bounds these integrals and gives, for
$x_k\sim p_{t_k}$:
\[
\mathbb E\left\|\tilde x_{k-0.5}
-\mathbb E[\tilde x_{k-0.5}]\right\|_2^4
\lesssim
\frac{h_k^7d^5}{(1-e^{-2t_k})^5}
+\frac{h_k^9d^7}{(1-e^{-2t_k})^7}.
\]
To estimate the fourth moments, we multiply
\eqref{auxiliary_fourth_moment_density_bound} and
\eqref{auxiliary_fourth_moment_retained_bound}.
The products of corresponding terms on the left give the required
fourth powers, together with their exponential coefficients.
On the right, the first estimate contributes $f(t,x)^4$,
where $f(t,x)$ is the bracket defined below. The second contributes
squared spatial gradients multiplied by $f(t,x)^2$, $f(t,x)$,
or $1$. Their product therefore still contains only squared
spatial gradients, now multiplied by $f(t,x)^6$, $f(t,x)^5$,
or $f(t,x)^4$.
Since $f(t,x)\geq1$, all three powers are bounded by $f(t,x)^9$,
so \eqref{auxiliary_expanded_weighted_gradient_integral}
controls the resulting time integrals.

\begin{lemma}
\label{lemma_auxiliary_integrated_fourth_moments}
For the considered discretization step sizes in Theorem \ref{main_theorem_non_smooth_auxiliary},the two time
integrals in \eqref{auxiliary_score_average_fourth} satisfy
\begin{align}
&\int_{t_k}^{t_{k+1}}\mathbb E_{x\sim p_t}
 \Bigl[
 \|s(t,x)+\Delta_xs(t,x)+(\nabla_xs(t,x))s(t,x)\|_2^4
 +\|\nabla_x^2s(t,x)\|_F^4
 \Bigr]\,dt
 \lesssim\frac{d^5}{(1-e^{-2t_k})^5},
\label{auxiliary_integrated_fourth_moments_d5}\\
&\int_{t_k}^{t_{k+1}}\mathbb E_{x\sim p_t}
 \left\|\nabla_xs(t,x)+\nabla_x\Delta_xs(t,x)
 +\nabla_x\bigl((\nabla_xs(t,x))s(t,x)\bigr)\right\|_F^4\,dt
 \lesssim\frac{d^7}{(1-e^{-2t_k})^7}.
\label{auxiliary_integrated_fourth_moments_d7}
\end{align}
Consequently, for $x_k\sim p_{t_k}$, the true-score update satisfies
\[
\mathbb E\left\|\tilde x_{k-0.5}
-\mathbb E[\tilde x_{k-0.5}\mid x_k]\right\|_2^4
\lesssim
\frac{h_k^7d^5}{(1-e^{-2t_k})^5}
+\frac{h_k^9d^7}{(1-e^{-2t_k})^7}.
\]
\end{lemma}

\begin{proof}
Let $f(t,x)$ denote the first bracket in
\eqref{auxiliary_expanded_weighted_gradient_integral},
with $t_{k-2}$ replaced by $t_k$ for the forward interval
$[t_k,t_{k+1}]$. Thus $f(t,x)\geq1$.
We first bound the squared expressions in two ways; multiplying
these bounds will give fourth moments controlled by
Lemma~\ref{lemma_auxiliary_weighted_gradient_integral}. For $t_k\leq t\leq t_{k+1}$,
$0<e^{-2t}(e^{2t_k}-1)/d\leq1$.
The definition of $f(t,x)$ and
\eqref{auxiliary_score_jacobian_density} gives:
\begin{align}
&\frac{e^{-2t}(e^{2t_k}-1)}d\|s(t,x)\|_2^2\leq f(t,x),
\qquad
\frac{e^{-4t}(e^{2t_k}-1)^2}{d^2}
 \left|\frac{\Delta_xp_t(x)}{p_t(x)}\right|^2
 \leq f(t,x),\nonumber \\
&\frac{e^{-4t}(e^{2t_k}-1)^2}{d^2}
 \|\nabla_xs(t,x)\|_F^2\leq
 \frac{2e^{-4t}(e^{2t_k}-1)^2}{d^2p_t(x)^2}
 \|\nabla_x^2p_t(x)\|_F^2
 +2\left(
 \frac{e^{-2t}(e^{2t_k}-1)}d\|s(t,x)\|_2^2
 \right)^2
 \lesssim f(t,x)^2.
 \label{auxiliary_fourth_moment_coefficients}
\end{align}

\noindent
Since $s(t,x)=\nabla_x\log p_t(x)$, we know $\frac{\Delta_xp_t(x)}{p_t(x)}
=\nabla_x\cdot s(t,x)+\|s(t,x)\|_2^2$,
which leads to:
\begin{align*}
\nabla_x\left(\frac{\Delta_xp_t(x)}{p_t(x)}\right)
&=\nabla_x\bigl(\nabla_x\cdot s(t,x)\bigr)
  +\nabla_x\|s(t,x)\|_2^2 =\Delta_xs(t,x)+2(\nabla_xs(t,x))s(t,x).
\end{align*}
The quotient rule and $\nabla_xp_t(x)=p_t(x)s(t,x)$ also give
\[
\nabla_x\left(\frac{\Delta_xp_t(x)}{p_t(x)}\right)
=\frac{\nabla_x\Delta_xp_t(x)}{p_t(x)}
-\frac{\Delta_xp_t(x)}{p_t(x)}s(t,x).
\]
Using the preceeding two equations, we will have:

\begin{align}
s(t,x)+\Delta_xs(t,x)+(\nabla_xs(t,x))s(t,x)
&=s(t,x)
 +\nabla_x\left(\frac{\Delta_xp_t(x)}{p_t(x)}\right)
 -(\nabla_xs(t,x))s(t,x)
\nonumber\\
&=s(t,x)+\frac{\nabla_x\Delta_xp_t(x)}{p_t(x)}
 -\frac{\Delta_xp_t(x)}{p_t(x)}s(t,x)
 -(\nabla_xs(t,x))s(t,x).
\label{auxiliary_first_derivative_density_identity}
\end{align}
Differentiating \eqref{auxiliary_score_jacobian_density} and
\eqref{auxiliary_first_derivative_density_identity} using the
product rule and triangle inequality, and applying
Cauchy--Schwarz to the sums arising from
$\nabla_x\bigl((\nabla_xs(t,x))s(t,x)\bigr)$, gives:
\begin{align*}
&\|\nabla_x^2s(t,x)\|_F
 \leq
 \left\|\nabla_x\left(\frac{\nabla_x^2p_t(x)}{p_t(x)}\right)\right\|_F
 +2\|s(t,x)\|_2\|\nabla_xs(t,x)\|_F,\\
&\left\|\nabla_xs(t,x)+\nabla_x\Delta_xs(t,x)
 +\nabla_x\bigl((\nabla_xs(t,x))s(t,x)\bigr)\right\|_F\leq
 \left(1+\left|\frac{\Delta_xp_t(x)}{p_t(x)}\right|\right)
 \|\nabla_xs(t,x)\|_F
 +\left\|\nabla_x\left(
 \frac{\nabla_x\Delta_xp_t(x)}{p_t(x)}\right)\right\|_F\\
&\qquad \qquad \qquad \qquad \qquad \qquad \qquad \qquad \qquad \qquad +
 \|s(t,x)\|_2
 \left\|\nabla_x\left(\frac{\Delta_xp_t(x)}{p_t(x)}\right)\right\|_2
 +\|s(t,x)\|_2\|\nabla_x^2s(t,x)\|_F
 +\|\nabla_xs(t,x)\|_F^2.
\end{align*}
The quotient rule also gives:
\begin{align*}
\left\|\nabla_x\left(\frac{\Delta_xp_t(x)}{p_t(x)}\right)\right\|_2
&\leq
 \frac{\|\nabla_x\Delta_xp_t(x)\|_2
       +|\Delta_xp_t(x)|\|s(t,x)\|_2}{p_t(x)},\\
\left\|\nabla_x\left(\frac{\nabla_x^2p_t(x)}{p_t(x)}\right)\right\|_F
&\leq
 \frac{\|\nabla_x^3p_t(x)\|_F
       +\|\nabla_x^2p_t(x)\|_F\|s(t,x)\|_2}{p_t(x)},\\
\left\|\nabla_x\left(
 \frac{\nabla_x\Delta_xp_t(x)}{p_t(x)}\right)\right\|_F
&\leq
 \frac{\|\nabla_x^2\Delta_xp_t(x)\|_F
       +\|\nabla_x\Delta_xp_t(x)\|_2\|s(t,x)\|_2}{p_t(x)}.
\end{align*}
Substituting these quotient bounds and using the definition of
$f(t,x)$ gives the first estimate:
\begin{align}
&\frac{e^{-6t}(e^{2t_k}-1)^3}{d^3}
 \Bigl[
 \|\Delta_xs(t,x)+(\nabla_xs(t,x))s(t,x)\|_2^2
 +\|\nabla_x^2s(t,x)\|_F^2
 \Bigr]
\nonumber\\
&\quad+
 \frac{e^{-8t}(e^{2t_k}-1)^4}{d^4}
 \left\|\nabla_xs(t,x)+\nabla_x\Delta_xs(t,x)
 +\nabla_x\bigl((\nabla_xs(t,x))s(t,x)\bigr)\right\|_F^2
 \lesssim f(t,x)^4.
\label{auxiliary_fourth_moment_density_bound}
\end{align}

\noindent
For the second estimate, we control
$\|\nabla_xs(t,x)\|_F^4$ using the preceding bound
\[
\frac{e^{-4t}(e^{2t_k}-1)^2}{d^2}
\|\nabla_xs(t,x)\|_F^2\lesssim f(t,x)^2.
\]
For the product
$\|s(t,x)\|_2^2\|\nabla_x^2s(t,x)\|_F^2$, we use:
\[
\|\nabla_x^2s(t,x)\|_F
\leq
\left\|\nabla_x\left(
\frac{\nabla_x^2p_t(x)}{p_t(x)}\right)\right\|_F
+2\|s(t,x)\|_2\|\nabla_xs(t,x)\|_F,
\]
together with
$\frac{e^{-2t}(e^{2t_k}-1)}d\|s(t,x)\|_2^2\leq f(t,x)$.
These bounds give
\begin{align*}
&\frac{e^{-6t}(e^{2t_k}-1)^3}{d^3}
 \|\nabla_xs(t,x)\|_F^4
 \lesssim
 f(t,x)^2\frac{e^{-2t}(e^{2t_k}-1)}d
 \|\nabla_xs(t,x)\|_F^2,\\
&\frac{e^{-6t}(e^{2t_k}-1)^3}{d^3}
 \|s(t,x)\|_2^2\|\nabla_x^2s(t,x)\|_F^2\leq
 f(t,x)\frac{e^{-4t}(e^{2t_k}-1)^2}{d^2}
 \|\nabla_x^2s(t,x)\|_F^2\\
& \qquad \qquad \lesssim
 f(t,x)\frac{e^{-4t}(e^{2t_k}-1)^2}{d^2}
 \left\|\nabla_x\left(
 \frac{\nabla_x^2p_t(x)}{p_t(x)}\right)\right\|_F^2
 +f(t,x)^2\frac{e^{-2t}(e^{2t_k}-1)}d
 \|\nabla_xs(t,x)\|_F^2.
\end{align*}
The remaining products from
\eqref{auxiliary_first_derivative_density_identity}
use the bounds for $\|s(t,x)\|_2^2$
and $|\Delta_xp_t(x)/p_t(x)|^2$ in
\eqref{auxiliary_fourth_moment_coefficients}.
Consequently,
\begin{align}
&\frac{e^{-4t}(e^{2t_k}-1)^2}{d^2}
 \Bigl[
 \|\Delta_xs(t,x)+(\nabla_xs(t,x))s(t,x)\|_2^2
 +\|\nabla_x^2s(t,x)\|_F^2
 \Bigr]
\nonumber\\
&\quad+
 \frac{e^{-6t}(e^{2t_k}-1)^3}{d^3}
 \left\|\nabla_xs(t,x)+\nabla_x\Delta_xs(t,x)
 +\nabla_x\bigl((\nabla_xs(t,x))s(t,x)\bigr)\right\|_F^2
\nonumber\\
&\quad\lesssim
 f(t,x)^2\frac{e^{-2t}(e^{2t_k}-1)}d
 \|\nabla_xs(t,x)\|_F^2 +
 f(t,x)\frac{e^{-4t}(e^{2t_k}-1)^2}{d^2}
 \left[
 \left\|\nabla_x\left(
 \frac{\Delta_xp_t(x)}{p_t(x)}\right)\right\|_2^2
 +\left\|\nabla_x\left(
 \frac{\nabla_x^2p_t(x)}{p_t(x)}\right)\right\|_F^2
 \right]
\nonumber\\
&\qquad+
 \frac{e^{-6t}(e^{2t_k}-1)^3}{d^3}
 \left\|\nabla_x\left(
 \frac{\nabla_x\Delta_xp_t(x)}{p_t(x)}\right)\right\|_F^2.
\label{auxiliary_fourth_moment_retained_bound}
\end{align}

\noindent
Multiply \eqref{auxiliary_fourth_moment_density_bound} and
\eqref{auxiliary_fourth_moment_retained_bound}, and discard the
nonnegative cross terms on the left. On the right, the resulting
powers of $f(t,x)$ are $6$, $5$, and $4$, each bounded by $f(t,x)^9$.
Every weighted squared gradient occurs in
\eqref{auxiliary_expanded_weighted_gradient_integral}.
Lemma~\ref{lemma_auxiliary_weighted_gradient_integral} therefore gives
\begin{align*}
&\int_{t_k}^{t_{k+1}}\mathbb E_{x\sim p_t}\Biggl[
 \frac{e^{-10t}(e^{2t_k}-1)^5}{d^5}
 \Bigl(
 \|\Delta_xs(t,x)+(\nabla_xs(t,x))s(t,x)\|_2^4
 +\|\nabla_x^2s(t,x)\|_F^4
 \Bigr)\\
&\qquad+
 \frac{e^{-14t}(e^{2t_k}-1)^7}{d^7}
 \left\|\nabla_xs(t,x)+\nabla_x\Delta_xs(t,x)
 +\nabla_x\bigl((\nabla_xs(t,x))s(t,x)\bigr)\right\|_F^4
 \Biggr]\,dt
 \lesssim1.
\end{align*}

\noindent
For $m=5,7$ and $t_k\leq t\leq t_{k+1}$,
\[
\frac{e^{-2mt}(e^{2t_k}-1)^m}{d^m}
=
\frac{e^{-2m(t-t_k)}(1-e^{-2t_k})^m}{d^m}
\geq
\frac{e^{-2mh_{k+1}}(1-e^{-2t_k})^m}{d^m}
\gtrsim
\frac{(1-e^{-2t_k})^m}{d^m},
\]
since $h_{k+1}\leq1/8$.
Removing these weights proves
\eqref{auxiliary_integrated_fourth_moments_d7} and gives the
$d^5/(1-e^{-2t_k})^5$ bound for the fourth moments of
$\Delta_xs(t,x)+(\nabla_xs(t,x))s(t,x)$ and
$\nabla_x^2s(t,x)$.Tthe score moment bound gives
\[
\int_{t_k}^{t_{k+1}}\mathbb E_{x\sim p_t}\|s(t,x)\|_2^4\,dt
\leq
\frac{h_{k+1}d(d+2)}{(1-e^{-2t_k})^2}
\lesssim\frac{d^5}{(1-e^{-2t_k})^5}.
\]
Finally, using:
\[
\|s(t,x)+\Delta_xs(t,x)+(\nabla_xs(t,x))s(t,x)\|_2^4
\leq
8\|s(t,x)\|_2^4
+8\|\Delta_xs(t,x)+(\nabla_xs(t,x))s(t,x)\|_2^4
\]
proves \eqref{auxiliary_integrated_fourth_moments_d5}.
\end{proof}

\subsubsection{Summing the interval bounds}
\label{auxiliary_summing_interval_bounds_subsec}
\noindent
Based on the above lemmas, we finally complete the proof of Theorem \ref{main_theorem_non_smooth_auxiliary}. This aggregation is similar to previous works \cite{jain2025sharp, benton2023nearly, chen2023improved}. 
Recall from the setup in the theorem that $0<\delta<1\leq T$, $L=T+\log(1/\delta)$, and
$K+1\geq8dL$. Using Lemma \ref{lemma_second_KL_data_processing_ineq}, we will have:
\begin{align}
\KL{p_{t_1}}{\hat p_{t_1}}
&\leq
\KL{p_{t_K}}{\hat p_{t_K}}
+\sum_{k=2}^K\mathbb E_{x_k\sim p_{t_k}}
 \KL{p_{t_{k-1}\mid t_k}(\cdot\mid x_k)}
    {\hat p_{t_{k-1}\mid t_k}(\cdot\mid x_k)}.
\label{auxiliary_reference_chain_KL}
\end{align}

\noindent
For $0\leq c<1$, define:
\[
t_0=\delta,\qquad
t_j=\min\left\{\frac{t_{j-1}}{1-c},\,t_{j-1}+c\right\},
\qquad 1\leq j\leq K+1.
\]
The recurrence gives
\[
h_j=c\min\{1,t_j\},
\qquad
c\leq\int_{t_{j-1}}^{t_j}\frac{dt}{\min\{1,t\}}
\leq\frac{c}{1-c}.
\]
To choose $c$, first construct the grid without imposing
$t_{K+1}=T$. For fixed $\delta$ and $K$, the last grid time
$t_{K+1}$ is a continuous, strictly increasing function of $c$,
and equals $\delta$ at $c=0$.
At $c=(L-1)/(K+1)<1$:
\[
\int_\delta^{t_{K+1}}\frac{dt}{\min\{1,t\}}
\geq(K+1)c=L-1
=\int_\delta^T\frac{dt}{\min\{1,t\}},
\]
so $t_{K+1}\geq T$. Hence there is a unique choice with
$t_{K+1}=T$ and
\begin{equation}
0<c\leq\frac{L-1}{K+1}
\leq\frac{L}{K+1}\leq\frac1{8d}.
\label{auxiliary_final_step_size_choice}
\end{equation}
The resulting grid satisfies
\begin{align*}
(1-c)t_j&\leq t_{j-1}<t_j,
&&1\leq j\leq K+1,\\
(1-c)h_j&\leq h_{j-1}\leq h_j\leq c,
&&2\leq j\leq K+1.
\end{align*}
In particular, $h_{k+1}\leq8h_k/7$ and
$e^{2h_{k-1}}-1\asymp h_k$. The auxiliary query $(\hat x_{K-0.25}^\pm)$ uses $t_{K+1}=T$, while initialization occurs
at $t_K=T-c\geq7/8$ with
$\hat p_{t_K}=\mathcal N(0,I_d)$.
Using the convexity of the KL divergence and formulae for calculating KL divergence between two Gaussian distributions:
\begin{align}
\KL{p_{t_K}}{\hat p_{t_K}}
&\leq
\int_{\mathbb R^d}
 \KL{\mathcal N(e^{-t_K}y,(1-e^{-2t_K})I_d)}
    {\mathcal N(0,I_d)}\,p_{data}(dy)
\nonumber\\
&=\frac12e^{-2t_K}m_2
+\frac d2\bigl[-e^{-2t_K}-\log(1-e^{-2t_K})\bigr].
\label{auxiliary_final_initialization_exact}
\end{align}
Using $-e^{-2t_K}-\log(1-e^{-2t_K})
\leq\frac{e^{-4t_K}}{2(1-e^{-2t_K})}$
and $t_K=T-c\geq7/8$, we obtain:
\begin{equation}
\KL{p_{t_K}}{\hat p_{t_K}}
\lesssim m_2e^{-2T}+de^{-4T}
\leq(d+m_2)e^{-T}.
\label{auxiliary_final_initialization_bound}
\end{equation}

\noindent
We sum the time-integral bounds in
\eqref{auxiliary_bias_spatial_bound} and
\eqref{auxiliary_centered_conc_bound} by grouping the starting
times into $[2^{-j-1},2^{-j})$ below $1$ and $[1+j,2+j)$ above $1$.
For each nonempty group, the grid bounds imply
\begin{equation}
[t_{k-2},t_{k+1}]
\subseteq
\begin{cases}
\left[
 \max\{\delta,(1-c)^2 2^{-j-1}\},
 \min\{T,2^{-j}/(1-c)\}
\right],
&2^{-j-1}\leq t_k<2^{-j},\\[3pt]
\left[
 \max\{\delta,1+j-2c\},
 \min\{T,2+j+c\}
\right],
&1+j\leq t_k<2+j,
\end{cases}
\qquad j\geq0,
\label{auxiliary_analysis_intervals}
\end{equation}
and
\begin{equation}
h_k\leq
\begin{cases}
c\,2^{-j},&2^{-j-1}\leq t_k<2^{-j},\\
c,&1+j\leq t_k<2+j.
\end{cases}
\label{auxiliary_common_interval_step_bound}
\end{equation}

\noindent
The containing intervals in the first family have length at most
$8/7$, and those in the second family have length at most
$1+3c\leq11/8$.
The arguments proving
\eqref{auxiliary_integrated_second_derivatives},
\eqref{auxiliary_integrated_fourth_moments_d5}, and
\eqref{auxiliary_integrated_fourth_moments_d7}
apply to the two families of intervals in
\eqref{auxiliary_analysis_intervals}.
In the bracket of
\eqref{auxiliary_expanded_weighted_gradient_integral},
replace $t_{k-2}$ by
$\max\{\delta,(1-c)^2 2^{-j-1}\}$ for the first family and by
$\max\{\delta,1+j-2c\}$ for the second.
Each substituted time is at most $t$ throughout its corresponding
interval, so the moment bound
\eqref{auxiliary_expanded_weight_moment} remains valid.
Since these intervals have length at most $3$, removing the
exponential coefficients introduces
only absolute constants. Moreover, $1-e^{-2t}\geq(1-e^{-2})\min\{1,t\}$ gives:
\[
1-e^{-2\max\{\delta,(1-c)^2 2^{-j-1}\}}
\gtrsim2^{-j},
\qquad
1-e^{-2\max\{\delta,1+j-2c\}}
\geq1-e^{-3/2}.
\]
Consequently, the spatial-integral bounds in
\eqref{auxiliary_integrated_second_derivatives},
\eqref{auxiliary_integrated_fourth_moments_d5}, and
\eqref{auxiliary_integrated_fourth_moments_d7}
have right-hand sides $d^4 2^{4j}, d^5 2^{5j}, d^7 2^{7j}$
for the first family, and $d^4,d^5,d^7$ for the second family. For $\delta\leq t<T$, the integration intervals satisfy
\begin{equation}
\sum_{k=2}^K\mathbf1_{[t_{k-2},t_{k+1})}(t)\leq3,
\qquad
\sum_{k=2}^K\mathbf1_{[t_k,t_{k+1})}(t)\leq1.
\label{auxiliary_interval_overlap_count}
\end{equation}
All expectations below use $x_k\sim p_{t_k}$.
Combining the integral estimates with
\eqref{auxiliary_bias_spatial_bound},
\eqref{auxiliary_centered_conc_bound}, and the overlap counts gives
\begin{align}
&\sum_{\substack{2\leq k\leq K\\2^{-j-1}\leq t_k<2^{-j}}}
\Biggl[
\frac{\mathbb E\left\|
 \mathbb E[\tilde x_{k-0.5}]-x_{k-0.5}
 \right\|_2^2}{h_k}
+\frac{\mathbb E\left\|
 \tilde x_{k-0.5}
 -\mathbb E[\tilde x_{k-0.5}]
 \right\|_2^4}{h_k^2}
\Biggr]
\nonumber\\
&\quad \quad \quad \quad \quad \quad \quad \quad \quad \quad\lesssim
(c\,2^{-j})^4d^4 2^{4j}
+(c\,2^{-j})^5d^5 2^{5j}
+(c\,2^{-j})^7d^7 2^{7j}
=d^4c^4+d^5c^5+d^7c^7
\lesssim d^4c^4,
\label{auxiliary_discretization_sum_one_interval}
\end{align}
where the last inequality uses $dc\leq1/8$.
For the sum over $1+j\leq t_k<2+j$, the bounds $h_k\leq c$
and $d^4,d^5,d^7$ give the same upper bound. The number of nonempty groups is at most
\begin{equation}
\left\lceil\log_2\frac1\delta\right\rceil+\lceil T-1\rceil
\lesssim T+\log(1/\delta)=L.
\label{auxiliary_analysis_interval_count}
\end{equation}
Summing over these groups therefore gives:
\begin{equation}
\sum_{k=2}^K
\Biggl[
\frac{\mathbb E\left\|
 \mathbb E[\tilde x_{k-0.5}]-x_{k-0.5}
 \right\|_2^2}{h_k}
+\frac{\mathbb E\left\|
 \tilde x_{k-0.5}
 -\mathbb E[\tilde x_{k-0.5}]
 \right\|_2^4}{h_k^2}
\Biggr]
\lesssim d^4Lc^4.
\label{auxiliary_discretization_sum}
\end{equation}

\noindent
For the score error, \eqref{auxiliary_score_error_bound},
$h_k\leq h_{k+1}$, and
Assumption~\ref{assumption_score_est} give
\begin{align}
\sum_{k=2}^K
\frac{\mathbb E\|\hat x_{k-0.5}-\tilde x_{k-0.5}\|_2^2}{h_k}
&\lesssim
\sum_{j=1}^{K+1}h_j\mathbb E_{x\sim p_{t_j}}
 \|\hat s(t_j,x)-s(t_j,x)\|_2^2
\leq T\varepsilon_{score}^2.
\label{auxiliary_final_score_error_sum}
\end{align}
The score assumption includes the auxiliary query ($\hat x^\pm_{K-0.25}$) at $t_{K+1}=T$. Combining \eqref{eq:conditional-kl-bound},
\eqref{auxiliary_discretization_sum}, and
\eqref{auxiliary_final_score_error_sum} gives
\begin{equation}
\sum_{k=2}^K\mathbb E_{x_k\sim p_{t_k}}
 \KL{p_{t_{k-1}\mid t_k}(\cdot\mid x_k)}
    {\hat p_{t_{k-1}\mid t_k}(\cdot\mid x_k)}
\lesssim d^4Lc^4+T\varepsilon_{score}^2.
\label{auxiliary_summed_transition_bound}
\end{equation}
Finally, combining
\eqref{auxiliary_reference_chain_KL},
\eqref{auxiliary_final_initialization_bound},
\eqref{auxiliary_summed_transition_bound}, and
\eqref{auxiliary_final_step_size_choice} yields
\begin{align}
\KL{p_{t_1}}{\hat p_{t_1}}
&\lesssim
(d+m_2)e^{-T}+d^4Lc^4+T\varepsilon_{score}^2
\nonumber\\
&\lesssim
(d+m_2)e^{-T}
+\frac{d^4\bigl(T+\log(1/\delta)\bigr)^5}{K^4}
+T\varepsilon_{score}^2.
\label{auxiliary_final_KL_bound}
\end{align}
This proves Theorem~\ref{main_theorem_non_smooth_auxiliary}.
\end{document}